\pdfoutput=1
\documentclass[11pt,a4paper]{article}
\usepackage[T1]{fontenc}
\usepackage[utf8]{inputenc}
\usepackage{lmodern}
\usepackage[margin=2.4cm]{geometry}
\usepackage{amsmath,amsthm,amssymb}
\usepackage{booktabs,longtable,array,graphicx,tikz,float}
\usepackage{xcolor}
\usepackage[colorlinks=true,linkcolor=blue!50!black,citecolor=blue!50!black,urlcolor=blue!50!black]{hyperref}

\theoremstyle{plain}
\newtheorem{theorem}{Theorem}[section]
\newtheorem{lemma}[theorem]{Lemma}
\newtheorem{corollary}[theorem]{Corollary}
\newtheorem{proposition}[theorem]{Proposition}
\newtheorem{fact}[theorem]{Fact}
\theoremstyle{definition}
\newtheorem{remark}[theorem]{Remark}
\newtheorem{example}[theorem]{Example}
\newtheorem{problem}[theorem]{Problem}

\newcommand{\C}{\hat{C}}
\newcommand{\Cq}{\hat{C}_q}
\newcommand{\CC}{\hat{\hat{C}}}
\newcommand{\CCq}{\hat{\hat{C}}_q}
\newcommand{\cen}{\mathcal{C}}
\newcommand{\R}{\mathbb{R}}
\newcommand{\N}{\mathbb{N}}
\DeclareMathOperator{\interior}{int}

\title{Center of distances of geometric Cantorvals}
\author{Piotr Jastrz\k{e}bski and Jacek Marchwicki\\[1.5ex]
{\normalsize Institute of Mathematics, Faculty of Mathematics and Computer Science,}\\
{\normalsize University of Warmia and Mazury in Olsztyn,}\\
{\normalsize ul.~S\l{}oneczna~54, 10-710 Olsztyn, Poland}\\[0.5ex]
{\normalsize E-mail: \texttt{piotr.jastrzebski@uwm.edu.pl} (P.~Jastrz\k{e}bski),}\\
{\normalsize \texttt{jacek.marchwicki@uwm.edu.pl} (J.~Marchwicki)}}
\date{}

\begin{document}
\maketitle

\begin{abstract}
For $q\in(0,\frac12)$ let $\Cq$ be the geometric Cantorval obtained from the construction of the Cantor set with ratio $q$ by filling in all gaps of odd order. We study the center of distances $\cen(\Cq)$ of these sets. It is known that $\cen(\Cq)$ is trivial for the model Cantorval $\C_{1/3}$ of Guthrie, Nymann and S\'aenz. We give an elementary proof that $\cen(\Cq)$ is trivial for $q$ in neighbourhoods of $0.3$ and $0.4$, and we describe $\cen(\Cq)$ for small $q$, where it contains intervals. Our first main result is a structure theorem: for every $q\in[0.276,\,0.474]$ either $\cen(\Cq)=\{0\}$ or $\cen(\Cq)=\{0\}\cup\{q^{2n}(q-q^2):n\ge0\}$, according to whether the right endpoint $q-q^2$ of one of the two longest gaps belongs to $\cen(\Cq)$ or not. The second main result describes the exceptional set $E$ of those $q$ for which $q-q^2\in\cen(\Cq)$: it contains $(0,\frac{2-\sqrt2}2]$, it is disjoint from $(q^*,\frac12)$, where $q^*\approx0.32104$ is the root of $2q^3-q^2-3q+1$, and between $\frac{2-\sqrt2}2$ and $q^*$ it is determined by the itineraries of an explicit expanding map. Contrary to a natural conjecture, $E$ contains infinitely many intervals above $\frac{2-\sqrt2}{2}$ (one of them containing $q=\frac5{16}$), which alternate with intervals of parameters with trivial center and accumulate at $\frac{2-\sqrt2}2$; in particular $\frac{2-\sqrt2}2$ is the infimum of the set of ratios with trivial center, and $\cen(\Cq)=\{0\}$ for all $q\in(q^*,0.474]$. We also show that on $(0.276,0.474)$ the map $q\mapsto\cen(\Cq)$ is continuous (with respect to the Hausdorff metric) exactly at the points which do not lie on the boundary of $E$. Finally we show that the center of distances of the dual Cantorval $\CCq$ equals $q\,\cen(\Cq)\cup\{1-q\}$ for every $q\in(0,\frac12)$. For $q$ with trivial center this shows that $\Cq$ is not a set of $P$-sums of any sequence for a finite set $P$ with nontrivial center of distances.
\end{abstract}

\section{Introduction}\label{sec:intro}

The \emph{achievement set} (the set of subsums) of an absolutely summable sequence $(x_n)$ is the set
\[
A(x_n)=\Bigl\{\sum_{n=1}^\infty\varepsilon_nx_n:\ (\varepsilon_n)\in\{0,1\}^\N\Bigr\}.
\]
The study of such sets goes back to Kakeya \cite{K1,K2}. For a nonincreasing sequence $(x_n)$ of positive terms with the tails $r_n=\sum_{k>n}x_k$ he proved that $A(x_n)$ is a finite union of closed intervals if and only if $x_n\le r_n$ for all but finitely many $n$, and that $A(x_n)$ is homeomorphic to the Cantor set if $x_n>r_n$ for all sufficiently large $n$; he conjectured that the achievement set of a sequence with infinitely many nonzero terms is always of one of these two forms. The conjecture turned out to be false: the first counterexamples were given by Weinstein and Shapiro \cite{WS} and by Ferens \cite{F}, and Guthrie and Nymann (\cite{GN}, with a corrected proof in \cite{NS}) proved that $A(x_n)$ is always a finite union of closed intervals, a Cantor set or a set of a third kind, nowadays called a Cantorval, and that all three cases occur. Following Mendes and Oliveira \cite{MO} (see also \cite{BFP}), a \emph{Cantorval} is a nonempty compact subset of $\R$ which is the closure of its interior and whose every nontrivial connected component has both endpoints being accumulation points of trivial components. All Cantor sets are homeomorphic to the ternary Cantor set and all Cantorvals are homeomorphic to each other; a convenient model, used by Nymann and S\'aenz in \cite{NS}, is the set
\[
\C=C\cup\bigcup_{n\in\N}G_{2n-1},
\]
where $C$ is the ternary Cantor set and $G_k$ denotes the union of the intervals removed in the $k$-th step of its construction. Thus the gaps of $\C$ are exactly the gaps of $C$ of even order and the nontrivial components of $\C$ are the closures of the gaps of $C$ of odd order.

A set $A\subset\R$ is called \emph{achievable} if $A=A(x_n)$ for some absolutely summable sequence $(x_n)$. By the Guthrie--Nymann theorem an achievable set is of one of the three topological types, but not every set of one of these types is achievable, and deciding whether a given set is achievable is in general difficult. A positive answer is obtained by exhibiting a sequence; for a negative answer one needs an obstruction, and very few are known. The simplest one, and essentially the only one which is general and easy to apply, is the \emph{center of distances} introduced by Bielas, Plewik and Walczy\'nska \cite{BPW}: $\cen(A)$ is the set of all $\alpha\ge0$ such that every point of $A$ has a partner in $A$ at distance $\alpha$ (see Section~\ref{sec:prelim} for the precise definition). All terms of a sequence of positive numbers belong to the center of distances of its achievement set, so a set whose center of distances is trivial (equal to $\{0\}$), or has $0$ as an isolated point, is not achievable. The same tool gives information about more general representations. For a finite set $P$ the set of \emph{$P$-sums} $S_P(x_n)$ of a sequence, introduced by Nymann and S\'aenz \cite{NSP}, is defined as $A(x_n)$ with the coefficients $\varepsilon_n$ taken from $P$ instead of $\{0,1\}$; by \cite{GM} the center of distances of $S_P(x_n)$ contains all products of the terms $x_n$ with the elements of $\cen(P)$ (for suitably normalized $P$, see Fact~\ref{fact:P}). Hence a set with trivial center of distances can be a set of $P$-sums only for $P$ with trivial center of distances.

The center of distances has been studied intensively in recent years. It has been determined for many central Cantor sets \cite{BBFP}; the operator $A\mapsto\cen(A)$ on the hyperspace of compact subsets of $\R$, in particular its continuity, was investigated in \cite{BFHLP}; and in \cite{KN} the notion was carried over to the plane, where its generalization (the spectre of a set) is used to prove that some natural planar sets, for instance the Sierpi\'nski carpet, are not achievement sets. However, most of the existing results concern Cantor sets, while for finite unions of intervals the center of distances is comparatively easy to find. Much less is known for Cantorvals: the Cantorval $A(\frac3{4^n},\frac2{4^n})$ of Guthrie and Nymann has minimal center of distances \cite{BPW}, the model Cantorval $\C$ has trivial center of distances, while the center of distances of its dual $\CC$ is $\{0,\frac23\}$ \cite{BFHLP}, and the Cantorval $\C_{0.3}$ defined below also has trivial center of distances \cite[Theorem 9.1]{GM}.

Replacing in the definition of $\C$ the ratio $\frac13$ by an arbitrary $q\in(0,\frac12)$ one obtains the \emph{geometric Cantorvals} $\Cq$ studied in \cite{BFGPS}. They form a natural family on which the method can be tested. On the one hand, none of them is an achievement set of a sequence \cite{BFGPS}; thus they are sets of the third kind discovered by Guthrie and Nymann which nevertheless are not achievable. On the other hand, for $q\le\frac13$ the set $\Cq$ is the attractor of an iterated function system consisting of finitely many similarities $x\mapsto q^2x+\sigma$, $\sigma\in\Sigma$, which means that $\Cq=S_\Sigma(q^{2n-2})$ is a set of $P$-sums (\cite{BFGPS}, see also \cite[Section 9]{GM}). Finally, the family depends on one parameter, so one can ask how the center of distances changes with $q$; as we shall see, the answer is surprisingly complicated.

In this paper we compute, as far as possible, the centers of distances of the geometric Cantorvals $\Cq$ and of their duals $\CCq$. The results are as follows.
\begin{itemize}
\item $\cen(\Cq)=\{0\}$ for $q$ in neighbourhoods of $0.4$ and $0.3$, by direct arguments which extend the method used in \cite{BFHLP} for $q=\frac13$ (Section~\ref{sec:near}). This gives a new proof of the non-achievability of these Cantorvals and shows moreover that they are not sets of $P$-sums for any finite $P$ with nontrivial center of distances; in particular, for $q\le\frac13$ in this range the set $\Sigma$ of the representation $\Cq=S_\Sigma(q^{2n-2})$ has trivial center of distances.
\item For small $q$ the center is far from trivial: $q(1-q)\in \cen(\Cq)$ for $q\le\frac{2-\sqrt2}2$, $q-q^n\in \cen(\Cq)$ for $q\le q_n$ with $q_n\searrow\frac14$, and $\cen(\Cq)$ contains intervals for $q\le0.2586$ (Section~\ref{sec:small}).
\item The first main result (Section~\ref{sec:struct}) is a structure theorem: for every $q\in[0.276,0.474]$ we have $\cen(\Cq)\subset\{0\}\cup\{q^{2n}(q-q^2):n\ge0\}$ with equality precisely when $q-q^2\in \cen(\Cq)$, and $\cen(\Cq)=\{0\}$ otherwise. The proof combines a simple \emph{lifting lemma} with six explicit chains of witnesses, each of which works on a whole range of $q$ (Tables~\ref{tab:chainA}--\ref{tab:chainE}); the chains were found by a computer search, but their verification amounts to checking a short list of polynomial inequalities.
\item The question whether $\cen(\Cq)$ is trivial is thereby reduced to a single distance. In Section~\ref{sec:windows} we show that $q-q^2\in \cen(\Cq)$ for $q$ in four explicit intervals $W_0,\dots,W_3$ with algebraic endpoints, located in $(0.2944,0.2948)$ and $(0.3124,0.3207)$; one of them contains $\frac5{16}$.
\item The second main result (Section~\ref{sec:E}) is a complete description of the exceptional set $E=\{q:\,q-q^2\in \cen(\Cq)\}$, with elementary proofs. We show that $E\cap(\frac13,\frac12)=\emptyset$, and that for $\frac{2-\sqrt2}2\le q\le\frac13$ the membership $q\in E$ is decided by the orbit of the number $m(q)=(4q-2q^2-1)/q^2$ under an explicit piecewise linear expanding map (Theorem~\ref{thm:orbit}); the nondegenerate components of $E$ in this range are closed intervals with algebraic endpoints, coded by the finite itineraries of this map, and the infinite itineraries give continuum many degenerate components (Theorem~\ref{thm:comp}). As consequences we obtain: the largest element of $E$ is the root $q^*\approx0.32104$ of $2q^3-q^2-3q+1$; $\cen(\Cq)=\{0\}$ for all $q\in(q^*,0.474]$; intervals of ratios with nontrivial and with trivial center alternate infinitely many times in every right neighbourhood of $\frac{2-\sqrt2}2$, so that $\frac{2-\sqrt2}2$ is the infimum of the set of ratios with trivial center, and this set is not an interval.
\item We prove that the map $q\mapsto\Cq$ is Lipschitz with respect to the Hausdorff metric, and we determine the points of continuity of the map $q\mapsto\cen(\Cq)$ on $(0.276,0.474)$: it is continuous exactly at the points which do not lie on the boundary of $E$ (Theorem~\ref{thm:cont}). Thus the center of distances of a geometric Cantorval is stable under small changes of the ratio outside a closed nowhere dense set, on which it jumps.
\item In Section~\ref{sec:dual} we prove that $\cen(\CCq)=q\,\cen(\Cq)\cup\{1-q\}$ for all $q\in(0,\frac12)$, and Section~\ref{sec:problems} collects open problems.
\end{itemize}
In Section~\ref{sec:appl} we indicate where questions of this kind appear outside the theory of achievement sets, and Section~\ref{sec:demo} describes an interactive application which accompanies the paper.

\section{Preliminaries}\label{sec:prelim}

\subsection{The center of distances}
Let $A\subset\R$ be nonempty. The \emph{center of distances} of $A$ is the set
\[
\cen(A)=\{\alpha\ge0:\ \forall x\in A\ \exists y\in A\ \ |x-y|=\alpha\}.
\]
Clearly $0\in\cen(A)$. We say that $A$ has \emph{trivial center of distances} if $\cen(A)=\{0\}$. The following properties are immediate, see \cite{BPW}, \cite{BBFP} and \cite[Proposition 2.1, Lemma 4.8]{BFHLP}.

\begin{fact}\label{fact:scal} $\cen(qA)=|q|\,\cen(A)$ for every $q\in\R$.\end{fact}
\begin{fact}\label{fact:trans} $\cen(q+A)=\cen(A)$ for every $q\in\R$.\end{fact}
\begin{fact}\label{fact:union} $\cen(A)\cap \cen(B)\subset \cen(A\cup B)$ for all $A,B\subset\R$.\end{fact}
\begin{fact}\label{fact:sum} $\cen(A)\cup \cen(B)\subset \cen(A+B)$ for all $A,B\subset\R$.\end{fact}
\begin{fact}\label{fact:sub} If $A\subset[0,\infty)$ and $0\in A$, then $\cen(A)\subset A$.\end{fact}

For a summable sequence $(x_n)$ of positive terms we have the following result of \cite[Proposition 3.1]{BPW}.
\begin{fact}\label{fact:ach}
$\{x_n:n\in\N\}\cup\{0\}\subset \cen(A(x_n))\subset A(x_n)$.
\end{fact}
The positivity assumption cannot be dropped: for $x_1=-1$ and $x_n=0$ for $n\ge2$ we have $A(x_n)=\{-1,0\}$ and $\cen(A(x_n))=\{0,1\}$. For an arbitrary absolutely summable sequence, $A(x_n)=A(|x_n|)-\sum_{x_n<0}|x_n|$ is a translate of $A(|x_n|)$ (and zero terms can be removed without changing the achievement set), so Facts~\ref{fact:trans} and \ref{fact:ach} give $\{|x_n|:n\in\N\}\cup\{0\}\subset\cen(A(x_n))\subset A(|x_n|)$. From now on all sequences are assumed to have positive terms.
An achievement set with $\cen(A(x_n))=\{x_n:n\in\N\}\cup\{0\}$ is said to have \emph{minimal center of distances}. Fact~\ref{fact:ach} is the basic method of proving that a given set is not an achievement set: if $\cen(A)=\{0\}$, or more generally if $0$ is an isolated point of $\cen(A)$, then $A$ is not achievable.

The Third Gap Lemma of \cite{BFGPS} gives more precise information on the terms of any sequence representing a given achievement set.
\begin{lemma}[Third Gap Lemma]\label{lem:thirdgap}
Let $A=A(x_n)$ with $(x_n)$ a nonincreasing summable sequence of positive terms, and let $r_k=\sum_{n>k}x_n$. Suppose that $(a,b)$ is a gap of $A$ which is the longest gap from the left, i.e. $b-a>b_1-a_1$ for every gap $(a_1,b_1)$ with $b_1<a$. Then $b=x_k$ and $a=r_k$ for some $k\in\N$.
\end{lemma}
In particular the right endpoint $b$ of every longest-from-the-left gap of $A=A(x_n)$ is a term of every sequence representing $A$ and hence, by Fact~\ref{fact:ach}, $b\in \cen(A)$. Consequently, if $b\notin \cen(A)$ for such a gap, then $A$ is not achievable.

Let $P\subset\R$ be a finite set with at least two elements. The set of \emph{$P$-sums} \cite{NSP} of a summable sequence $(x_n)$ of positive terms is
\[
S_P(x_n)=\Bigl\{\sum_{n=1}^\infty\varepsilon_nx_n:\ (\varepsilon_n)\in P^\N\Bigr\}.
\]
As observed in \cite[Section 2.2]{GM}, for $P_0=(P-\min P)/(\max P-\min P)$ we have $\min P_0=0$, $\max P_0=1$ and $P=aP_0+b$ with $a=\max P-\min P>0$, $b=\min P$, whence
\[
S_P(x_n)=a\,S_{P_0}(x_n)+b\sum_{n=1}^\infty x_n .
\]
By Facts~\ref{fact:scal} and \ref{fact:trans} this gives $\cen(S_P(x_n))=a\,\cen(S_{P_0}(x_n))$ and $\cen(P)=a\,\cen(P_0)$. Therefore, as in \cite[Section 3]{GM}, we assume from now on that $P\subset[0,\infty)$ and $0\in P$ (the normalization $\max P=1$ will not be needed). Under these assumptions $0\in S_P(x_n)\subset[0,\infty)$, and \cite[Theorem 3.7]{GM} combined with Fact~\ref{fact:sub} gives the following generalization of Fact~\ref{fact:ach}.
\begin{fact}\label{fact:P}
Let $P\subset[0,\infty)$ be a finite set with $0\in P$ and let $(x_n)$ be a summable sequence of positive terms. Then
\[
\cen(P)\cdot\{x_n:n\in\N\}\cup\{0\}\subset \cen(S_P(x_n))\subset S_P(x_n).
\]
\end{fact}
Hence, if $A=S_P(x_n)$ and $\cen(A)=\{0\}$, then $\cen(P)=\{0\}$. As for Fact~\ref{fact:ach}, the assumptions $\min P=0$ and $x_n>0$ are needed for the second inclusion, since they guarantee $0\in S_P(x_n)\subset[0,\infty)$: for $P=\{-1,0\}$ and $x_n=2^{-n}$ we get $S_P(x_n)=[-1,0]$ and $\cen(S_P(x_n))=[0,\frac12]\not\subset S_P(x_n)$, and for $P=\{1,2,3\}$ the set $S_P(x_n)$ does not contain $0\in\cen(S_P(x_n))$.

\subsection{Geometric Cantorvals}
\begin{figure}[H]
\centering
\begin{tikzpicture}[x=1cm,y=1cm]
\draw[line width=1.2pt] (0.0000,0) -- (0.3780,0);
\draw[line width=1.2pt] (0.8820,0) -- (1.2600,0);
\draw[line width=1.2pt] (2.9400,0) -- (3.3180,0);
\draw[line width=1.2pt] (3.8220,0) -- (4.2000,0);
\draw[line width=1.2pt] (9.8000,0) -- (10.1780,0);
\draw[line width=1.2pt] (10.6820,0) -- (11.0600,0);
\draw[line width=1.2pt] (12.7400,0) -- (13.1180,0);
\draw[line width=1.2pt] (13.6220,0) -- (14.0000,0);
\draw[line width=3.2pt] (4.2000,0) -- (9.8000,0);
\draw[line width=3.2pt] (0.3780,0) -- (0.8820,0);
\draw[line width=3.2pt] (3.3180,0) -- (3.8220,0);
\draw[line width=3.2pt] (10.1780,0) -- (10.6820,0);
\draw[line width=3.2pt] (13.1180,0) -- (13.6220,0);
\node at (1.2600,0) {\footnotesize(};
\node at (2.9400,0) {\footnotesize)};
\node at (11.0600,0) {\footnotesize(};
\node at (12.7400,0) {\footnotesize)};
\node[anchor=north east,rotate=60,font=\scriptsize,inner sep=1pt] at (0.0000,-0.1) {$0$};
\node[anchor=north east,rotate=60,font=\scriptsize,inner sep=1pt] at (0.3780,-0.1) {$q^3$};
\node[anchor=north east,rotate=60,font=\scriptsize,inner sep=1pt] at (0.8820,-0.1) {$q^2-q^3$};
\node[anchor=north east,rotate=60,font=\scriptsize,inner sep=1pt] at (1.2600,-0.1) {$q^2$};
\node[anchor=north east,rotate=60,font=\scriptsize,inner sep=1pt] at (2.9400,-0.1) {$q-q^2$};
\node[anchor=north east,rotate=60,font=\scriptsize,inner sep=1pt] at (3.3180,-0.1) {$q-q^2+q^3$};
\node[anchor=north east,rotate=60,font=\scriptsize,inner sep=1pt] at (3.8220,-0.1) {$q-q^3$};
\node[anchor=north east,rotate=60,font=\scriptsize,inner sep=1pt] at (4.2000,-0.1) {$q$};
\node[anchor=north east,rotate=60,font=\scriptsize,inner sep=1pt] at (9.8000,-0.1) {$1-q$};
\node[anchor=north east,rotate=60,font=\scriptsize,inner sep=1pt] at (10.1780,-0.1) {$1-q+q^3$};
\node[anchor=north east,rotate=60,font=\scriptsize,inner sep=1pt] at (10.6820,-0.1) {$1-q+q^2-q^3$};
\node[anchor=north east,rotate=60,font=\scriptsize,inner sep=1pt] at (11.0600,-0.1) {$1-q+q^2$};
\node[anchor=north east,rotate=60,font=\scriptsize,inner sep=1pt] at (12.7400,-0.1) {$1-q^2$};
\node[anchor=north east,rotate=60,font=\scriptsize,inner sep=1pt] at (13.1180,-0.1) {$1-q^2+q^3$};
\node[anchor=north east,rotate=60,font=\scriptsize,inner sep=1pt] at (13.6220,-0.1) {$1-q^3$};
\node[anchor=north east,rotate=60,font=\scriptsize,inner sep=1pt] at (14.0000,-0.1) {$1$};
\end{tikzpicture}
\caption{The third iteration of the construction of $\Cq$: thick lines are the filled intervals, thin lines are the segments of order $3$, parentheses mark the gaps of order $2$.}\label{fig:iter3}
\end{figure}
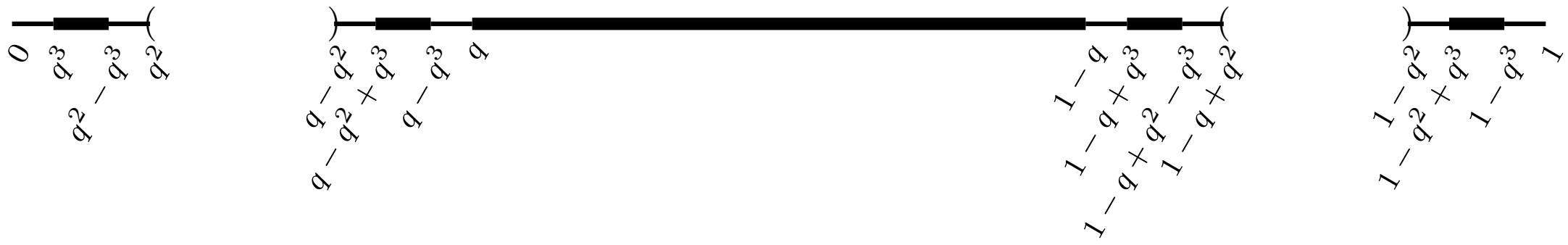

For $q\in(0,\frac12)$ let $C_q$ be the Cantor set with ratio $q$, i.e. $C_q=A\bigl((1-q)q^{n-1}\bigr)$: in the $k$-th step of its construction each of the $2^{k-1}$ intervals $[l,r]$ of length $q^{k-1}$ obtained so far is replaced by $[l,l+q^k]\cup[r-q^k,r]$, and the open interval $(l+q^k,r-q^k)$ is removed. We call the intervals $[l,r]$ the \emph{segments of order $k-1$} (the segments of order $0$ and $1$ are $[0,1]$, $[0,q]$ and $[1-q,1]$) and the removed intervals the \emph{gaps of order $k$}; $G_k$ denotes the union of the gaps of order $k$. The \emph{geometric Cantorval} with ratio $q$ is
\[
\Cq=C_q\cup\bigcup_{n\in\N}G_{2n-1}.
\]
Thus the gaps of $\Cq$ are the gaps of $C_q$ of even order, and the nontrivial components of $\Cq$, called the \emph{$\Cq$-intervals} or \emph{filled intervals}, are the closures of the gaps of odd order; a filled interval of order $k$ has length $q^{k-1}(1-2q)$. All endpoints of all segments belong to $C_q\subset\Cq$. Figure~\ref{fig:iter3} shows the third iteration of the construction.

We shall constantly use the self-similarity
\begin{equation}\label{eq:ss}
\Cq=q^2\Cq\ \cup\ \bigl(q^2\Cq+q-q^2\bigr)\ \cup\ [q,1-q]\ \cup\ \bigl(q^2\Cq+1-q\bigr)\ \cup\ \bigl(q^2\Cq+1-q^2\bigr),
\end{equation}
in particular
\begin{equation}\label{eq:copies}
\Cq\cap[0,q^2]=q^2\Cq,\qquad \Cq\cap[q-q^2,q]=q^2\Cq+(q-q^2),\qquad \Cq\cap(q^2,q-q^2)=\emptyset,
\end{equation}
as well as the symmetry $x\mapsto1-x$ of $\Cq$. We write
\[
P_L=[q-q^2,q],\qquad P_R=[1-q,1-q+q^2]
\]
for the two segments of order $2$ adjacent to the middle interval $[q,1-q]$. Note that a segment $[l,l+q^k]$ of order $k$ carries a copy of $\Cq$ if $k$ is even and a copy of the dual Cantorval $\CCq$ (see Section~\ref{sec:dual}) if $k$ is odd; for instance $\Cq\cap[0,q]=q\CCq$.

Various topological characterizations of Cantorvals can be found in \cite{MO} and \cite{BFP}. A feature of Cantorvals which is important for us (cf.\ \cite{BFHLP}) is that every endpoint of every gap (including the two external gaps $(-\infty,0)$ and $(1,\infty)$) and of every nontrivial component is an accumulation point of gaps.

The authors of \cite{BFGPS} showed that for every $q\in(0,\frac12)$ the Cantorval $\Cq$ is not an achievement set of any sequence. Their method does not use the center of distances. For $q\le\frac13$ the sets $\Cq$ are attractors of iterated function systems consisting of linear maps with the same slope; equivalently, they are sets of $P$-sums.
\begin{theorem}[\cite{BFGPS}]\label{thm:ifs}
For every $q\le\frac13$ the set $\Cq$ is the attractor of the iterated function system consisting of the $4+\lceil q^{-2}\rceil$ affine maps $f_\sigma(x)=q^2x+\sigma$, $\sigma\in\Sigma$, for a suitable set $\Sigma$ of translations.
\end{theorem}
Four of the maps correspond to $\sigma\in\{0,\,q-q^2,\,1-q,\,1-q^2\}$, cf.\ \eqref{eq:ss}, and the remaining $\lceil q^{-2}\rceil$ copies $q^2\Cq+\sigma$ cover the middle interval $[q,1-q]$: the copies placed at $\sigma=q-q^3$ and at $\sigma=1-q-q^2+q^3$ cover exactly $\Cq\cap[q-q^3,q]$ and $\Cq\cap[1-q,1-q+q^3]$ (because $q^2\Cq\cap[0,q^3]=q^3\CCq$), and the \emph{solid parts} $[\sigma+q^3,\sigma+q^2-q^3]$ of the copies, of length $q^2(1-2q)$, have to cover $[q,1-q]$, which requires $\lceil(1-2q)/(q^2(1-2q))\rceil=\lceil q^{-2}\rceil$ of them. Since the attractor consists of the sums $\sum_{n\ge0}\sigma_nq^{2n}$ with $\sigma_n\in\Sigma$, in the language of $P$-sums we have $\Cq=S_\Sigma(x_n)$ with $x_n=q^{2n-2}$, $n\ge1$.

\begin{example}\label{ex:ifs13}
$\C_{1/3}$ is the attractor of $\{f_\sigma(x)=\frac19x+\sigma:\ \sigma\in\Sigma\}$ with
\[
\Sigma=\Bigl\{0,\tfrac{6}{27},\tfrac{8}{27},\tfrac{9}{27},\tfrac{10}{27},\tfrac{11}{27},\tfrac{12}{27},\tfrac{13}{27},\tfrac{14}{27},\tfrac{15}{27},\tfrac{16}{27},\tfrac{18}{27},\tfrac{24}{27}\Bigr\};
\]
it is exactly covered by its thirteen nine times smaller copies. The representation is frugal but not unique: adding any map $f_{\sigma_0}$ with $\sigma_0\in[\frac9{27},\frac{15}{27}]$ does not change the attractor, since $f_{\sigma_0}([0,1])\subset[\frac13,\frac23]$. Since $\cen(\C_{1/3})=\{0\}$ by \cite[Theorem 3.11]{BFHLP}, Fact~\ref{fact:P} shows that $\cen(\Sigma)=\{0\}$, and the same holds for every admissible extension $\Sigma\cup\{\sigma_0\}$.
\end{example}

\section{Tools for excluding distances from the center}\label{sec:tools}

From now on we consider only geometric Cantorvals $\Cq$, $q\in(0,\frac12)$. Some of the lemmas below are stated for arbitrary sets $A\subset\R$, but in this paper they are applied only to $A=\Cq$.

We collect here the lemmas used to show that a given $\alpha$ does \emph{not} belong to $\cen(\Cq)$, i.e. to find a \emph{witness} $x\in\Cq$ with $x-\alpha\notin\Cq$ and $x+\alpha\notin\Cq$. The first lemma is \cite[Lemma 3.12]{BFHLP}, where it was used to prove that $\cen(\C_{1/3})=\{0\}$; despite its long list of assumptions it is very easy to apply.

\begin{lemma}[{\cite[Lemma 3.12]{BFHLP}}]\label{lem:11}
Let $A\subset\R$ be compact and let $(a,b)$ and $(c,d)$, $b<c$, be two open intervals such that
\begin{enumerate}
\item[(a1)] $(a,b)\cap A=\emptyset$;
\item[(a2)] all connected components of $A\cap(c,d)$ are shorter than $b-a$;
\item[(a3)] $c$ and $d$ are accumulation points of $A^c\cap(c,d)$;
\item[(a4)] $\bigl(\frac{a+c}{2},\frac{b+d}{2}\bigr)\subset A$.
\end{enumerate}
Then $\bigl(\frac{c-b}{2},\frac{d-a}{2}\bigr)\cap\cen(A)=\emptyset$.
\end{lemma}
As observed in \cite{BFHLP}, for $A=\Cq$ assumption (a3) is automatically satisfied when $c$ is the right endpoint of a $\Cq$-interval (or $c=0$) and $d$ is the left endpoint of a $\Cq$-interval (or $d=1$), because every such point is an accumulation point of gaps.

The second lemma is a common generalization of all ``direct'' arguments of this paper.
\begin{lemma}\label{lem:W}
Let $A\subset\R$, let $[p,r]\subset A$ (the case $p=r$ is allowed) and let $(a,b)$, $(c,d)$ be open intervals disjoint from $A$, where $a=-\infty$ or $d=+\infty$ is allowed. Then
\[
\cen(A)\cap(L,U)=\emptyset,\qquad\text{where}\quad L=\max\Bigl\{\frac{c-b}{2},\,c-r,\,p-b\Bigr\},\quad U=\min\Bigl\{\frac{d-a}{2},\,r-a,\,d-p\Bigr\}.
\]
\end{lemma}
\begin{proof}
Let $\alpha\in(L,U)$ and put $J=\bigl(\max(a+\alpha,c-\alpha),\,\min(b+\alpha,d-\alpha)\bigr)$. The inequalities $\frac{c-b}{2}<\alpha<\frac{d-a}{2}$ give $J\neq\emptyset$; $c-r<\alpha<r-a$ gives that the left endpoint of $J$ is smaller than $r$, and $p-b<\alpha<d-p$ gives that the right endpoint of $J$ is larger than $p$. Hence $J\cap[p,r]\neq\emptyset$. For $x\in J\cap[p,r]\subset A$ we have $x-\alpha\in(a,b)$ and $x+\alpha\in(c,d)$, so $x\pm\alpha\notin A$ and $\alpha\notin \cen(A)$.
\end{proof}
With $p=r=0$ and $(a,b)=(-\infty,0)$ we get $(L,U)=(c,d)$ for every gap $(c,d)$ of a set $A\subset[0,\infty)$ with $0\in A$; this is Fact~\ref{fact:sub}. Two further special cases are used so often that we state them separately.

\begin{lemma}\label{lem:31}
If $[a,b]\subset A\subset[0,\infty)$ and $(2b,c)\cap A=\emptyset$, then $\cen(A)\cap(b,c-a)=\emptyset$. If moreover $c-2b>a$ and $0\in A$, then $\cen(A)\cap(b,c)=\emptyset$.
\end{lemma}
\begin{proof}
Apply Lemma~\ref{lem:W} with $[p,r]=[a,b]$, $(a,b)$ replaced by $(-\infty,0)$ and $(c,d)$ replaced by $(2b,c)$: then $L=\max\{b,\,2b-b,\,a\}=b$ and $U=c-a$. Under the additional assumptions, $(2b,c)\cap \cen(A)=\emptyset$ by Fact~\ref{fact:sub}, and $(b,c-a)\cup(2b,c)=(b,c)$ because $c-a>2b$.
\end{proof}

\begin{corollary}\label{cor:32}
If $[a,b]\subset A\subset[0,\infty)$ and $(c,d)\cap A=\emptyset$ with $c>2b$, then $\cen(A)\cap(c-b,d-a)=\emptyset$. If moreover $d-c>a$ and $0\in A$, then $\cen(A)\cap(c-b,d)=\emptyset$.
\end{corollary}
\begin{proof}
Lemma~\ref{lem:W} with $(-\infty,0)$ and $(c,d)$ gives $L=\max\{\frac c2,\,c-b,\,a\}=c-b$ (as $c>2b$) and $U=d-a$. The second part follows from Fact~\ref{fact:sub} as before.
\end{proof}

Applied to a specific interval and gap of $\Cq$ these lemmas exclude a long interval of small distances.
\begin{lemma}\label{lem:33}
For $q<\sqrt2-1\approx0.4142$ we have $\cen(\Cq)\cap\bigl(\frac{q^2}{2},\,q-q^2\bigr)=\emptyset$.
\end{lemma}
\begin{proof}
We use Lemma~\ref{lem:31} with $a=q^3$, $b=\frac{q^2}2$, $c=q-q^2$. Since $\frac{q^2}{2}$ is the midpoint of the filled interval $[q^3,q^2-q^3]$, we have $[q^3,\frac{q^2}2]\subset\Cq$, and $(2b,c)=(q^2,q-q^2)$ is a gap. Finally $c-2b=q-2q^2>q^3=a$ iff $q^2+2q-1<0$ iff $q<\sqrt2-1$.
\end{proof}

\begin{lemma}\label{lem:37}
For every $q\in(0,\frac12)$ we have $\cen(\Cq)\cap\bigl(q-q^2,\,q-q^2+q^3-2q^4\bigr)=\emptyset$.
\end{lemma}
\begin{proof}
Take $x=q^4\in\Cq$ and the gap $(q-q^2+q^4,\,q-q^2+q^3-q^4)$ of order $4$; for $\alpha$ in the indicated interval $x+\alpha$ lies in the gap and $x-\alpha<0$.
\end{proof}

\begin{corollary}\label{cor:38}
If $q<\sqrt2-1$, then $\cen(\Cq)\cap\bigl(\bigl(\frac{q^2}{2},q-q^2\bigr)\cup(q-q^2,q-q^2+q^3-2q^4)\bigr)=\emptyset$. If moreover $q-q^2\notin \cen(\Cq)$, then $\cen(\Cq)\cap\bigl(\frac{q^2}{2},q-q^2+q^3-2q^4\bigr)=\emptyset$.
\end{corollary}

The remaining two lemmas transport exclusions between scales. The first one is the self-similarity argument used in \cite{BFHLP} for $q=\frac13$ and in Section~\ref{sec:near}; note the requirement $x+\alpha<1$, which is satisfied by all witnesses produced by Lemmas~\ref{lem:11}--\ref{lem:37} when $d\le1$.

\begin{lemma}[scaling down]\label{lem:scale}
Let $q\in(0,\frac12)$, $\alpha>0$, and suppose there is $x\in\Cq$ with $x-\alpha\notin\Cq$ and $x+\alpha\in(0,1)\setminus\Cq$. Then $x'=q^2x\in\Cq$ satisfies $x'-q^2\alpha\notin\Cq$ and $x'+q^2\alpha\in(0,1)\setminus\Cq$. Consequently $q^{2n}\alpha\notin \cen(\Cq)$ for all $n\ge0$.
\end{lemma}
\begin{proof}
$x'+q^2\alpha=q^2(x+\alpha)\in(0,q^2)\setminus q^2\Cq=(0,q^2)\setminus\Cq$ by \eqref{eq:copies}. If $x-\alpha<0$ then $x'-q^2\alpha<0$; otherwise $x'-q^2\alpha=q^2(x-\alpha)\in[0,q^2)\setminus\Cq$.
\end{proof}

\begin{lemma}[lifting]\label{lem:lift}
Let $q\in(0,\frac12)$ and let $\alpha\in \cen(\Cq)$ satisfy $0<\alpha<q-2q^2$. Then $\alpha/q^2\in \cen(\Cq)$.
\end{lemma}
\begin{proof}
Fix $x\in\Cq$. Then $q^2x\in q^2\Cq\subset\Cq$, so there is $y\in\Cq$ with $|q^2x-y|=\alpha$. We have $y\le q^2x+\alpha\le q^2+\alpha<q-q^2$ and $\Cq\cap(q^2,q-q^2)=\emptyset$, hence $y\le q^2$ and $y\in\Cq\cap[0,q^2]=q^2\Cq$. Thus $y=q^2y'$ with $y'\in\Cq$ and $|x-y'|=\alpha/q^2$.
\end{proof}

\begin{corollary}\label{cor:lift}
Let $q\in(0,\frac12)$. If $\cen(\Cq)\cap[q-2q^2,\frac12]\subset\{q-q^2\}$, then $\cen(\Cq)\subset\{0\}\cup\{q^{2n}(q-q^2):\ n\ge0\}$. In particular, if $\cen(\Cq)\cap[q-2q^2,\frac12]=\emptyset$, then $\cen(\Cq)=\{0\}$.
\end{corollary}
\begin{proof}
Let $\beta\in \cen(\Cq)$, $\beta>0$. Since $\frac12\in\Cq\subset[0,1]$, we have $\cen(\Cq)\subset[0,\frac12]$. Let $n\ge0$ be the least integer with $\beta/q^{2n}\ge q-2q^2$. For $k<n$ we have $\beta/q^{2k}<q-2q^2$, so applying Lemma~\ref{lem:lift} $n$ times we obtain $\beta/q^{2n}\in \cen(\Cq)\cap[q-2q^2,\frac12]\subset\{q-q^2\}$.
\end{proof}
Note that $q-2q^2\ge\frac{q^2}2$ iff $q\le\frac25$; for such $q$ it suffices to exclude the interval $(\frac{q^2}{2},\frac12]$, which is what Lemma~\ref{lem:33} starts with.

\section{Trivial center of distances near $0.4$ and $0.3$}\label{sec:near}

For the model Cantorval $\C=\C_{1/3}$ and its dual $\CC=[0,1]\setminus\interior\C$ the centers of distances were computed in \cite{BFHLP}.
\begin{theorem}[{\cite[Section 3]{BFHLP}}]\label{thm:third}
$\cen(\C)=\{0\}$ and $\cen(\CC)=\{0,\frac23\}$.
\end{theorem}
The first equality is \cite[Theorem 3.11]{BFHLP}; the second one is proved in \cite{BFHLP} directly before Corollary 3.14 there. The proof of the first equality consists of two steps: the interval $(\frac1{18},\frac59)$ is excluded from $\cen(\C)$ by Lemma~\ref{lem:11} and by direct witnesses, and then the exclusion is transported to all smaller scales by the self-similarity of $\C$ (Lemma~\ref{lem:scale}). In this section we show that the same method works for all ratios $q$ in neighbourhoods of $0.4$ and $0.3$. We begin with the two model cases.

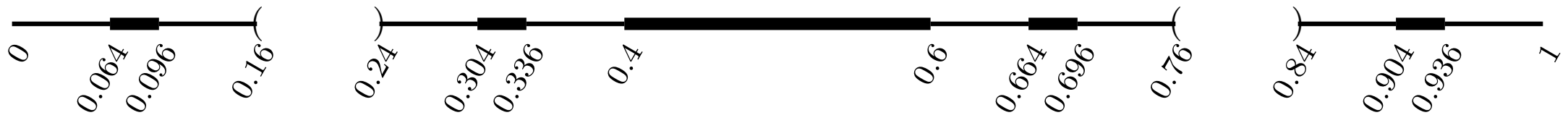
\begin{figure}[H]
\centering
\begin{tikzpicture}[x=1cm,y=1cm]
\draw[line width=1.2pt] (0.0000,0) -- (0.8960,0);
\draw[line width=1.2pt] (1.3440,0) -- (2.2400,0);
\draw[line width=1.2pt] (3.3600,0) -- (4.2560,0);
\draw[line width=1.2pt] (4.7040,0) -- (5.6000,0);
\draw[line width=1.2pt] (8.4000,0) -- (9.2960,0);
\draw[line width=1.2pt] (9.7440,0) -- (10.6400,0);
\draw[line width=1.2pt] (11.7600,0) -- (12.6560,0);
\draw[line width=1.2pt] (13.1040,0) -- (14.0000,0);
\draw[line width=3.2pt] (5.6000,0) -- (8.4000,0);
\draw[line width=3.2pt] (0.8960,0) -- (1.3440,0);
\draw[line width=3.2pt] (4.2560,0) -- (4.7040,0);
\draw[line width=3.2pt] (9.2960,0) -- (9.7440,0);
\draw[line width=3.2pt] (12.6560,0) -- (13.1040,0);
\node at (2.2400,0) {\footnotesize(};
\node at (3.3600,0) {\footnotesize)};
\node at (10.6400,0) {\footnotesize(};
\node at (11.7600,0) {\footnotesize)};
\node[anchor=north east,rotate=60,font=\scriptsize,inner sep=1pt] at (0.0000,-0.1) {$0$};
\node[anchor=north east,rotate=60,font=\scriptsize,inner sep=1pt] at (0.8960,-0.1) {$0.064$};
\node[anchor=north east,rotate=60,font=\scriptsize,inner sep=1pt] at (1.3440,-0.1) {$0.096$};
\node[anchor=north east,rotate=60,font=\scriptsize,inner sep=1pt] at (2.2400,-0.1) {$0.16$};
\node[anchor=north east,rotate=60,font=\scriptsize,inner sep=1pt] at (3.3600,-0.1) {$0.24$};
\node[anchor=north east,rotate=60,font=\scriptsize,inner sep=1pt] at (4.2560,-0.1) {$0.304$};
\node[anchor=north east,rotate=60,font=\scriptsize,inner sep=1pt] at (4.7040,-0.1) {$0.336$};
\node[anchor=north east,rotate=60,font=\scriptsize,inner sep=1pt] at (5.6000,-0.1) {$0.4$};
\node[anchor=north east,rotate=60,font=\scriptsize,inner sep=1pt] at (8.4000,-0.1) {$0.6$};
\node[anchor=north east,rotate=60,font=\scriptsize,inner sep=1pt] at (9.2960,-0.1) {$0.664$};
\node[anchor=north east,rotate=60,font=\scriptsize,inner sep=1pt] at (9.7440,-0.1) {$0.696$};
\node[anchor=north east,rotate=60,font=\scriptsize,inner sep=1pt] at (10.6400,-0.1) {$0.76$};
\node[anchor=north east,rotate=60,font=\scriptsize,inner sep=1pt] at (11.7600,-0.1) {$0.84$};
\node[anchor=north east,rotate=60,font=\scriptsize,inner sep=1pt] at (12.6560,-0.1) {$0.904$};
\node[anchor=north east,rotate=60,font=\scriptsize,inner sep=1pt] at (13.1040,-0.1) {$0.936$};
\node[anchor=north east,rotate=60,font=\scriptsize,inner sep=1pt] at (14.0000,-0.1) {$1$};
\end{tikzpicture}
\caption{The third iteration of $\C_{0.4}$.}\label{fig:q04}
\end{figure}

The geometric Cantorval $\C_{0.4}$ is obtained from the Cantor set $A(1.5\cdot2.5^{-n})$; its longest filled interval is $[0.4,0.6]$ and its third iteration is shown in Figure~\ref{fig:q04}.

\begin{example}\label{ex:04}
The geometric Cantorval $\C_{0.4}$ has trivial center of distances. Since $0.5\in\C_{0.4}\subset[0,1]$, we get $\cen(\C_{0.4})\cap(0.5,\infty)=\emptyset$. By Lemma~\ref{lem:33}, $\cen(\C_{0.4})\cap(0.08,0.24)=\emptyset$. The gap $(a,b)=(0.2656,0.2784)$ of order $4$ and $(c,d)=(0.696,0.904)$ satisfy the assumptions of Lemma~\ref{lem:11} (the components of $\C_{0.4}\cap(c,d)$ have length at most $0.00512<0.0128$, and the interval $(\frac{a+c}2,\frac{b+d}2)=(0.4808,0.5912)$ is contained in $[0.4,0.6]$), so $\cen(\C_{0.4})\cap(0.2088,0.3192)=\emptyset$. Lemma~\ref{lem:11} with $(a,b)=(0.1216,0.1344)$ and the same $(c,d)$ excludes $(0.2808,0.3912)$. Since $x=0.3744=q-q^4\in\C_{0.4}$ and $(0.76,0.84)$ is a gap, we get $\cen(\C_{0.4})\cap(0.3856,0.4656)=\emptyset$, and with $x=0.336=q-q^3$ we get $\cen(\C_{0.4})\cap(0.424,0.504)=\emptyset$. Thus $\cen(\C_{0.4})\cap(0.08,\infty)=\emptyset$. All witnesses $x$ used for $\alpha\le0.5$ satisfy $x+\alpha<1$, so Lemma~\ref{lem:scale} gives $\cen(\C_{0.4})\cap(0.08\cdot0.16^n,\,0.5\cdot0.16^n]=\emptyset$ for every $n\ge0$; hence $\cen(\C_{0.4})=\{0\}$.
\end{example}

By \cite[Theorem 3.7]{BFHLP} the operator $A\mapsto\cen(A)$ is continuous (with respect to the Hausdorff metric) at a compact set $A$ if and only if $A$ has trivial center of distances. Since $q\mapsto\Cq$ is continuous (Proposition~\ref{prop:lip}), there is a neighbourhood of $0.4$ in which $\cen(\Cq)$ is as close to $\{0\}$ as we wish. The following theorem shows that in a neighbourhood of $0.4$ the center is actually trivial. (Note that the continuity of $\cen$ at sets with trivial center does not by itself give this: the operator is only upper semicontinuous in general \cite[Theorem 4.2]{BFHLP}, and a limit of sets with trivial center may have a nontrivial center, e.g. $\{0,1+\frac1n,2\}\to\{0,1,2\}$.)

\begin{theorem}\label{thm:35}
For every $q\in(q_4,q_6)$, where $q_4\approx0.38923$ is the root of $3q^4-2q^3+4q^2-4q+1$ and $q_6\approx0.40303$ is the root of $q^3-q^2-q+\frac12$ in $(0.38,0.41)$, the equality $\cen(\Cq)=\{0\}$ holds. (For the closed interval $[q_4,q_6]$ see Corollary~\ref{cor:endpoints}.)
\end{theorem}
\begin{proof}
Clearly $\frac12\in\Cq$ implies $\cen(\Cq)\cap(\frac12,\infty)=\emptyset$, and Lemma~\ref{lem:33} gives $\cen(\Cq)\cap(\frac{q^2}2,q-q^2)=\emptyset$.

For $q\le q_1\approx0.40838$, the root of $q^4-2q^3+2q^2-3q+1$, the gap $(a,b)=(q-q^2+q^4,\,q-q^2+q^3-q^4)$ of order $4$ and $(c,d)=(1-q+q^2-q^3,\,1-q^2+q^3)$ satisfy the assumptions of Lemma~\ref{lem:11}: $c$ and $d$ are endpoints of $\Cq$-intervals, the components of $\Cq\cap(c,d)$ have length at most $q^4(1-2q)<q^3-2q^4=b-a$ (as $q<\frac12$), and
\[
\Bigl(\frac{a+c}2,\frac{b+d}2\Bigr)=\Bigl(\frac{1-q^3+q^4}{2},\frac{1+q-2q^2+2q^3-q^4}{2}\Bigr)\subset[q,1-q]
\]
exactly when $q\le q_1$. Hence $\bigl(\frac{c-b}2,\frac{d-a}2\bigr)=\bigl(\frac{1-2q+2q^2-2q^3+q^4}{2},\frac{1-q+q^3-q^4}{2}\bigr)$ is disjoint from $\cen(\Cq)$. For $q>q_2\approx0.36110$, the root of $q^4-2q^3+4q^2-4q+1$, its left endpoint is smaller than $q-q^2$, and together with Lemma~\ref{lem:33} we obtain $\cen(\Cq)\cap\bigl(\frac{q^2}2,\frac{1-q+q^3-q^4}{2}\bigr)=\emptyset$.

Now we apply Lemma~\ref{lem:11} to the gap $(a,b)=(q^2-q^3+q^4,\,q^2-q^4)$ and the same $(c,d)$. For $q\le q_1$ the inclusion $\bigl(\frac{a+c}2,\frac{b+d}2\bigr)=\bigl(\frac{1-q+2q^2-2q^3+q^4}2,\frac{1+q^3-q^4}2\bigr)\subset[q,1-q]$ holds, hence $\cen(\Cq)\cap\bigl(\frac{1-q-q^3+q^4}{2},\frac{1-2q^2+2q^3-q^4}{2}\bigr)=\emptyset$. For every $q\in(0,\frac12)$ the two intervals obtained so far overlap, so $\cen(\Cq)\cap\bigl(\frac{q^2}2,\frac{1-2q^2+2q^3-q^4}{2}\bigr)=\emptyset$ for $q\in(q_2,q_1]$.

Next consider $x=q-q^4\in\Cq$ and the gap $(1-q+q^2,1-q^2)$. For $q<q_3\approx0.40671$, the root of $2q^4+q^2-3q+1$, we have $q-q^4<\frac{1-q+q^2}{2}$, so $x-\alpha<0$ and $x+\alpha$ lies in the gap for $\alpha\in(1-2q+q^2+q^4,\,1-q-q^2+q^4)$; this interval is therefore disjoint from $\cen(\Cq)$. For $q>q_4\approx0.38923$ we have $\frac{1-2q^2+2q^3-q^4}{2}>1-2q+q^2+q^4$, which gives $\cen(\Cq)\cap\bigl(\frac{q^2}{2},\,1-q-q^2+q^4\bigr)=\emptyset$ for $q\in(q_4,q_3)$.

Similarly, $y=q-q^3\in\Cq$ with the same gap excludes $(1-2q+q^2+q^3,\,1-q-q^2+q^3)$ (note $y<x<\frac{1-q+q^2}2$). For $q<q_5\approx0.44504$, the root of $q^3-q^2-2q+1$, we have $1-2q+q^2+q^3<1-q-q^2+q^4$, hence $\cen(\Cq)\cap\bigl(\frac{q^2}2,\,1-q-q^2+q^3\bigr)=\emptyset$ for $q\in(q_4,q_3)$.

Finally $1-q-q^2+q^3>\frac12$ iff $q<q_6\approx0.40303$. Altogether $\cen(\Cq)\cap(\frac{q^2}2,\infty)=\emptyset$ for $q\in(q_4,q_6)$. All witnesses used for $\alpha\le\frac12$ satisfy $x+\alpha<1$, so by Lemma~\ref{lem:scale} we get $\cen(\Cq)\cap\bigl(\frac{q^{2n+2}}{2},\frac{q^{2n}}{2}\bigr]=\emptyset$ for all $n\ge0$, and $\cen(\Cq)=\{0\}$.
\end{proof}

\begin{example}\label{ex:03}
Consider $\C_{0.3}$. In \cite{GM} it was shown that $\cen(\C_{0.3})=\{0\}$ (this also follows from Theorem~\ref{thm:39} below). Similarly to Example~\ref{ex:ifs13}, $\C_{0.3}$ is the attractor of $\{f_\sigma(x)=0.09x+\sigma:\sigma\in\Sigma\}$ with $4+\lceil0.3^{-2}\rceil=16$ elements, see Theorem~\ref{thm:ifs}; for instance
\begin{multline*}
\Sigma=\{0,\,0.21,\,0.273,\,0.309,\,0.345,\,0.381,\,0.417,\,0.453,\\
0.489,\,0.525,\,0.561,\,0.597,\,0.601,\,0.637,\,0.7,\,0.91\},
\end{multline*}
see Figure~\ref{fig:cover03}.

\begin{figure}[H]
\centering
\begin{tikzpicture}[x=1cm,y=1cm]
\draw[line width=1.2pt] (0.0000,0) -- (0.1134,0);
\draw[line width=1.2pt] (0.2646,0) -- (0.3780,0);
\draw[line width=1.2pt] (0.8820,0) -- (0.9954,0);
\draw[line width=1.2pt] (1.1466,0) -- (1.2600,0);
\draw[line width=1.2pt] (2.9400,0) -- (3.0534,0);
\draw[line width=1.2pt] (3.2046,0) -- (3.3180,0);
\draw[line width=1.2pt] (3.8220,0) -- (3.9354,0);
\draw[line width=1.2pt] (4.0866,0) -- (4.2000,0);
\draw[line width=1.2pt] (9.8000,0) -- (9.9134,0);
\draw[line width=1.2pt] (10.0646,0) -- (10.1780,0);
\draw[line width=1.2pt] (10.6820,0) -- (10.7954,0);
\draw[line width=1.2pt] (10.9466,0) -- (11.0600,0);
\draw[line width=1.2pt] (12.7400,0) -- (12.8534,0);
\draw[line width=1.2pt] (13.0046,0) -- (13.1180,0);
\draw[line width=1.2pt] (13.6220,0) -- (13.7354,0);
\draw[line width=1.2pt] (13.8866,0) -- (14.0000,0);
\draw[line width=3.2pt] (4.2000,0) -- (9.8000,0);
\draw[line width=3.2pt] (0.3780,0) -- (0.8820,0);
\draw[line width=3.2pt] (3.3180,0) -- (3.8220,0);
\draw[line width=3.2pt] (10.1780,0) -- (10.6820,0);
\draw[line width=3.2pt] (13.1180,0) -- (13.6220,0);
\node[left=2pt,font=\scriptsize] at (0,0) {$\hat C_{0.3}$};
\node[above=3pt,font=\scriptsize] at (0.0000,0) {$0$};
\node[above=3pt,font=\scriptsize] at (1.2600,0) {$0.09$};
\node[above=3pt,font=\scriptsize] at (2.9400,0) {$0.21$};
\node[above=3pt,font=\scriptsize] at (4.2000,0) {$0.3$};
\node[above=3pt,font=\scriptsize] at (9.8000,0) {$0.7$};
\node[above=3pt,font=\scriptsize] at (11.0600,0) {$0.79$};
\node[above=3pt,font=\scriptsize] at (12.7400,0) {$0.91$};
\node[above=3pt,font=\scriptsize] at (14.0000,0) {$1$};
\draw[line width=0.8pt] (0.0000,-0.5) -- (0.1134,-0.5);
\draw[line width=0.8pt] (0.2646,-0.5) -- (0.3780,-0.5);
\draw[line width=0.8pt] (0.8820,-0.5) -- (0.9954,-0.5);
\draw[line width=0.8pt] (1.1466,-0.5) -- (1.2600,-0.5);
\draw[line width=2.4pt] (0.3780,-0.5) -- (0.8820,-0.5);
\node[below=1pt,font=\tiny] at (0.6300,-0.5) {$0$};
\draw[line width=0.8pt] (2.9400,-0.9199999999999999) -- (3.0534,-0.9199999999999999);
\draw[line width=0.8pt] (3.2046,-0.9199999999999999) -- (3.3180,-0.9199999999999999);
\draw[line width=0.8pt] (3.8220,-0.9199999999999999) -- (3.9354,-0.9199999999999999);
\draw[line width=0.8pt] (4.0866,-0.9199999999999999) -- (4.2000,-0.9199999999999999);
\draw[line width=2.4pt] (3.3180,-0.9199999999999999) -- (3.8220,-0.9199999999999999);
\node[below=1pt,font=\tiny] at (3.5700,-0.9199999999999999) {$0.21$};
\draw[line width=0.8pt] (3.8220,-1.3399999999999999) -- (3.9354,-1.3399999999999999);
\draw[line width=0.8pt] (4.0866,-1.3399999999999999) -- (4.2000,-1.3399999999999999);
\draw[line width=0.8pt] (4.7040,-1.3399999999999999) -- (4.8174,-1.3399999999999999);
\draw[line width=0.8pt] (4.9686,-1.3399999999999999) -- (5.0820,-1.3399999999999999);
\draw[line width=2.4pt] (4.2000,-1.3399999999999999) -- (4.7040,-1.3399999999999999);
\node[below=1pt,font=\tiny] at (4.4520,-1.3399999999999999) {$0.273$};
\draw[line width=0.8pt] (4.3260,-1.76) -- (4.4394,-1.76);
\draw[line width=0.8pt] (4.5906,-1.76) -- (4.7040,-1.76);
\draw[line width=0.8pt] (5.2080,-1.76) -- (5.3214,-1.76);
\draw[line width=0.8pt] (5.4726,-1.76) -- (5.5860,-1.76);
\draw[line width=2.4pt] (4.7040,-1.76) -- (5.2080,-1.76);
\node[below=1pt,font=\tiny] at (4.9560,-1.76) {$0.309$};
\draw[line width=0.8pt] (4.8300,-0.5) -- (4.9434,-0.5);
\draw[line width=0.8pt] (5.0946,-0.5) -- (5.2080,-0.5);
\draw[line width=0.8pt] (5.7120,-0.5) -- (5.8254,-0.5);
\draw[line width=0.8pt] (5.9766,-0.5) -- (6.0900,-0.5);
\draw[line width=2.4pt] (5.2080,-0.5) -- (5.7120,-0.5);
\node[below=1pt,font=\tiny] at (5.4600,-0.5) {$0.345$};
\draw[line width=0.8pt] (5.3340,-0.9199999999999999) -- (5.4474,-0.9199999999999999);
\draw[line width=0.8pt] (5.5986,-0.9199999999999999) -- (5.7120,-0.9199999999999999);
\draw[line width=0.8pt] (6.2160,-0.9199999999999999) -- (6.3294,-0.9199999999999999);
\draw[line width=0.8pt] (6.4806,-0.9199999999999999) -- (6.5940,-0.9199999999999999);
\draw[line width=2.4pt] (5.7120,-0.9199999999999999) -- (6.2160,-0.9199999999999999);
\node[below=1pt,font=\tiny] at (5.9640,-0.9199999999999999) {$0.381$};
\draw[line width=0.8pt] (5.8380,-1.3399999999999999) -- (5.9514,-1.3399999999999999);
\draw[line width=0.8pt] (6.1026,-1.3399999999999999) -- (6.2160,-1.3399999999999999);
\draw[line width=0.8pt] (6.7200,-1.3399999999999999) -- (6.8334,-1.3399999999999999);
\draw[line width=0.8pt] (6.9846,-1.3399999999999999) -- (7.0980,-1.3399999999999999);
\draw[line width=2.4pt] (6.2160,-1.3399999999999999) -- (6.7200,-1.3399999999999999);
\node[below=1pt,font=\tiny] at (6.4680,-1.3399999999999999) {$0.417$};
\draw[line width=0.8pt] (6.3420,-1.76) -- (6.4554,-1.76);
\draw[line width=0.8pt] (6.6066,-1.76) -- (6.7200,-1.76);
\draw[line width=0.8pt] (7.2240,-1.76) -- (7.3374,-1.76);
\draw[line width=0.8pt] (7.4886,-1.76) -- (7.6020,-1.76);
\draw[line width=2.4pt] (6.7200,-1.76) -- (7.2240,-1.76);
\node[below=1pt,font=\tiny] at (6.9720,-1.76) {$0.453$};
\draw[line width=0.8pt] (6.8460,-0.5) -- (6.9594,-0.5);
\draw[line width=0.8pt] (7.1106,-0.5) -- (7.2240,-0.5);
\draw[line width=0.8pt] (7.7280,-0.5) -- (7.8414,-0.5);
\draw[line width=0.8pt] (7.9926,-0.5) -- (8.1060,-0.5);
\draw[line width=2.4pt] (7.2240,-0.5) -- (7.7280,-0.5);
\node[below=1pt,font=\tiny] at (7.4760,-0.5) {$0.489$};
\draw[line width=0.8pt] (7.3500,-0.9199999999999999) -- (7.4634,-0.9199999999999999);
\draw[line width=0.8pt] (7.6146,-0.9199999999999999) -- (7.7280,-0.9199999999999999);
\draw[line width=0.8pt] (8.2320,-0.9199999999999999) -- (8.3454,-0.9199999999999999);
\draw[line width=0.8pt] (8.4966,-0.9199999999999999) -- (8.6100,-0.9199999999999999);
\draw[line width=2.4pt] (7.7280,-0.9199999999999999) -- (8.2320,-0.9199999999999999);
\node[below=1pt,font=\tiny] at (7.9800,-0.9199999999999999) {$0.525$};
\draw[line width=0.8pt] (7.8540,-1.3399999999999999) -- (7.9674,-1.3399999999999999);
\draw[line width=0.8pt] (8.1186,-1.3399999999999999) -- (8.2320,-1.3399999999999999);
\draw[line width=0.8pt] (8.7360,-1.3399999999999999) -- (8.8494,-1.3399999999999999);
\draw[line width=0.8pt] (9.0006,-1.3399999999999999) -- (9.1140,-1.3399999999999999);
\draw[line width=2.4pt] (8.2320,-1.3399999999999999) -- (8.7360,-1.3399999999999999);
\node[below=1pt,font=\tiny] at (8.4840,-1.3399999999999999) {$0.561$};
\draw[line width=0.8pt] (8.3580,-1.76) -- (8.4714,-1.76);
\draw[line width=0.8pt] (8.6226,-1.76) -- (8.7360,-1.76);
\draw[line width=0.8pt] (9.2400,-1.76) -- (9.3534,-1.76);
\draw[line width=0.8pt] (9.5046,-1.76) -- (9.6180,-1.76);
\draw[line width=2.4pt] (8.7360,-1.76) -- (9.2400,-1.76);
\node[below=1pt,font=\tiny] at (8.9880,-1.76) {$0.597$};
\draw[line width=0.8pt] (8.4140,-0.5) -- (8.5274,-0.5);
\draw[line width=0.8pt] (8.6786,-0.5) -- (8.7920,-0.5);
\draw[line width=0.8pt] (9.2960,-0.5) -- (9.4094,-0.5);
\draw[line width=0.8pt] (9.5606,-0.5) -- (9.6740,-0.5);
\draw[line width=2.4pt] (8.7920,-0.5) -- (9.2960,-0.5);
\node[below=1pt,font=\tiny] at (9.0440,-0.5) {$0.601$};
\draw[line width=0.8pt] (8.9180,-0.9199999999999999) -- (9.0314,-0.9199999999999999);
\draw[line width=0.8pt] (9.1826,-0.9199999999999999) -- (9.2960,-0.9199999999999999);
\draw[line width=0.8pt] (9.8000,-0.9199999999999999) -- (9.9134,-0.9199999999999999);
\draw[line width=0.8pt] (10.0646,-0.9199999999999999) -- (10.1780,-0.9199999999999999);
\draw[line width=2.4pt] (9.2960,-0.9199999999999999) -- (9.8000,-0.9199999999999999);
\node[below=1pt,font=\tiny] at (9.5480,-0.9199999999999999) {$0.637$};
\draw[line width=0.8pt] (9.8000,-1.3399999999999999) -- (9.9134,-1.3399999999999999);
\draw[line width=0.8pt] (10.0646,-1.3399999999999999) -- (10.1780,-1.3399999999999999);
\draw[line width=0.8pt] (10.6820,-1.3399999999999999) -- (10.7954,-1.3399999999999999);
\draw[line width=0.8pt] (10.9466,-1.3399999999999999) -- (11.0600,-1.3399999999999999);
\draw[line width=2.4pt] (10.1780,-1.3399999999999999) -- (10.6820,-1.3399999999999999);
\node[below=1pt,font=\tiny] at (10.4300,-1.3399999999999999) {$0.7$};
\draw[line width=0.8pt] (12.7400,-1.76) -- (12.8534,-1.76);
\draw[line width=0.8pt] (13.0046,-1.76) -- (13.1180,-1.76);
\draw[line width=0.8pt] (13.6220,-1.76) -- (13.7354,-1.76);
\draw[line width=0.8pt] (13.8866,-1.76) -- (14.0000,-1.76);
\draw[line width=2.4pt] (13.1180,-1.76) -- (13.6220,-1.76);
\node[below=1pt,font=\tiny] at (13.3700,-1.76) {$0.91$};
\end{tikzpicture}
\caption{The fourth iteration of $\C_{0.3}$ (top) and the sixteen copies $0.09\,\C_{0.3}+\sigma$, $\sigma\in\Sigma$, covering it (drawn in four rows, with the second iteration of each copy).}\label{fig:cover03}
\end{figure}
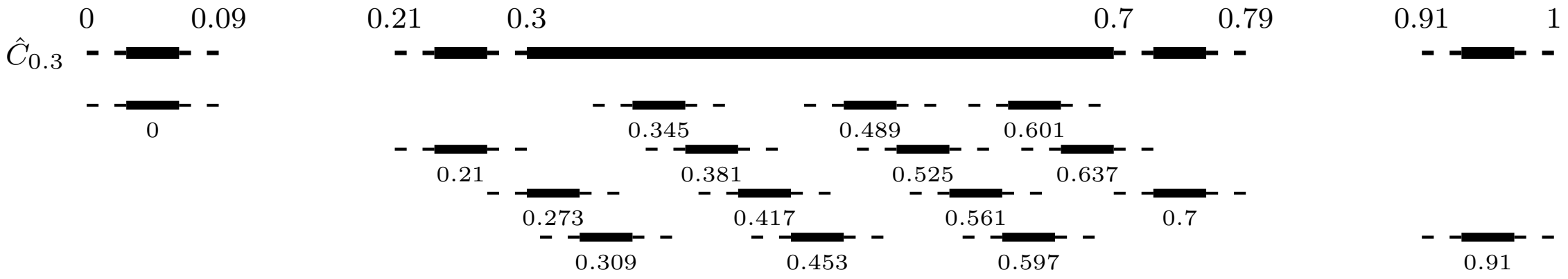

\noindent Since $0.3^{-2}$ is not an integer, the $12$ solid parts $[\sigma+0.027,\sigma+0.063]$ of length $0.036$ covering the middle interval $[0.3,0.7]$ of length $0.4$ cannot intersect only at endpoints: for our $\Sigma$ both $(0.09\C_{0.3}+0.597)\cap(0.09\C_{0.3}+0.601)$ and $(0.09\C_{0.3}+0.601)\cap(0.09\C_{0.3}+0.637)$ contain intervals. The number $0.601$ can be replaced by any number from $[0.601,0.61]$. More generally, every set $\Sigma'=\{0,0.21,0.273,0.637,0.7,0.91\}\cup\{\sigma_1,\dots,\sigma_n\}$ with $0.3\le\sigma_1\le\dots\le\sigma_n\le0.61$ such that any two consecutive terms of the sequence $0.273,\sigma_1,\dots,\sigma_n,0.637$ differ by at most $0.036$ generates the same attractor: the copies with $\sigma\in[0.3,0.61]$ lie in the middle interval $[0.3,0.7]$, and under this condition the solid parts cover it. (It is not enough to assume that the translations form a $0.036$-net of $[0.273,0.637]$: for $\{\sigma_1,\dots,\sigma_5\}=\{0.345,0.417,0.489,0.561,0.601\}$ the point $0.354\in\C_{0.3}$ belongs to no copy, since in the two copies which could contain it its coordinates are $0.9$ and $0.1$, and both lie in gaps.) Thus $\C_{0.3}=S_\Sigma(0.09^{n-1})$, and by Fact~\ref{fact:P} the set $\Sigma$, as well as every alternative set $\Sigma'$, has trivial center of distances.
\end{example}

\begin{theorem}\label{thm:39}
For every $q\in(q_2,q_3)$, where $q_2\approx0.29560$ is the root of $q^4+2q^2-4q+1$ and $q_3\approx0.31111$ is the root of $q^4-2q^3-2q^2+4q-1$ in $(0.29,0.32)$, the equality $\cen(\Cq)=\{0\}$ holds. (For the closed interval see Corollary~\ref{cor:endpoints}.)
\end{theorem}
\begin{proof}
By Corollary~\ref{cor:38}, $\cen(\Cq)\cap\bigl((\frac{q^2}2,q-q^2)\cup(q-q^2,q-q^2+q^3-2q^4)\bigr)=\emptyset$.

The gap $(a,b)=(q-q^3+q^4,\,q-q^4)$ of order $4$ and the interval $(c,d)=(1-q,\,1-q+q^3)$ satisfy the assumptions of Lemma~\ref{lem:11}: indeed $\frac{a+c}2=\frac{1-q^3+q^4}2\ge q$ and $\frac{b+d}2=\frac{1+q^3-q^4}{2}\le1-q$ for $q\le q_1\approx0.47221$, the root of $q^4-q^3-2q+1$, and the components of $\Cq\cap(c,d)$ have length at most $q^4(1-2q)<q^3-2q^4$. Hence $\cen(\Cq)\cap\bigl(\frac{1-2q+q^4}{2},\frac{1-2q+2q^3-q^4}{2}\bigr)=\emptyset$. We have $q-q^2\in\bigl(\frac{1-2q+q^4}{2},\frac{1-2q+2q^3-q^4}{2}\bigr)$ exactly for $q\in(q_2,q_3)$. Hence $q-q^2\notin \cen(\Cq)$ and by the second part of Corollary~\ref{cor:38}, $\cen(\Cq)\cap\bigl(\frac{q^2}2,\,q-q^2+q^3-2q^4\bigr)=\emptyset$.

The filled interval $[a,b]=[q^3,q^2-q^3]$ and the gap $(c,d)=(q-q^3+q^4,\,q-q^4)$ satisfy the assumptions of the first part of Corollary~\ref{cor:32} (here $c>2b$ since $1-2q+q^2+q^3>0$), so $\cen(\Cq)\cap(c-b,d-a)=\cen(\Cq)\cap(q-q^2+q^4,\,q-q^3-q^4)=\emptyset$. Since $q-q^2+q^3-2q^4>q-q^2+q^4$ for $q<\frac13$, we obtain $\cen(\Cq)\cap(\frac{q^2}2,\,q-q^3-q^4)=\emptyset$ for $q\in(q_2,q_3)$.

Now we use Lemma~\ref{lem:11} for the gap $(a,b)=(q^2,q-q^2)$ and $(c,d)=(1-q,1)$. The assumptions hold for $q\le\frac{3-\sqrt5}{2}\approx0.382$, since $\frac{a+c}2=\frac{1-q+q^2}{2}\ge q$ and $\frac{b+d}2=\frac{1+q-q^2}2\le1-q$ are both equivalent to $q^2-3q+1\ge0$, and the components of $\Cq\cap(1-q,1)$ have length at most $q^2-2q^3<q-2q^2$. Hence $\cen(\Cq)\cap\bigl(\frac{1-2q+q^2}{2},\frac{1-q^2}{2}\bigr)=\emptyset$. The inequality $q-q^3-q^4>\frac{1-2q+q^2}{2}$ holds for $q>q_4\approx0.28526$, the root of $2q^4+2q^3+q^2-4q+1$, so $\cen(\Cq)\cap\bigl(\frac{q^2}2,\frac{1-q^2}2\bigr)=\emptyset$ for $q\in(q_2,q_3)$.

In the last step we use Lemma~\ref{lem:31} with $[a,b]=[q,\frac{1-q+q^2}{2}]\subset[q,1-q]$ and $c=1-q^2$, so that $(2b,c)=(1-q+q^2,1-q^2)$ is a gap: $\cen(\Cq)\cap(b,c-a)=\cen(\Cq)\cap\bigl(\frac{1-q+q^2}{2},\,1-q-q^2\bigr)=\emptyset$. Since $\frac{1-q^2}2>\frac{1-q+q^2}{2}$ for $q<\frac12$, we get $\cen(\Cq)\cap(\frac{q^2}2,1-q-q^2)=\emptyset$ for $q\in(q_2,q_3)$, and $1-q-q^2>\frac12$ for $q<\frac{\sqrt3-1}{2}\approx0.366$. Hence $\cen(\Cq)\cap(\frac{q^2}2,\infty)=\emptyset$. Since $q-2q^2>\frac{q^2}2$, Corollary~\ref{cor:lift} (or Lemma~\ref{lem:scale}) completes the proof.
\end{proof}

\begin{remark}
The proof of Theorem~\ref{thm:39} contains one step which is not needed for $q$ close to $0.4$: the exclusion of the point $q-q^2$ itself. This point is the right endpoint of one of the two longest gaps $(q^2,q-q^2)$, $(1-q+q^2,1-q^2)$ of $\Cq$, so by the Third Gap Lemma~\ref{lem:thirdgap} it would have to be a term of every sequence representing $\Cq$ as an achievement set. Sections~\ref{sec:struct}--\ref{sec:E} show that $q-q^2$ is in fact the only candidate for a nontrivial element of $\cen(\Cq)$ in a large range of $q$, and that it \emph{does} belong to $\cen(\Cq)$ for some $q$ slightly larger than $q_3$.
\end{remark}

\section{Small ratios: nontrivial centers of distances}\label{sec:small}

Not every geometric Cantorval has a trivial center of distances; for small $q$ we have the following results. We start with the general observation that scales down elements of the center.

\begin{theorem}\label{thm:316}
Let $q\in(0,\frac12)$ and $\alpha\in \cen(\Cq)$. If $q^2\alpha\le\frac12-q$, then $q^2\alpha\in \cen(\Cq)$. In particular, if $q\le Q\approx0.42385$, the root of $q^3+q-\frac12$, and $\alpha\in \cen(\Cq)$, $\alpha\le q$, then $q^{2n}\alpha\in \cen(\Cq)$ for all $n\ge0$.
\end{theorem}
\begin{proof}
By \eqref{eq:ss} the set $\Cq$ is the union of four translates of $q^2\Cq$ and of the interval $[q,1-q]$. By Facts~\ref{fact:scal} and \ref{fact:trans}, $q^2\alpha$ belongs to the center of distances of each of the translates, and $q^2\alpha\in \cen([q,1-q])=[0,\frac12-q]$ by assumption. Fact~\ref{fact:union} gives $q^2\alpha\in \cen(\Cq)$. If $\alpha\le q$ and $q\le Q$, then $q^2\alpha\le q^3\le\frac12-q$, and the same holds for $q^{2n}\alpha$.
\end{proof}

\begin{theorem}\label{thm:310}
If $q\le\frac{2-\sqrt2}{2}\approx0.29289$, then $q^{2n}\,q(1-q)\in \cen(\Cq)$ for all $n\ge0$.
\end{theorem}
\begin{proof}
By Theorem~\ref{thm:316} it is enough to show that $\alpha=q(1-q)=q-q^2\in \cen(\Cq)$. By \eqref{eq:copies}, $(\Cq\cap[0,q^2])+\alpha=\Cq\cap[q-q^2,q]$, so the points of $\Cq\cap([0,q^2]\cup P_L)$ have partners at distance $\alpha$. The inequality $q\le\frac{2-\sqrt2}{2}$ is equivalent to $q-q^2\le\frac12-q$, i.e. $\alpha$ is at most half the length of the middle interval $[q,1-q]$. Hence $x+\alpha\in[q,1-q]$ for $x\in[q,\frac12]$ and $x-\alpha\in[q,1-q]$ for $x\in[\frac12,1-q]$. For $x\in\Cq\cap[1-q,1]$ the argument is symmetric.
\end{proof}

For even smaller $q$ the center of distances contains intervals.
\begin{theorem}\label{thm:311}
If $q\le\frac14$, then $\cen(\Cq)\supset\bigcup_{n\ge0}q^{2n}\,[q,\frac12-q]$.
\end{theorem}
\begin{proof}
Fix $\alpha\in[q,\frac12-q]$. If $x\in\Cq\cap[0,\frac12]$, then $x+\alpha\in[q,1-q]\subset\Cq$; if $x\in\Cq\cap[\frac12,1]$, then $x-\alpha\in[q,1-q]$. Hence $[q,\frac12-q]\subset \cen(\Cq)$, and Theorem~\ref{thm:316} (with $q^2\alpha\le\frac12-q$) gives the scaled copies.
\end{proof}

\begin{lemma}\label{lem:312}
For every $n\ge2$ the equation $2q^n-4q+1=0$ has a unique solution $q_n$ in $[\frac14,1]$; the sequence $(q_n)$ is decreasing and tends to $\frac14$, e.g. $q_2=\frac{2-\sqrt2}2\approx0.29289$, $q_3\approx0.25865$, $q_4\approx0.25202$.
\end{lemma}
\begin{proof}
Let $f_n(q)=2q^n-4q+1$. On $[\frac14,\frac12]$ we have $f_n'(q)=2nq^{n-1}-4\le n2^{2-n}-4<0$, so $f_n$ is decreasing there, with $f_n(\frac14)=2\cdot4^{-n}>0$ and $f_n(\frac12)=2^{1-n}-1<0$; on $[\frac12,1]$ we have $f_n(q)\le2q-4q+1=1-2q\le0$ with equality impossible for $n\ge2$. The remaining claims are clear.
\end{proof}

\begin{theorem}\label{thm:313}
If $q\le q_n$, then $q-q^n\in \cen(\Cq)$.
\end{theorem}
\begin{proof}
Let $\alpha=q-q^n$. Note that $f_n(q)\ge0$ iff $q\le q_n$ (for $q<\frac14$ trivially $f_n(q)>0$). If $x\in\Cq\cap[0,q^n]$, then $x+\alpha\in\Cq\cap[q-q^n,q]$, because $[0,q^n]$ and $[q-q^n,q]$ are segments of the same order $n$ and $\Cq\cap[0,q^n]+(q-q^n)=\Cq\cap[q-q^n,q]$. If $x\in\Cq\cap[q^n,q]$, then $x+\alpha\in[q,2q-q^n]\subset[q,1-q]$, since $3q-q^n\le1$ follows from $f_n(q)\ge0$ and $q^n\le q$. If $x\in[q,\frac12]$, then $x+\alpha\le\frac12+q-q^n\le1-q$, which is equivalent to $f_n(q)\ge0$, and if $x\in[\frac12,1-q]$, then $x-\alpha\ge\frac12-q+q^n\ge q$ by the same inequality. The case $x\in[1-q,1]$ follows by symmetry.
\end{proof}

\begin{corollary}\label{cor:314}
For every $q\le q_n$ we have $q-q^m\in \cen(\Cq)$ for all $m\le n$.
\end{corollary}
\begin{corollary}\label{cor:315}
For every $n\ge2$ we have $q-q^n\in \cen(\C_{1/4})$ and, by Theorem~\ref{thm:316}, $q^{2k}(q-q^n)\in \cen(\C_{1/4})$ for all $k\ge0$, $q=\frac14$.
\end{corollary}

\begin{lemma}\label{lem:318}
$\frac{17}{64}\in \cen(\C_{1/4})$.
\end{lemma}
\begin{proof}
For $x\in[0,\frac{31}{64}]$ we have $x+\frac{17}{64}\in[\frac{17}{64},\frac34]\subset[\frac14,\frac34]\subset\C_{1/4}$. For $x\in(\frac{31}{64},\frac{32}{64}]$ we have $x-\frac{17}{64}\in(\frac{14}{64},\frac{15}{64}]\subset[\frac{13}{64},\frac{15}{64}]\subset\C_{1/4}$, the latter being a filled interval of order $3$. The case $x\in(\frac12,1]$ follows by symmetry.
\end{proof}

\begin{lemma}\label{lem:319}
For every $n\ge1$ we have $\frac14+(\frac14)^{2n+1}\in \cen(\C_{1/4})$, and for every $n\ge0$ we have $\bigl(\frac14+(\frac14)^{2n+2},\,\frac14+3(\frac14)^{2n+2}\bigr)\cap \cen(\C_{1/4})=\emptyset$.
\end{lemma}
\begin{proof}
Let $q=\frac14$, $n\ge1$ and $\alpha=q+q^{2n+1}$. For $x\in[0,\frac12-q^{2n+1}]$ we have $x+\alpha\in[\alpha,\frac34]\subset[\frac14,\frac34]$. For $x\in(\frac12-q^{2n+1},\frac12]$ we have $x-\alpha\in(q-2q^{2n+1},\,q-q^{2n+1}]\subset[q-3q^{2n+1},\,q-q^{2n+1}]=[q-q^{2n}+q^{2n+1},\,q-q^{2n+1}]$, which is the filled interval of order $2n+1$ inside the segment $[q-q^{2n},q]$. By symmetry $\alpha\in \cen(\C_{1/4})$. For the second part note that $(q-3q^{2n+2},q-q^{2n+2})=(q-q^{2n+1}+q^{2n+2},q-q^{2n+2})$ and $(\frac34+q^{2n+2},\frac34+3q^{2n+2})$ are gaps of order $2n+2$; for $x=\frac12$ both $x\pm\alpha$ lie in these gaps when $\alpha\in(\frac14+q^{2n+2},\frac14+3q^{2n+2})$. (The first statement fails for $n=0$: we have $\frac12\notin\cen(\C_{1/4})$, because for $x=\frac38\in\C_{1/4}$ the point $x-\frac12$ is negative and $x+\frac12=\frac78$ lies in the gap $(\frac{13}{16},\frac{15}{16})$.)
\end{proof}

\begin{lemma}\label{lem:320}
For $n\ge1$ let $q_n'$ be the unique root in $[\frac14,\frac12]$ of $1-4q+q^{2n}-3q^{2n+1}$ (e.g. $q_1'\approx0.25384$, $q_2'\approx0.25024$, $q_3'\approx0.25002$; the sequence $(q'_n)$ decreases to $\frac14$). Then $q+q^{2n+1}\in \cen(\Cq)$ for every $q\in[\frac14,q_n']$.
\end{lemma}
\begin{proof}
Let $\alpha=q+q^{2n+1}$. For $x\in[0,1-2q-q^{2n+1}]$ we have $x+\alpha\in[q,1-q]$. For $x\in(1-2q-q^{2n+1},\frac12]$ we have $x-\alpha\in(1-3q-2q^{2n+1},\,\frac12-q-q^{2n+1}]\subset[q-q^{2n}+q^{2n+1},\,q-q^{2n+1}]$, the filled interval of order $2n+1$ in $[q-q^{2n},q]$: the left inequality is $1-4q+q^{2n}-3q^{2n+1}\ge0$, i.e. $q\le q_n'$, and the right one is $q\ge\frac14$. Symmetry completes the proof.
\end{proof}

\begin{lemma}\label{lem:321}
For every $n\ge1$ we have $\frac14+(\frac14)^{2n}\notin \cen(\C_{1/4})$.
\end{lemma}
\begin{proof}
Let $q=\frac14$ and $\alpha=q+q^{2n}$. We use the gaps $(q-q^{2n-1}+q^{2n},\,q-q^{2n})$ and $(1-q+q^{2n+2},\,1-q+q^{2n+1}-q^{2n+2})$ of orders $2n$ and $2n+2$. For $x=\frac12-q^{2n}+2q^{2n+2}\in[q,1-q]$ we have $x-\alpha=\frac12-q-2q^{2n}+2q^{2n+2}$, which is smaller than $q-q^{2n}$ and larger than $q-q^{2n-1}+q^{2n}$ (the latter is equivalent to $1-3q+2q^3>0$), so $x-\alpha$ lies in the first gap; moreover $x+\alpha=\frac12+q+2q^{2n+2}=1-q+2q^{2n+2}$ lies in the second gap because $3q^{2n+2}<q^{2n+1}$. Hence $\alpha\notin \cen(\C_{1/4})$.
\end{proof}

\begin{corollary}\label{cor:322}
For $n\ge1$ let $q_n''$ be the unique root in $(\frac14,\frac13)$ of $1-4q+2q^{2n+1}-6q^{2n+2}$ (e.g. $q_1''\approx0.251952$, $q_2''\approx0.250122$, $q_3''\approx0.250008$; the sequence $(q_n'')$ decreases to $\frac14$). Then $q+q^{2n}\notin \cen(\Cq)$ for every $q\in[\frac14,q_n'')$.
\end{corollary}
\begin{proof}
We repeat the proof of Lemma~\ref{lem:321} for a variable $q\in[\frac14,\frac13)$. Let $\alpha=q+q^{2n}$ and $x=\frac12-q^{2n}+2q^{2n+2}$; then $x\in[q,1-q]$, because $x<\frac12$ and $\frac12-q\ge\frac16>q^2\ge q^{2n}(1-2q^2)$. The point $x-\alpha=\frac12-q-2q^{2n}+2q^{2n+2}$ lies in the gap $(q-q^{2n-1}+q^{2n},\,q-q^{2n})$ of order $2n$ iff
\[
f_1(q):=\tfrac12-2q+q^{2n-1}-3q^{2n}+2q^{2n+2}>0\qquad\text{and}\qquad \tfrac12-2q-q^{2n}+2q^{2n+2}<0,
\]
and the point $x+\alpha=\frac12+q+2q^{2n+2}$ lies in the gap $(1-q+q^{2n+2},\,1-q+q^{2n+1}-q^{2n+2})$ of order $2n+2$ iff
\[
2q-\tfrac12+q^{2n+2}>0\qquad\text{and}\qquad f_4(q):=\tfrac12-2q+q^{2n+1}-3q^{2n+2}>0 .
\]
The second and the third inequality hold for all $q\ge\frac14$. Moreover $f_1-f_4=q^{2n-1}(1-3q-q^2+5q^3)>0$ on $[\frac14,\frac13]$, so it suffices to have $f_4(q)>0$. The function $f_4$ is decreasing on $[\frac14,\frac13]$, since $f_4'(q)=-2+(2n+1)q^{2n}-(6n+6)q^{2n+1}<-2+\frac13$; further $f_4(\frac14)=4^{-2n-2}>0$ and $f_4(\frac13)=-\frac16$. Hence $f_4(q)>0$ iff $q<q_n''$, where $q_n''$ is the root of $2f_4=1-4q+2q^{2n+1}-6q^{2n+2}$. Finally, $f_4(q)=\frac12-2q+q^{2n+1}(1-3q)$ decreases with $n$ for every fixed $q\in(\frac14,\frac13)$, so the sequence $(q_n'')$ is decreasing, and $4q_n''-1=2(q_n'')^{2n+1}(1-3q_n'')\to0$.
\end{proof}

For $q<\frac14$ Theorem~\ref{thm:311} gives $[q,\frac12-q]\subset \cen(\Cq)$, so the center of distances contains all but finitely many of the terms $q+q^n$, $n\ge2$, and for $q\le\frac15$ all of them. The value $q=\frac14$ is not the barrier for having intervals in the center of distances: using a filled interval of order $3$ close to the middle interval one obtains the following.

\begin{theorem}\label{thm:323}
$\cen(\C_{1/4})\supset[0.265625,\,0.2734375]=[\frac{17}{64},\frac{35}{128}]$.
\end{theorem}
\begin{proof}
We use the filled interval $[\frac{13}{64},\frac{15}{64}]$ of order $3$. Fix $\alpha\in[\frac{17}{64},\frac{35}{128}]$. For $x\in[\frac{61}{128},\frac12]$ we have $x-\alpha\in[\frac{13}{64},\frac{15}{64}]\subset\C_{1/4}$, and for $x\in[0,\frac{61}{128}]$ we have $x+\alpha\in[\frac{17}{64},\frac34]\subset[\frac14,\frac34]$. The case $x\in[\frac12,1]$ follows by symmetry.
\end{proof}

\begin{theorem}\label{thm:324}
If $1-4q+2q^3>0$, i.e. $q<q_3\approx0.258652$ (Lemma~\ref{lem:312}), then
\[
\cen(\Cq)\supset\Bigl[\frac{1-2q+2q^3}{2},\ \frac{1-2q+q^2-q^3}{2}\Bigr].
\]
\end{theorem}
\begin{proof}
The filled interval $[q-q^2+q^3,\,q-q^3]$ of order $3$ lies in $\Cq$. Fix $\alpha$ in the indicated interval. For $x\in[\frac{1-q^2+q^3}2,\frac12]$ we have
\[
x-\alpha\in\Bigl[\frac{1-q^2+q^3}2-\frac{1-2q+q^2-q^3}2,\ \frac12-\frac{1-2q+2q^3}2\Bigr]=[q-q^2+q^3,\,q-q^3]\subset\Cq,
\]
and for $x\in[0,\frac{1-q^2+q^3}2]$ we have $x+\alpha\in[\frac{1-2q+2q^3}2,\,1-q]\subset[q,1-q]$, where $\frac{1-2q+2q^3}2\ge q$ is the assumption. Symmetry completes the proof. (For $q=\frac14$ the interval is $[\frac{17}{64},\frac{35}{128}]$ of Theorem~\ref{thm:323}.)
\end{proof}

\section{The structure of $\cen(\Cq)$ for $q\in[0.276,\,0.474]$}\label{sec:struct}

In this section we prove that, for $q$ in a range containing $[0.28,0.47]$, the right endpoint $q-q^2$ of the gap $(q^2,q-q^2)$ is the only distance in $[q-2q^2,\frac12]$ which can belong to $\cen(\Cq)$. The proof is a uniform (in $q$) version of the arguments of Section~\ref{sec:near}. It uses Lemma~\ref{lem:W}, applied to six finite sequences of witnesses, each of which works on a whole range of $q$, and the scaling Lemma~\ref{lem:scale}.

By a \emph{triple} we mean $t=(I,G_1,G_2)$, where $I=[p,r]$ is a filled interval of $\Cq$ or a point of $\Cq$ (then $p=r$), $G_1=(a,b)$ is a gap of $\Cq$ or $(-\infty,0)$, and $G_2=(c,d)$ is a gap of $\Cq$ or $(1,+\infty)$. By Lemma~\ref{lem:W},
\begin{equation}\label{eq:LU}
\cen(\Cq)\cap(L_t,U_t)=\emptyset,\qquad L_t=\max\Bigl\{\frac{c-b}{2},\,c-r,\,p-b\Bigr\},\quad U_t=\min\Bigl\{\frac{d-a}{2},\,r-a,\,d-p\Bigr\},
\end{equation}
where the terms containing $a=-\infty$ or $d=+\infty$ are omitted. In all triples used below the numbers $p,r,a,b,c,d$ are polynomials in $q$. A \emph{chain} is a finite sequence $t_1,\dots,t_k$ of triples; we write $(L_i,U_i)$ for the interval \eqref{eq:LU} of $t_i$.

\begin{theorem}\label{thm:R}
For every $q\in[0.276,\,0.474]$ we have
\[
\cen(\Cq)\cap\bigl[q-2q^2,\tfrac12\bigr]\subset\{q-q^2\}.
\]
\end{theorem}
\begin{proof}
\emph{Step 1 (chains).} If $L_{i+1}<U_i$ for $1\le i<k$, then $(L_1,U_k)\subset\bigcup_{i\le k}(L_i,U_i)$, and consequently $\cen(\Cq)\cap(L_1,U_k)=\emptyset$. Indeed, let $L_1<\alpha<U_k$ and let $i$ be the largest index with $L_i<\alpha$. If $\alpha\ge U_i$, then $i<k$ and $L_{i+1}<U_i\le\alpha$, contrary to the choice of $i$. Hence $\alpha\in(L_i,U_i)$.

\emph{Step 2 (witnesses).} If $0<\alpha\le\frac12$ and $\alpha\in(L_t,U_t)$ for a triple $t$, then there is $x\in\Cq$ such that $x-\alpha\notin\Cq$ and $x+\alpha\in(0,1)\setminus\Cq$; consequently $q^{2n}\alpha\notin\cen(\Cq)$ for every $n\ge0$ by Lemma~\ref{lem:scale}. Indeed, the proof of Lemma~\ref{lem:W} gives $x\in I$ with $x-\alpha\in G_1$ and $x+\alpha\in G_2$. If $G_2\ne(1,+\infty)$, we are done. If $G_2=(1,+\infty)$, then $G_1=(a,b)$ is a gap (otherwise $x-\alpha<0$ and $x+\alpha>1$, so $\alpha>\frac12$), and by the symmetry of $\Cq$ the point $x'=1-x\in\Cq$ satisfies $x'+\alpha=1-(x-\alpha)\in(1-b,1-a)\subset(0,1)\setminus\Cq$ and $x'-\alpha=1-(x+\alpha)<0$.

\emph{Step 3 (six chains).} Consider the chains A, B, C and $\Lambda$ of Tables~\ref{tab:chainA}--\ref{tab:chainL} and the chains D and E of Tables~\ref{tab:chainD} and \ref{tab:chainE} in the Appendix. We claim that for each of them and for every $q$ in the range given in the caption of the table
\begin{equation}\label{eq:chain}
L_1(q)\le\lambda(q),\qquad U_i(q)>L_{i+1}(q)\ \ (1\le i<k),\qquad U_k(q)>\mu(q),
\end{equation}
where $(\lambda,\mu]=(q-q^2,\frac12]$ for the chains A--E and $(\lambda,\mu]=(\frac{q^2}2,q^2]$ for the chain $\Lambda$. By Step~1 this gives
\begin{align}
\cen(\Cq)\cap\bigl(q-q^2,\tfrac12\bigr]&=\emptyset&&\text{for } q\in[0.276,\,0.474],\label{eq:upper}\\
\cen(\Cq)\cap\bigl(\tfrac{q^2}2,\,q^2\bigr]&=\emptyset&&\text{for } q\in[\tfrac13,\,0.474].\label{eq:lower}
\end{align}
The ranges of the chains and the numbers of triples are as follows (the middle column gives the set of all $q$ for which \eqref{eq:chain} holds).
\begin{center}
\begin{tabular}{llll}
\toprule
chain & range of $q$ & \eqref{eq:chain} holds exactly for & triples\\
\midrule
A & $[0.276,\,0.33]$ & $0.275823<q<\frac13$ & 8\\
B & $[0.33,\,0.404]$ & $0.326243<q<0.404698$ & 8\\
C & $[0.404,\,0.43]$ & $0.403835<q<0.432734$ & 8\\
D & $[0.43,\,0.46]$ & $0.428782<q<0.462591$ & 22\\
E & $[0.46,\,0.474]$ & $0.459742<q<0.478007$ & 24\\
$\Lambda$ & $[\frac13,\,0.474]$ & $q<0.474627$ & 5\\
\bottomrule
\end{tabular}
\end{center}
In the tables, the column $(L_i,U_i)$ gives the interval \eqref{eq:LU} of the $i$-th triple for $q$ in the range of the chain (if on this range the maximum or the minimum in \eqref{eq:LU} is attained by one polynomial, only this polynomial is written). Thus every condition in \eqref{eq:chain} is an inequality between polynomials in $q$, of degree at most $6$ for the chains A, B, C, $\Lambda$ and at most $8$ for D, E, and it has to be checked on the range of the chain. The last column of each table gives, for the inequality $U_i>L_{i+1}$ (in the last row: $U_k>\mu$), the set of $q\in(0.2,0.5)$ around the range of the chain on which it holds, i.e. the nearest roots of the corresponding polynomials. The first condition $L_1\le\lambda$ is an identity for the chains A, B ($L_1=q-q^2$) and $\Lambda$ ($L_1=\frac{q^2}2$); for the chains C, D, E it is the strict inequality $L_1<q-q^2$, which holds for $q>0.40158$, $q>0.42805$ and $q>0.45745$, respectively.

For the chains A, B, C and $\Lambda$ all the inequalities are written out in Table~\ref{tab:ineq}. For instance, for the chain A we get
\[
U_1-L_2=U_2-L_3=2(U_5-L_6)=q^3-3q^4,\qquad U_7-L_8=\tfrac12(q-3q^2),
\]
which are positive iff $q<\frac13$; $U_4-L_5=\frac12(q^3-3q^4+q^5-q^6)$ and $U_6-L_7=\frac12(q-3q^2+q^3-q^4)$ are positive for $q<0.3611$; $U_8-\frac12=\frac12(1-2q-2q^2)>0$ for $q<\frac{\sqrt3-1}2$; and
\[
U_3-L_4=\tfrac12\bigl(-1+4q-q^2-q^3-q^4-q^6\bigr)>0\quad\text{iff}\quad q>\rho\approx0.275823,
\]
because the last polynomial is increasing on $[0,\frac12]$.

\emph{Step 4 (conclusion).} Let $q\in[0.276,0.474]$. Recall that $\cen(\Cq)\subset\Cq$ (Fact~\ref{fact:sub}), so $\cen(\Cq)\cap(q^2,q-q^2)=\emptyset$, the witness being $x=0$.

If $q<\frac13$, then $q-2q^2>q^2$, hence $[q-2q^2,\frac12]\setminus\{q-q^2\}\subset(q^2,q-q^2)\cup(q-q^2,\frac12]$ and the assertion follows from \eqref{eq:upper}.

Let $q\ge\frac13$. By \eqref{eq:upper}, \eqref{eq:lower} and Steps~1 and 2, every $\alpha\in(\frac{q^2}2,\frac12]\setminus\{q-q^2\}$ has a witness $x$ with $x+\alpha\in(0,1)\setminus\Cq$, so $q^{2n}\alpha\notin\cen(\Cq)$ for all $n\ge0$. Every $\beta\in(0,\frac12]$ is of the form $q^{2n}\alpha$ with $n\ge0$ and $\alpha\in(\frac{q^2}2,\frac12]$, therefore
\[
\cen(\Cq)\subset\{0\}\cup\{q^{2n}(q-q^2):\ n\ge0\}.
\]
For $q=\frac13$ this gives the assertion, because $q^2(q-q^2)<q-2q^2$. For $q>\frac13$ we use Theorem~\ref{thm:above13} below (its proof is elementary and independent of the present section): the witness $x$ constructed there for $\alpha=q-q^2$ also satisfies $x+\alpha\in(0,1)\setminus\Cq$, so $q^{2n}(q-q^2)\notin\cen(\Cq)$ for all $n\ge0$. Thus $\cen(\Cq)=\{0\}$ for $q\in(\frac13,0.474]$.
\end{proof}

{\scriptsize\setlength{\tabcolsep}{2.5pt}
\begin{longtable}{@{}r>{\raggedright\arraybackslash}p{2.3cm}>{\raggedright\arraybackslash}p{2.7cm}>{\raggedright\arraybackslash}p{3.2cm}>{\raggedright\arraybackslash}p{4.8cm}>{\raggedright\arraybackslash}p{1.8cm}@{}}
\caption{The chain A: $q\in[0.276,\,0.33]$, target $(q-q^2,\frac12]$.}\label{tab:chainA}\\
\toprule
$i$ & $I$ & $G_1$ & $G_2$ & $(L_i,\ U_i)$ & $U_i>L_{i+1}$\\ \midrule \endfirsthead
\toprule $i$ & $I$ & $G_1$ & $G_2$ & $(L_i,\ U_i)$ & $U_i>L_{i+1}$\\ \midrule \endhead
\bottomrule \endfoot
1 & $\{q^{4}\}$ & $(-\infty,0)$ & $(q\allowbreak -q^{2}\allowbreak +q^{4},\allowbreak\ q\allowbreak -q^{2}\allowbreak +q^{3}\allowbreak -q^{4})$ & $\bigl(q\allowbreak -q^{2},$ \newline $q\allowbreak -q^{2}\allowbreak +q^{3}\allowbreak -2q^{4}\bigr)$ & $q<\frac13$\\[2pt]
2 & $[q^{3},\allowbreak\ q^{2}\allowbreak -q^{3}]$ & $(-\infty,0)$ & $(q\allowbreak -q^{3}\allowbreak +q^{4},\allowbreak\ q\allowbreak -q^{4})$ & $\bigl(q\allowbreak -q^{2}\allowbreak +q^{4},$ \newline $q\allowbreak -q^{3}\allowbreak -q^{4}\bigr)$ & $q<\frac13$\\[2pt]
3 & $\{q^{3}\allowbreak -q^{4}\}$ & $(-\infty,0)$ & $(q\allowbreak -q^{3}\allowbreak +q^{4},\allowbreak\ q\allowbreak -q^{4})$ & $\bigl(q\allowbreak -2q^{3}\allowbreak +2q^{4},$ \newline $q\allowbreak -q^{3}\bigr)$ & $q>0.27582$\\[2pt]
4 & $[q,\allowbreak\ 1\allowbreak -q]$ & $(q\allowbreak -q^{2}\allowbreak +q^{4},\allowbreak\ q\allowbreak -q^{2}\allowbreak +q^{3}\allowbreak -q^{4})$ & $(1\allowbreak -q\allowbreak +q^{6},\allowbreak\ 1\allowbreak -q\allowbreak +q^{5}\allowbreak -q^{6})$ & $\bigl(\tfrac1{2}(1\allowbreak -2q\allowbreak +q^{2}\allowbreak -q^{3}\allowbreak +q^{4}\allowbreak +q^{6}),$ \newline $\tfrac1{2}(1\allowbreak -2q\allowbreak +q^{2}\allowbreak -q^{4}\allowbreak +q^{5}\allowbreak -q^{6})\bigr)$ & $q<0.36110$\\[2pt]
5 & $[q,\allowbreak\ 1\allowbreak -q]$ & $(q\allowbreak -q^{2}\allowbreak +q^{4},\allowbreak\ q\allowbreak -q^{2}\allowbreak +q^{3}\allowbreak -q^{4})$ & $(1\allowbreak -q\allowbreak +q^{4},\allowbreak\ 1\allowbreak -q\allowbreak +q^{3}\allowbreak -q^{4})$ & $\bigl(\tfrac1{2}(1\allowbreak -2q\allowbreak +q^{2}\allowbreak -q^{3}\allowbreak +2q^{4}),$ \newline $\tfrac1{2}(1\allowbreak -2q\allowbreak +q^{2}\allowbreak +q^{3}\allowbreak -2q^{4})\bigr)$ & $q<\frac13$\\[2pt]
6 & $[q,\allowbreak\ 1\allowbreak -q]$ & $(q^{2},\allowbreak\ q\allowbreak -q^{2})$ & $(1\allowbreak -q\allowbreak +q^{4},\allowbreak\ 1\allowbreak -q\allowbreak +q^{3}\allowbreak -q^{4})$ & $\bigl(\tfrac1{2}(1\allowbreak -2q\allowbreak +q^{2}\allowbreak +q^{4}),$ \newline $\tfrac1{2}(1\allowbreak -q\allowbreak -q^{2}\allowbreak +q^{3}\allowbreak -q^{4})\bigr)$ & $q<0.36110$\\[2pt]
7 & $[q,\allowbreak\ 1\allowbreak -q]$ & $(q^{2},\allowbreak\ q\allowbreak -q^{2})$ & $(1\allowbreak -q\allowbreak +q^{2},\allowbreak\ 1\allowbreak -q^{2})$ & $\bigl(\tfrac1{2}(1\allowbreak -2q\allowbreak +2q^{2}),$ \newline $\tfrac1{2}(1\allowbreak -2q^{2})\bigr)$ & $q<\frac13$\\[2pt]
8 & $[q,\allowbreak\ 1\allowbreak -q]$ & $(q^{2},\allowbreak\ q\allowbreak -q^{2})$ & $(1,+\infty)$ & $\bigl(\tfrac1{2}(1\allowbreak -q\allowbreak +q^{2}),$ \newline $1\allowbreak -q\allowbreak -q^{2}\bigr)$ & $q<0.36603$\\[2pt]
\end{longtable}
}
{\scriptsize\setlength{\tabcolsep}{2.5pt}
\begin{longtable}{@{}r>{\raggedright\arraybackslash}p{2.3cm}>{\raggedright\arraybackslash}p{2.7cm}>{\raggedright\arraybackslash}p{3.2cm}>{\raggedright\arraybackslash}p{4.8cm}>{\raggedright\arraybackslash}p{1.8cm}@{}}
\caption{The chain B: $q\in[0.33,\,0.404]$, target $(q-q^2,\frac12]$.}\label{tab:chainB}\\
\toprule
$i$ & $I$ & $G_1$ & $G_2$ & $(L_i,\ U_i)$ & $U_i>L_{i+1}$\\ \midrule \endfirsthead
\toprule $i$ & $I$ & $G_1$ & $G_2$ & $(L_i,\ U_i)$ & $U_i>L_{i+1}$\\ \midrule \endhead
\bottomrule \endfoot
1 & $\{q^{4}\}$ & $(-\infty,0)$ & $(q\allowbreak -q^{2}\allowbreak +q^{4},\allowbreak\ q\allowbreak -q^{2}\allowbreak +q^{3}\allowbreak -q^{4})$ & $\bigl(q\allowbreak -q^{2},$ \newline $q\allowbreak -q^{2}\allowbreak +q^{3}\allowbreak -2q^{4}\bigr)$ & $q<0.45340$\\[2pt]
2 & $[q^{3},\allowbreak\ q^{2}\allowbreak -q^{3}]$ & $(-\infty,0)$ & $(q\allowbreak -q^{3}\allowbreak +q^{6},\allowbreak\ q\allowbreak -q^{3}\allowbreak +q^{5}\allowbreak -q^{6})$ & $\bigl(q\allowbreak -q^{2}\allowbreak +q^{6},$ \newline $q\allowbreak -2q^{3}\allowbreak +q^{5}\allowbreak -q^{6}\bigr)$ & $q<0.43016$\\[2pt]
3 & $[q^{3},\allowbreak\ q^{2}\allowbreak -q^{3}]$ & $(-\infty,0)$ & $(q\allowbreak -q^{3}\allowbreak +q^{4},\allowbreak\ q\allowbreak -q^{4})$ & $\bigl(q\allowbreak -q^{2}\allowbreak +q^{4},$ \newline $q\allowbreak -q^{3}\allowbreak -q^{4}\bigr)$ & $q>0.32624$\\[2pt]
4 & $[q,\allowbreak\ 1\allowbreak -q]$ & $(q^{2},\allowbreak\ q\allowbreak -q^{2})$ & $(1\allowbreak -q\allowbreak +q^{2},\allowbreak\ 1\allowbreak -q^{2})$ & $\bigl(\tfrac1{2}(1\allowbreak -2q\allowbreak +2q^{2}),$ \newline $\tfrac1{2}(1\allowbreak -2q^{2})\bigr)$ & $q<0.42061$\\[2pt]
5 & $[q,\allowbreak\ 1\allowbreak -q]$ & $(q^{2},\allowbreak\ q\allowbreak -q^{2})$ & $(1\allowbreak -q^{2}\allowbreak +q^{3}\allowbreak -q^{5}\allowbreak +q^{6},\allowbreak\ 1\allowbreak -q^{2}\allowbreak +q^{3}\allowbreak -q^{6})$ & $\bigl(\tfrac1{2}(1\allowbreak -q\allowbreak +q^{3}\allowbreak -q^{5}\allowbreak +q^{6}),$ \newline $\tfrac1{2}(1\allowbreak -2q^{2}\allowbreak +q^{3}\allowbreak -q^{6})\bigr)$ & $q<0.40610$\\[2pt]
6 & $[q,\allowbreak\ 1\allowbreak -q]$ & $(q^{2},\allowbreak\ q\allowbreak -q^{2})$ & $(1\allowbreak -q^{3}\allowbreak +q^{4},\allowbreak\ 1\allowbreak -q^{4})$ & $\bigl(\max\{\tfrac1{2}(1\allowbreak -q\allowbreak +q^{2}\allowbreak -q^{3}\allowbreak +q^{4}),\ q\allowbreak -q^{3}\allowbreak +q^{4}\},$ \newline $\tfrac1{2}(1\allowbreak -q^{2}\allowbreak -q^{4})\bigr)$ & $q<0.40470$\\[2pt]
7 & $[q,\allowbreak\ 1\allowbreak -q]$ & $(q^{2},\allowbreak\ q\allowbreak -q^{2})$ & $(1,+\infty)$ & $\bigl(\max\{\tfrac1{2}(1\allowbreak -q\allowbreak +q^{2}),\ q\},$ \newline $1\allowbreak -q\allowbreak -q^{2}\bigr)$ & $q<\sqrt2-1$\\[2pt]
8 & $[q\allowbreak -q^{2}\allowbreak +q^{3},\allowbreak\ q\allowbreak -q^{3}]$ & $(-\infty,0)$ & $(1\allowbreak -q\allowbreak +q^{2},\allowbreak\ 1\allowbreak -q^{2})$ & $\bigl(1\allowbreak -2q\allowbreak +q^{2}\allowbreak +q^{3},$ \newline $1\allowbreak -q\allowbreak -q^{3}\bigr)$ & $q<0.42385$\\[2pt]
\end{longtable}
}
{\scriptsize\setlength{\tabcolsep}{2.5pt}
\begin{longtable}{@{}r>{\raggedright\arraybackslash}p{2.3cm}>{\raggedright\arraybackslash}p{2.7cm}>{\raggedright\arraybackslash}p{3.2cm}>{\raggedright\arraybackslash}p{4.8cm}>{\raggedright\arraybackslash}p{1.8cm}@{}}
\caption{The chain C: $q\in[0.404,\,0.43]$, target $(q-q^2,\frac12]$.}\label{tab:chainC}\\
\toprule
$i$ & $I$ & $G_1$ & $G_2$ & $(L_i,\ U_i)$ & $U_i>L_{i+1}$\\ \midrule \endfirsthead
\toprule $i$ & $I$ & $G_1$ & $G_2$ & $(L_i,\ U_i)$ & $U_i>L_{i+1}$\\ \midrule \endhead
\bottomrule \endfoot
1 & $[q,\allowbreak\ 1\allowbreak -q]$ & $(q^{2},\allowbreak\ q\allowbreak -q^{2})$ & $(1\allowbreak -q\allowbreak +q^{2}\allowbreak -q^{3}\allowbreak +q^{4},\allowbreak\ 1\allowbreak -q\allowbreak +q^{2}\allowbreak -q^{4})$ & $\bigl(\tfrac1{2}(1\allowbreak -2q\allowbreak +2q^{2}\allowbreak -q^{3}\allowbreak +q^{4}),$ \newline $\tfrac1{2}(1\allowbreak -q\allowbreak -q^{4})\bigr)$ & $q<0.45340$\\[2pt]
2 & $[q,\allowbreak\ 1\allowbreak -q]$ & $(q^{2},\allowbreak\ q\allowbreak -q^{2})$ & $(1\allowbreak -q\allowbreak +q^{2},\allowbreak\ 1\allowbreak -q^{2})$ & $\bigl(\tfrac1{2}(1\allowbreak -2q\allowbreak +2q^{2}),$ \newline $\tfrac1{2}(1\allowbreak -2q^{2})\bigr)$ & $q<0.43803$\\[2pt]
3 & $[q,\allowbreak\ 1\allowbreak -q]$ & $(q^{2},\allowbreak\ q\allowbreak -q^{2})$ & $(1\allowbreak -q^{2}\allowbreak +q^{3}\allowbreak -q^{4}\allowbreak +q^{6},\allowbreak\ 1\allowbreak -q^{2}\allowbreak +q^{3}\allowbreak -q^{4}\allowbreak +q^{5}\allowbreak -q^{6})$ & $\bigl(\tfrac1{2}(1\allowbreak -q\allowbreak +q^{3}\allowbreak -q^{4}\allowbreak +q^{6}),$ \newline $\tfrac1{2}(1\allowbreak -2q^{2}\allowbreak +q^{3}\allowbreak -q^{4}\allowbreak +q^{5}\allowbreak -q^{6})\bigr)$ & $0.40383<q<0.43273$\\[2pt]
4 & $[q\allowbreak -q^{2}\allowbreak +q^{3},\allowbreak\ q\allowbreak -q^{3}]$ & $(-\infty,0)$ & $(1\allowbreak -q\allowbreak +q^{2}\allowbreak -q^{3}\allowbreak +q^{6},\allowbreak\ 1\allowbreak -q\allowbreak +q^{2}\allowbreak -q^{3}\allowbreak +q^{5}\allowbreak -q^{6})$ & $\bigl(\max\{\tfrac1{2}(1\allowbreak -q\allowbreak +q^{2}\allowbreak -q^{3}\allowbreak +q^{6}),\ 1\allowbreak -2q\allowbreak +q^{2}\allowbreak +q^{6}\},$ \newline $1\allowbreak -2q\allowbreak +2q^{2}\allowbreak -2q^{3}\allowbreak +q^{5}\allowbreak -q^{6}\bigr)$ & $q<0.44906$\\[2pt]
5 & $[q\allowbreak -q^{2}\allowbreak +q^{3},\allowbreak\ q\allowbreak -q^{3}]$ & $(-\infty,0)$ & $(1\allowbreak -q\allowbreak +q^{2}\allowbreak -q^{3}\allowbreak +q^{4}\allowbreak -q^{5}\allowbreak +q^{6},\allowbreak\ 1\allowbreak -q\allowbreak +q^{2}\allowbreak -q^{3}\allowbreak +q^{4}\allowbreak -q^{6})$ & $\bigl(1\allowbreak -2q\allowbreak +q^{2}\allowbreak +q^{4}\allowbreak -q^{5}\allowbreak +q^{6},$ \newline $1\allowbreak -2q\allowbreak +2q^{2}\allowbreak -2q^{3}\allowbreak +q^{4}\allowbreak -q^{6}\bigr)$ & $q<0.43596$\\[2pt]
6 & $[q\allowbreak -q^{2}\allowbreak +q^{3},\allowbreak\ q\allowbreak -q^{3}]$ & $(-\infty,0)$ & $(1\allowbreak -q\allowbreak +q^{2}\allowbreak -q^{4}\allowbreak +q^{6},\allowbreak\ 1\allowbreak -q\allowbreak +q^{2}\allowbreak -q^{4}\allowbreak +q^{5}\allowbreak -q^{6})$ & $\bigl(1\allowbreak -2q\allowbreak +q^{2}\allowbreak +q^{3}\allowbreak -q^{4}\allowbreak +q^{6},$ \newline $1\allowbreak -2q\allowbreak +2q^{2}\allowbreak -q^{3}\allowbreak -q^{4}\allowbreak +q^{5}\allowbreak -q^{6}\bigr)$ & $q<0.44504$\\[2pt]
7 & $\{q\allowbreak -q^{3}\allowbreak +q^{6}\}$ & $(-\infty,0)$ & $(1\allowbreak -q\allowbreak +q^{2},\allowbreak\ 1\allowbreak -q^{2})$ & $\bigl(1\allowbreak -2q\allowbreak +q^{2}\allowbreak +q^{3}\allowbreak -q^{6},$ \newline $1\allowbreak -q\allowbreak -q^{2}\allowbreak +q^{3}\allowbreak -q^{6}\bigr)$ & $q<0.43273$\\[2pt]
8 & $\{q\allowbreak -q^{2}\allowbreak +q^{3}\allowbreak -q^{4}\allowbreak +q^{5}\allowbreak -q^{6}\}$ & $(-\infty,0)$ & $(1\allowbreak -q\allowbreak +q^{2},\allowbreak\ 1\allowbreak -q^{2})$ & $\bigl(1\allowbreak -2q\allowbreak +2q^{2}\allowbreak -q^{3}\allowbreak +q^{4}\allowbreak -q^{5}\allowbreak +q^{6},$ \newline $1\allowbreak -q\allowbreak -q^{3}\allowbreak +q^{4}\allowbreak -q^{5}\allowbreak +q^{6}\bigr)$ & $q<0.44230$\\[2pt]
\end{longtable}
}
{\scriptsize\setlength{\tabcolsep}{2.5pt}
\begin{longtable}{@{}r>{\raggedright\arraybackslash}p{2.3cm}>{\raggedright\arraybackslash}p{2.7cm}>{\raggedright\arraybackslash}p{3.2cm}>{\raggedright\arraybackslash}p{4.8cm}>{\raggedright\arraybackslash}p{1.8cm}@{}}
\caption{The chain $\Lambda$: $q\in[\frac13,\,0.474]$, target $(\frac{q^2}2,q^2]$.}\label{tab:chainL}\\
\toprule
$i$ & $I$ & $G_1$ & $G_2$ & $(L_i,\ U_i)$ & $U_i>L_{i+1}$\\ \midrule \endfirsthead
\toprule $i$ & $I$ & $G_1$ & $G_2$ & $(L_i,\ U_i)$ & $U_i>L_{i+1}$\\ \midrule \endhead
\bottomrule \endfoot
1 & $[q^{3},\allowbreak\ q^{2}\allowbreak -q^{3}]$ & $(-\infty,0)$ & $(q^{2},\allowbreak\ q\allowbreak -q^{2})$ & $\bigl(\tfrac1{2}q^{2},$ \newline $q\allowbreak -q^{2}\allowbreak -q^{3}\bigr)$ & $q<0.47463$\\[2pt]
2 & $[q^{3}\allowbreak -q^{4}\allowbreak +q^{5},\allowbreak\ q^{3}\allowbreak -q^{5}]$ & $(-\infty,0)$ & $(q^{2},\allowbreak\ q\allowbreak -q^{2})$ & $\bigl(q^{2}\allowbreak -q^{3}\allowbreak +q^{5},$ \newline $q\allowbreak -q^{2}\allowbreak -q^{3}\allowbreak +q^{4}\allowbreak -q^{5}\bigr)$ & $q<0.47463$\\[2pt]
3 & $\{q^{3}\allowbreak -q^{4}\}$ & $(-\infty,0)$ & $(q^{2},\allowbreak\ q\allowbreak -q^{2})$ & $\bigl(q^{2}\allowbreak -q^{3}\allowbreak +q^{4},$ \newline $q\allowbreak -q^{2}\allowbreak -q^{3}\allowbreak +q^{4}\bigr)$ & $q<0.48182$\\[2pt]
4 & $\{q^{4}\allowbreak -q^{5}\allowbreak +q^{6}\}$ & $(-\infty,0)$ & $(q^{2},\allowbreak\ q\allowbreak -q^{2})$ & $\bigl(q^{2}\allowbreak -q^{4}\allowbreak +q^{5}\allowbreak -q^{6},$ \newline $q\allowbreak -q^{2}\allowbreak -q^{4}\allowbreak +q^{5}\allowbreak -q^{6}\bigr)$ & $q<0.48639$\\[2pt]
5 & $[q^{5},\allowbreak\ q^{4}\allowbreak -q^{5}]$ & $(-\infty,0)$ & $(q^{2},\allowbreak\ q\allowbreak -q^{2})$ & $\bigl(q^{2}\allowbreak -q^{4}\allowbreak +q^{5},$ \newline $q\allowbreak -q^{2}\allowbreak -q^{5}\bigr)$ & $q<0.47463$\\[2pt]
\end{longtable}
}
{\footnotesize
\begin{longtable}{@{}cll@{\qquad}l@{}}
\caption{The inequalities for the chains A, B, C and $\Lambda$. Each inequality is written as $P(q)>0$ with a polynomial $P$ which is a positive multiple of the difference of the two sides; the last column gives the set of $q\in(0.2,0.5)$ around the range of the chain on which it holds.}\label{tab:ineq}\\
\toprule
chain & inequality & $P(q)$ & holds for\\ \midrule \endfirsthead
\toprule chain & inequality & $P(q)$ & holds for\\ \midrule \endhead
\bottomrule \endfoot
A & $U_{1}>L_{2}$ & $q^{3}-3q^{4}$ & $q<\frac13$\\
A & $U_{2}>L_{3}$ & $q^{3}-3q^{4}$ & $q<\frac13$\\
A & $U_{3}>L_{4}$ & $-1+4q-q^{2}-q^{3}-q^{4}-q^{6}$ & $q>0.27582$\\
A & $U_{4}>L_{5}$ & $q^{3}-3q^{4}+q^{5}-q^{6}$ & $q<0.36110$\\
A & $U_{5}>L_{6}$ & $q^{3}-3q^{4}$ & $q<\frac13$\\
A & $U_{6}>L_{7}$ & $q-3q^{2}+q^{3}-q^{4}$ & $q<0.36110$\\
A & $U_{7}>L_{8}$ & $q-3q^{2}$ & $q<\frac13$\\
A & $U_{8}>\mu$ & $1-2q-2q^{2}$ & $q<0.36603$\\
\midrule
B & $U_{1}>L_{2}$ & $q^{3}-2q^{4}-q^{6}$ & $q<0.45340$\\
B & $U_{2}>L_{3}$ & $q^{2}-2q^{3}-q^{4}+q^{5}-q^{6}$ & $q<0.43016$\\
B & $U_{3}>L_{4}$ & $-1+4q-2q^{2}-2q^{3}-2q^{4}$ & $q>0.32624$\\
B & $U_{4}>L_{5}$ & $q-2q^{2}-q^{3}+q^{5}-q^{6}$ & $q<0.42061$\\
B & $U_{5}>L_{6}$ & $q-3q^{2}+2q^{3}-q^{4}-q^{6}$ & $q<0.42281$\\
B & $U_{5}>L_{6}$ & $1-2q-2q^{2}+3q^{3}-2q^{4}-q^{6}$ & $q<0.40610$\\
B & $U_{6}>L_{7}$ & $q-2q^{2}-q^{4}$ & $q<0.45340$\\
B & $U_{6}>L_{7}$ & $1-2q-q^{2}-q^{4}$ & $q<0.40470$\\
B & $U_{7}>L_{8}$ & $q-2q^{2}-q^{3}$ & $q<\sqrt2-1$\\
B & $U_{8}>\mu$ & $1-2q-2q^{3}$ & $q<0.42385$\\
\midrule
C & $L_1<\lambda$ & $-1+4q-4q^{2}+q^{3}-q^{4}$ & $q>0.40157$\\
C & $U_{1}>L_{2}$ & $q-2q^{2}-q^{4}$ & $q<0.45340$\\
C & $U_{2}>L_{3}$ & $q-2q^{2}-q^{3}+q^{4}-q^{6}$ & $q<0.43803$\\
C & $U_{3}>L_{4}$ & $q-3q^{2}+2q^{3}-q^{4}+q^{5}-2q^{6}$ & $q<0.43273$\\
C & $U_{3}>L_{4}$ & $-1+4q-4q^{2}+q^{3}-q^{4}+q^{5}-3q^{6}$ & $q>0.40383$\\
C & $U_{4}>L_{5}$ & $q^{2}-2q^{3}-q^{4}+2q^{5}-2q^{6}$ & $q<0.44906$\\
C & $U_{5}>L_{6}$ & $q^{2}-3q^{3}+2q^{4}-2q^{6}$ & $q<0.43596$\\
C & $U_{6}>L_{7}$ & $q^{2}-2q^{3}-q^{4}+q^{5}$ & $q<0.44504$\\
C & $U_{7}>L_{8}$ & $q-3q^{2}+2q^{3}-q^{4}+q^{5}-2q^{6}$ & $q<0.43273$\\
C & $U_{8}>\mu$ & $1-2q-2q^{3}+2q^{4}-2q^{5}+2q^{6}$ & $q<0.44230$\\
\midrule
$\Lambda$ & $U_{1}>L_{2}$ & $q-2q^{2}-q^{5}$ & $q<0.47463$\\
$\Lambda$ & $U_{2}>L_{3}$ & $q-2q^{2}-q^{5}$ & $q<0.47463$\\
$\Lambda$ & $U_{3}>L_{4}$ & $q-2q^{2}-q^{3}+2q^{4}-q^{5}+q^{6}$ & $q<0.48182$\\
$\Lambda$ & $U_{4}>L_{5}$ & $q-2q^{2}-q^{6}$ & $q<0.48639$\\
$\Lambda$ & $U_{5}>\mu$ & $q-2q^{2}-q^{5}$ & $q<0.47463$\\
\end{longtable}
}

The six chains consist of $75$ triples and \eqref{eq:chain} amounts to $87$ polynomial inequalities. The chains were found by a computer search among the triples built from gaps of order at most $8$, but the verification does not require a computer: the chains A, B, C and $\Lambda$, which settle the range $[0.276,0.43]$, are of the size of the proofs of Theorems~\ref{thm:35} and \ref{thm:39}, and the chains D and E are longer but of the same nature. (As a safeguard we have also verified all the inequalities by Sturm sequences in exact rational arithmetic, and tested the witnesses of Lemma~\ref{lem:W} at randomly chosen pairs $(q,\alpha)$.) Only two kinds of triples occur: either $I=[q,1-q]$, $G_1\subset[0,q]$ and $G_2\subset[1-q,1]$ or $G_2=(1,+\infty)$, in which case typically $(L_t,U_t)=(\frac{c-b}2,\frac{d-a}2)$ as in Lemma~\ref{lem:11}; or $I\subset[0,q)$ and $G_1=(-\infty,0)$, in which case $(L_t,U_t)=(c-r,\,d-p)$ as in Corollary~\ref{cor:32}. The first triple of the chains A and B is that of Lemma~\ref{lem:37}, and for $q<\sqrt2-1$ the first triple of $\Lambda$ alone covers $(\frac{q^2}2,q^2]$, cf. Lemma~\ref{lem:33}. For a fixed $q$ fewer triples suffice: the minimal number of triples needed to cover $(q-q^2,\frac12]$ is $8$ for $q=0.276$, between $4$ and $6$ for $q\in[0.29,0.42]$, and it grows to $18$ for $q=0.474$.

\begin{theorem}[structure theorem]\label{thm:struct}
For every $q\in[0.276,\,0.474]$
\[
\cen(\Cq)=\begin{cases}\{0\}\cup\{q^{2n}(q-q^2):\ n\ge0\}, & \text{if } q-q^2\in \cen(\Cq),\\[3pt] \{0\}, & \text{if } q-q^2\notin \cen(\Cq).\end{cases}
\]
\end{theorem}
\begin{proof}
The inclusion ``$\subset$'' follows from Theorem~\ref{thm:R} and Corollary~\ref{cor:lift}. If $q-q^2\in \cen(\Cq)$, then $q\le\frac13$ by Theorem~\ref{thm:above13} below, and $q^{2n}(q-q^2)\in \cen(\Cq)$ for all $n$ by Theorem~\ref{thm:316} (note $q<Q$ and $q-q^2\le q$).
\end{proof}

Thus, for $q\in[0.276,0.474]$ the question whether $\cen(\Cq)$ is trivial reduces to the single number $q-q^2$. For $q\le\frac{2-\sqrt2}2$ the answer is given by Theorem~\ref{thm:310}, so that
\[
\cen(\Cq)=\{0\}\cup\{q^{2n}(q-q^2):\ n\ge0\}\qquad\text{for every } q\in\bigl[0.276,\tfrac{2-\sqrt2}{2}\bigr].
\]
In the next two sections we show that above $\frac{2-\sqrt2}2$ the answer is not always negative, and we determine it for all $q$.

\begin{remark}\label{rem:range}
The lower bound $0.276$ in Theorems~\ref{thm:R} and \ref{thm:struct} is nearly optimal. The chain A works exactly for $q>\rho\approx0.275823$, where $\rho$ is the root of $q^6+q^4+q^3+q^2-4q+1$; the inequality which fails at $\rho$ is $U_3>L_4$ with $U_3=q-q^3$. On the other hand, the decision procedure of Subsection~\ref{subsec:proc} shows that for $q=0.275$ (and for $q=0.27$) the number $q-q^3\in[q-2q^2,\frac12]$ does belong to $\cen(\Cq)$, although $q>q_3$ (cf. Theorem~\ref{thm:313}). For the upper bound see Problem~\ref{prob:struct}.
\end{remark}

\section{Nontrivial centers of distances above $\frac{2-\sqrt2}{2}$}\label{sec:windows}

\begin{lemma}[reduction]\label{lem:red}
Let $\frac{2-\sqrt2}{2}\le q\le\frac13$, $\alpha=q-q^2$ and $J=[(1-q)^2,\frac12]$. If for every $x\in J$ we have $x-\alpha\in\Cq$ or $x+\alpha\in\Cq$, then $\alpha\in \cen(\Cq)$.
\end{lemma}
\begin{proof}
By symmetry it is enough to find a partner for every $x\in\Cq\cap[0,\frac12]$. If $x\in[0,q^2]$, then $x+\alpha\in q^2\Cq+(q-q^2)=\Cq\cap P_L$. If $x\in P_L$, then $x-\alpha\in q^2\Cq$. If $x\in[q,(1-q)^2]$ (a nonempty interval, because $(1-q)^2\ge q$ for $q\le\frac{3-\sqrt5}2$), then $x+\alpha\in[2q-q^2,1-q]\subset[q,1-q]$. Finally, $J\ne\emptyset$ exactly when $q\ge\frac{2-\sqrt2}2$, and for $x\in J$ the assumption applies. (The proof uses only $q\le\frac{3-\sqrt5}2$; the bound $q\le\frac13$ is assumed because it is exactly the condition under which both $x-\alpha$ and $x+\alpha$ fall into the copies $P_L$ and $P_R$ for all $x\in J$, see below.)
\end{proof}

For $x\in J$ one has $x-\alpha\in[1-3q+2q^2,\frac12-q+q^2]\subset P_L$ (here $q\le\frac13$ and $q\ge\frac{2-\sqrt2}2$ are used) and $x+\alpha\in[1-q,\frac12+q-q^2]\subset P_R$, so both $x\pm\alpha$ fall into scaled copies of $\Cq$. The following filled intervals of orders $3$ and $5$ are subsets of $\Cq$:
\begin{align*}
F_3&=[q-q^2+q^3,\ q-q^3]\subset P_L, &
F_5^{R}&=[1-q+q^3-q^4+q^5,\ 1-q+q^3-q^5]\subset P_R,\\
F_5'&=[1-q+q^5,\ 1-q+q^4-q^5]\subset P_R, &
F_5''&=[q-q^2+q^3-q^4+q^5,\ q-q^2+q^3-q^5]\subset P_L,\\
F_5'''&=[q-q^4+q^5,\ q-q^5]\subset P_L.
\end{align*}
For instance $F_5^R=(1-q)+q^2\bigl((q-q^2)+q^2[q,1-q]\bigr)$ is the filled interval of order $5$ inside the segment $(1-q)+q^2P_L$ of order $4$; the other four are obtained in the same way. For a polynomial $P$ with exactly one root in $[0.29,0.33]$ we denote this root by $\rho(P)$.

\begin{theorem}\label{thm:windows}
Put
\begin{align*}
W_0&=\bigl[\rho(2q^5+2q^2-4q+1),\ \rho(q^5-q^4-2q^2+4q-1)\bigr],\\
W_1&=\bigl[\rho(q^5-q^4+2q^3+2q^2-4q+1),\ \rho(2q^5-2q^3-2q^2+4q-1)\bigr],\\
W_2&=\bigl[\rho(2q^3+2q^2-4q+1),\ \rho(q^3-3q^2+4q-1)\bigr],\\
W_3&=\bigl[\rho(2q^5-q^3+3q^2-4q+1),\ \rho(q^5-q^4+q^3-3q^2+4q-1)\bigr];
\end{align*}
numerically
\begin{gather*}
W_0=[0.294460333,\ 0.294778353],\qquad W_1=[0.312406711,\ 0.312671409],\\
W_2=[0.315448807,\ 0.317672196],\qquad W_3=[0.320501048,\ 0.320677213].
\end{gather*}
If $q\in W_0\cup W_1\cup W_2\cup W_3$, then $q-q^2\in \cen(\Cq)$ and consequently
\[
\cen(\Cq)=\{0\}\cup\{q^{2n}(q-q^2):\ n\ge0\}\neq\{0\}.
\]
In particular $\frac{5}{16}\in W_1$ and $\frac{55}{256}\in \cen(\C_{5/16})$.
\end{theorem}
\begin{proof}
In all four cases $\alpha=q-q^2$, $x$ ranges over $J=[(1-q)^2,\frac12]$ and we verify the assumption of Lemma~\ref{lem:red}; the second claim then follows from Theorem~\ref{thm:struct}. Every inclusion $[\,\cdot\,,\cdot\,]\subset F$ below is a pair of polynomial inequalities in $q$, and we indicate the resulting range of $q$ (each polynomial has degree at most $5$ and exactly one root in $[0.29,0.33]$, so the ranges can be checked by hand).

\smallskip\noindent\emph{The interval $W_2$.} For $x\in J$ we have
\[
x-\alpha\in[1-3q+2q^2,\ \tfrac12-q+q^2]\subset F_3.
\]
The left inequality $1-3q+2q^2\ge q-q^2+q^3$ is equivalent to $q^3-3q^2+4q-1\le0$, i.e. $q\le0.317672$; the right one, $\frac12-q+q^2\le q-q^3$, is equivalent to $2q^3+2q^2-4q+1\le0$, i.e. $q\ge0.315449$.

\smallskip\noindent\emph{The interval $W_1$.} Let $x_1=2q-q^2-q^3$; for $q\in W_1$ we have $(1-q)^2<x_1<\frac12$. For $x\in[(1-q)^2,x_1]$ we get $x-\alpha\in[1-3q+2q^2,\,q-q^3]\subset F_3$ (the right endpoints coincide, the left inequality holds for $q\le0.317672$ as above). For $x\in[x_1,\frac12]$ we get
\[
x+\alpha\in[3q-2q^2-q^3,\ \tfrac12+q-q^2]\subset F_5^R :
\]
the left inequality $3q-2q^2-q^3\ge1-q+q^3-q^4+q^5$ is equivalent to $q^5-q^4+2q^3+2q^2-4q+1\le0$, i.e. $q\ge0.312407$, and the right one, $\frac12+q-q^2\le1-q+q^3-q^5$, is equivalent to $2q^5-2q^3-2q^2+4q-1\le0$, i.e. $q\le0.312671$.

\smallskip\noindent\emph{The interval $W_3$.} Let $x_2=(1-q)^2+q^5$ and $x_4=2q-2q^2+q^3$; for $q\in W_3$ we have $(1-q)^2<x_2<x_4<\frac12$ (the middle inequality is equivalent to $q^4+q^3+3q-1\ge0$, i.e. $q\ge0.319053$; the last one to $2q^3-4q^2+4q-1<0$, which holds on $[0.28,0.34]$). For $x\in[(1-q)^2,x_2]$ we have $x-\alpha\in[1-3q+2q^2,\,1-3q+2q^2+q^5]\subset F_5''$: the left inequality is equivalent to $q^5-q^4+q^3-3q^2+4q-1\le0$, i.e. $q\le0.320677$, the right one to $2q^5-q^3+3q^2-4q+1\le0$, i.e. $q\ge0.320501$. For $x\in[x_2,x_4]$ we have $x+\alpha\in[1-q+q^5,\,3q-3q^2+q^3]\subset F_5'$ (the left endpoints coincide; the right inequality is again $q^5-q^4+q^3-3q^2+4q-1\le0$). For $x\in[x_4,\frac12]$ we have $x-\alpha\in[q-q^2+q^3,\,\frac12-q+q^2]\subset F_3$ (the left endpoints coincide; the right inequality holds for $q\ge0.315449$).

\smallskip\noindent\emph{The interval $W_0$.} Let $x_3=(1-q)^2+q^5$; for $q\in W_0$ we have $x_3<\frac12$. For $x\in[(1-q)^2,x_3]$ we have $x-\alpha\in[1-3q+2q^2,\,1-3q+2q^2+q^5]\subset F_5'''$: the left inequality is equivalent to $q^5-q^4-2q^2+4q-1\le0$, i.e. $q\le0.294778$, the right one to $2q^5+2q^2-4q+1\le0$, i.e. $q\ge0.294460$. For $x\in[x_3,\frac12]$ we have $x+\alpha\in[1-q+q^5,\,\frac12+q-q^2]\subset F_5'$ (the left endpoints coincide; the right inequality is equivalent to $2q^5-2q^4-2q^2+4q-1\le0$, i.e. $q\le0.296760$).
\end{proof}

\begin{example}[$q=\frac5{16}$]\label{ex:516}
Here $\alpha=\frac{55}{256}$, $J=[\frac{121}{256},\frac12]$, $x_1=\frac{2035}{4096}$, $F_3=[\frac{1005}{4096},\frac{1155}{4096}]$ and $F_5^R=[0.7114611,\,0.7150373]$. For $x\in[\frac{121}{256},x_1]$ we get $x-\alpha\in[\frac{66}{256},\frac{1155}{4096}]\subset F_3$, and for $x\in[x_1,\frac12]$ we get $x+\alpha\in[0.7116699,\,0.7148438]\subset F_5^R$. Hence
\[
\cen(\C_{5/16})=\{0\}\cup\Bigl\{\tfrac{55}{256}\cdot\bigl(\tfrac{25}{256}\bigr)^n:\ n\ge0\Bigr\}.
\]
Thus $0$ is not an isolated point of $\cen(\C_{5/16})$, and the non-achievability of $\C_{5/16}$ cannot be deduced from Fact~\ref{fact:ach} alone. It does follow from the above formula and the Third Gap Lemma. Indeed, suppose that $\C_{5/16}=A(x_n)$ for a nonincreasing sequence $(x_n)$ of positive terms. The gap $(q^2,q-q^2)=(\frac{25}{256},\frac{55}{256})$ is the longest gap from the left, so by Lemma~\ref{lem:thirdgap} there is $k$ with $x_k=\frac{55}{256}$ and $r_k=\frac{25}{256}$. By Fact~\ref{fact:ach} all terms belong to $\cen(\C_{5/16})$, whose largest element is $\frac{55}{256}$; hence $x_1=\dots=x_k=\frac{55}{256}$, and
\[
1=\max\C_{5/16}=\sum_{n=1}^\infty x_n=k\cdot\tfrac{55}{256}+\tfrac{25}{256},\qquad\text{i.e.}\qquad k=\tfrac{21}{5},
\]
a contradiction. The same argument works for every $q\in[0.276,0.474]$ with $q-q^2\in\cen(\Cq)$: by Theorem~\ref{thm:struct} it gives $1=k(q-q^2)+q^2$, i.e. $k=1+\frac1q$, and by Corollary~\ref{cor:qstar} below such $q$ satisfy $0.276\le q\le q^*<\frac13$, so that $4<1+\frac1q<5$. Note also that $\C_{5/16}=S_\Sigma(q^{2n-2})$ by Theorem~\ref{thm:ifs}, and Fact~\ref{fact:P} only gives $\cen(\Sigma)\cdot\{q^{2n-2}:n\ge1\}\subset \cen(\C_{5/16})$. For the set $\Sigma$ of $15$ translations described after Theorem~\ref{thm:ifs} one checks directly that $\cen(\Sigma)=\{0\}$, so the nontrivial elements of $\cen(\C_{5/16})$ do not come from $\cen(\Sigma)$.
\end{example}

\begin{remark}\label{rem:windows}
(i) The intervals $W_0,\dots,W_3$ cannot be enlarged: each of them is a connected component of the set $E$ of all $q$ with $q-q^2\in\cen(\Cq)$, see Section~\ref{sec:E}, where $E$ is described completely. Arbitrarily close to each endpoint of each $W_i$ there are, however, other (much shorter) components of $E$.

(ii) The proof for $W_2$ is as elementary as the proof of Theorem~\ref{thm:310}: for $q\in W_2$ the shift by $-\alpha$ moves the whole ``difficult'' interval $J$ into the filled interval $F_3$. The proof of Theorem~\ref{thm:39} excludes $q-q^2$ from the center by Lemma~\ref{lem:11}, and that argument works precisely for $q\le q_3=0.31111$; the smallest element of the exceptional set above $q_3$ is $\approx0.3120923$ (the parameter with the infinite itinerary $0{-}\,0{+}\,0{+}\cdots$, i.e. the solution of $m(q)=2q-\frac{q^2}{1+q}$), see Section~\ref{sec:E}.

(iii) For $q\in W_0$ we have $q>\frac{2-\sqrt2}2$ and $q<q_2=0.2956$, so $W_0$ lies between the range of Theorem~\ref{thm:310} and the range of Theorem~\ref{thm:39}.
\end{remark}

\section{The exceptional set $E$}\label{sec:E}

Let
\[
E=\bigl\{q\in(0,\tfrac12):\ q-q^2\in \cen(\Cq)\bigr\}.
\]
By Theorem~\ref{thm:310} we have $(0,\frac{2-\sqrt2}{2}]\subset E$, and by Theorem~\ref{thm:windows} $W_0\cup W_1\cup W_2\cup W_3\subset E$. Since the operator $\cen$ is upper semicontinuous on compact sets \cite[Proposition 3.5 and Theorem 4.2]{BFHLP} (if $A_n\to A$ in the Hausdorff metric, $\alpha_n\in\cen(A_n)$ and $\alpha_n\to\alpha$, then $\alpha\in\cen(A)$) and $q\mapsto\Cq$ is continuous (Proposition~\ref{prop:lip}), the set $E$ is closed. In this section we describe $E$ completely: it is contained in $(0,q^*]$ for an explicit algebraic number $q^*\approx0.32104$, and in $[\frac{2-\sqrt2}2,q^*]$ it is governed by a simple expanding map. The description of $E$ (Theorems~\ref{thm:above13} and \ref{thm:orbit} and their corollaries) is elementary; combined with Theorem~\ref{thm:struct} it gives the whole center $\cen(\Cq)$ (Theorem~\ref{thm:B}). Throughout, $q_0=\frac{2-\sqrt2}{2}$.

\subsection{Ratios above $\frac13$}

\begin{theorem}\label{thm:above13}
For every $q\in(\frac13,\frac12)$ we have $q-q^2\notin\cen(\Cq)$, i.e. $E\cap(\frac13,\frac12)=\emptyset$.
\end{theorem}
\begin{proof}
Let $\alpha=q-q^2$ and
\[
I_0=\bigl(\max\{q,(1-q)^2\},\ 2q-2q^2\bigr).
\]
This interval is nonempty, because $q<2q-2q^2$ for $q<\frac12$ and $(1-q)^2<2q-2q^2$ iff $(3q-1)(q-1)<0$ iff $q>\frac13$. Moreover $I_0\subset[q,1-q]\subset\Cq$, since $2q-2q^2\le\frac12$. For $x\in I_0$ we have $q^2<x-\alpha<q-q^2$, so $x-\alpha$ lies in a gap of $\Cq$. Hence, if $\alpha\in\cen(\Cq)$, then
\[
I_1=I_0+\alpha=\bigl(\max\{2q-q^2,\,1-q\},\ 3q-3q^2\bigr)\subset\Cq .
\]
Note that $I_1\subset(1-q,1)$, and recall that $\Cq\cap[1-q,1]=(1-q+q^2\Cq)\cup(1-q^2+q^2\Cq)$.

If $q\le\frac{3-\sqrt5}2$, i.e. $(1-q)^2\ge q$, then the left endpoint of $I_1$ is $1-q$. This is impossible, because $1-q$ is an accumulation point of the gaps $\bigl(1-q+q^{2k+2},\,1-q+q^{2k+1}-q^{2k+2}\bigr)$, $k\ge0$, of $\Cq$. Explicitly: for $k$ so large that $1-q+q^{2k+1}<3q-3q^2$ and any $y$ in the above gap, the point $x=y-\alpha\in I_0$ is a witness.

If $q>\frac{3-\sqrt5}2$, then $I_1=(2q-q^2,3q-3q^2)$ is an open interval of length $q(1-2q)$ contained in $\Cq\cap(1-q,1)$. Every component of $\Cq\cap(1-q,1)$ is a filled interval of order at least $3$ and has length at most $q^2(1-2q)<q(1-2q)$; a contradiction.
\end{proof}

\subsection{A criterion for $q_0\le q\le\frac13$}

For $q\in[q_0,\frac13]$ put
\[
\varepsilon(q)=\tfrac12-(1-q)^2,\qquad m(q)=\frac{2\varepsilon(q)}{q^2}=\frac{4q-2q^2-1}{q^2}.
\]
Thus $J=[\frac12-\varepsilon,\frac12]$ is the interval of Lemma~\ref{lem:red}. We have $m(q_0)=0$, $m(\frac13)=1$ and $m'(q)=\frac{2-4q}{q^3}\ge18$ on $[q_0,\frac13]$, so $m$ is an increasing bijection of $[q_0,\frac13]$ onto $[0,1]$.

For $q\in(0,\frac12)$ and $m\in[0,1]$ we say that $u\in[0,m]$ is \emph{bad for $m$} if $u\notin\Cq$ and $m-u\notin\Cq$, and we put
\[
M_q=\{m\in[0,1]:\ \text{no } u\in[0,m] \text{ is bad for } m\}=\bigl\{m\in[0,1]:\ [0,m]\subset\Cq\cup(m-\Cq)\bigr\}.
\]
Clearly $u$ is bad for $m$ iff $m-u$ is, and $0\in M_q$.

\begin{lemma}\label{lem:Mred}
Let $q_0\le q\le\frac13$. Then $q-q^2\in\cen(\Cq)$ if and only if $m(q)\in M_q$. More precisely, if $u\le\frac m2$ is bad for $m=m(q)$, then
\[
x=\tfrac12-q^2\bigl(\tfrac m2-u\bigr)\in\Cq,\qquad x-\alpha=q-q^2(m-u)\notin\Cq,\qquad x+\alpha=1-q+q^2u\notin\Cq
\]
for $\alpha=q-q^2$.
\end{lemma}
\begin{proof}
Let $\alpha=q-q^2$. By the proof of Lemma~\ref{lem:red}, every $x\in\Cq\cap[0,\frac12]\setminus J$ has a partner at distance $\alpha$, and $J\subset[q,1-q]\subset\Cq$. Hence, by symmetry, $\alpha\in\cen(\Cq)$ iff for every $x\in J$ we have $x-\alpha\in\Cq$ or $x+\alpha\in\Cq$. Write $x=\frac12-s$ with $s\in[0,\varepsilon]$. Since $\frac12-\alpha=q-\varepsilon$, we get
\[
x-\alpha=q-(\varepsilon+s),\qquad 1-(x+\alpha)=q-(\varepsilon-s),
\]
and both points lie in $[q-2\varepsilon,q]\subset P_L$, because $2\varepsilon=q^2m(q)\le q^2$. By \eqref{eq:copies} and the symmetry of $\Cq$ we have $\Cq\cap P_L=q-q^2\Cq$. Therefore $x-\alpha\in\Cq$ iff $(\varepsilon+s)/q^2\in\Cq$, and $x+\alpha\in\Cq$ iff $1-(x+\alpha)\in\Cq$ iff $(\varepsilon-s)/q^2\in\Cq$. Putting $u=(\varepsilon-s)/q^2\in[0,\frac m2]$ we have $(\varepsilon+s)/q^2=m-u$, so $x$ has no partner iff $u$ is bad for $m$. As $u$ runs over $[0,\frac m2]$ and badness is symmetric, the claim follows; the formulas for the witness are a restatement of the above.
\end{proof}

The set $M_q$ is self-similar in the following sense.

\begin{lemma}\label{lem:Mstruct}
Let $0<q\le\frac13$. Then
\begin{enumerate}
\item[(i)] for $m\le q^2$: $m\in M_q$ iff $m/q^2\in M_q$;
\item[(ii)] $M_q\cap(q^2,\,2q-q^2)=\emptyset$ and $M_q\cap(1-q+q^2,\,1]=\emptyset$;
\item[(iii)] $[2q,\,1-q]\subset M_q$;
\item[(iv)] for $w\in[0,1]$: $2q-q^2w\in M_q$ iff $w\in M_q$ iff $1-q+q^2w\in M_q$.
\end{enumerate}
More precisely, if $B(m)$ denotes the set of points bad for $m$, then $B(m)=q^2B(m/q^2)$ in {\rm(i)}, and in {\rm(iv)}
\[
B(2q-q^2w)=q-q^2B(w),\qquad B(1-q+q^2w)=q^2B(w)\cup\bigl(1-q+q^2B(w)\bigr).
\]
\end{lemma}
\begin{proof}
(i) follows from $\Cq\cap[0,q^2]=q^2\Cq$.

(ii) Let $G=(q^2,q-q^2)$. If $q^2<m<q-q^2$, then for $u\in(q^2,m)\subset G$ the point $m-u$ runs over $(0,m-q^2)$; since $0$ is an accumulation point of gaps, some $u$ is bad. If $q-q^2\le m\le1$, then $G\subset[0,m]$, and no point of $G$ is bad iff the interval $m-G=(m-q+q^2,\,m-q^2)$ of length $q(1-2q)$ is contained in $\Cq$. The only component of $\Cq$ of length at least $q(1-2q)$ is $[q,1-q]$, so this happens iff
\begin{equation}\label{eq:mrange}
2q-q^2\le m\le1-q+q^2 .
\end{equation}
Finally, $2q-q^2\notin M_q$ and $1-q+q^2\notin M_q$ will follow from (iv) and $1\notin M_q$; the latter holds because $u\in G$ is bad for $1$ (as $1-u$ lies in the gap $(1-q+q^2,1-q^2)$).

(iii), (iv) Let $m$ satisfy \eqref{eq:mrange} and let $u\in[0,m]\setminus\Cq$. We determine when $m-u\notin\Cq$. Note that $u$ lies in a gap contained in $[0,q^2]$, in $G$, in $P_L$ or in $P_R$.

If $u\in G$, then $m-u\in[q,1-q]$ by \eqref{eq:mrange}, so $u$ is not bad.

Let $u\in[0,q^2]$, $u=q^2z$ with $z\notin\Cq$. Then $m-u\ge m-q^2\ge2q-2q^2\ge q$. If $m\le1-q$, then $m-u\in[q,1-q]$ and $u$ is not bad. If $m=1-q+q^2w$ with $w\in(0,1]$, then $m-u\in[q,1-q]$ for $z\ge w$, and $m-u=1-q+q^2(w-z)\in P_R$ for $z<w$; since $\Cq\cap P_R=1-q+q^2\Cq$, in the latter case $u$ is bad for $m$ iff $z$ is bad for $w$.

Let $u\in P_L$, $u=q-q^2z$ with $z\in(0,1)\setminus\Cq$ (recall $\Cq\cap P_L=q-q^2\Cq$). If $m\ge2q$, then $q\le m-u\le m-q+q^2\le1-q$ (for $m\le 1-q$ this is clear, and for $m\le1-q+q^2$ it follows from $1-2q+2q^2\le1-q$), so $u$ is not bad. If $m=2q-q^2w$ with $w\in(0,1]$, then $m-u=q-q^2(w-z)$; for $z\ge w$ this point lies in $[q,q+q^2]\subset[q,1-q]$, and for $z<w$ it lies in $P_L$ and belongs to $\Cq$ iff $w-z\in\Cq$. Hence $u$ is bad for $m$ iff $z$ is bad for $w$.

Let $u\in P_R$ (this requires $m=1-q+q^2w>1-q$), $u=1-q+q^2z$ with $z\in(0,w]\setminus\Cq$. Then $m-u=q^2(w-z)\in\Cq$ iff $w-z\in\Cq$, so $u$ is bad for $m$ iff $z$ is bad for $w$.

Summing up: for $m\in[2q,1-q]$ there are no bad points; for $m=2q-q^2w$ the bad points are $q-q^2z$ with $z$ bad for $w$; for $m=1-q+q^2w$ they are $q^2z$ and $1-q+q^2z$ with $z$ bad for $w$. (We used $q\le\frac13$ in $2q\le1-q$ and $1-2q\ge q$.)
\end{proof}

Lemma~\ref{lem:Mstruct} suggests the following procedure. Fix $q\in(0,\frac13]$. For $m\in(0,1]$ let $n=n(m)\ge0$ be the integer with $q^{2n+2}<m\le q^{2n}$ and let $\mu=\mu(m)=m/q^{2n}\in(q^2,1]$. We say that $m$ is
\begin{itemize}
\item \emph{accepted} if $\mu\in[2q,1-q]$;
\item \emph{rejected} if $\mu\in(q^2,2q-q^2)\cup(1-q+q^2,1]$;
\end{itemize}
and otherwise we put
\[
\Phi_q(m)=\begin{cases}(2q-\mu)/q^2, & \text{if } 2q-q^2\le\mu<2q,\\[2pt] (\mu-(1-q))/q^2, & \text{if } 1-q<\mu\le1-q+q^2,\end{cases}
\]
so that $\Phi_q(m)\in(0,1]$. The \emph{orbit} of $m$ is the sequence $m,\Phi_q(m),\Phi_q^2(m),\dots$, continued as long as its terms are neither accepted nor rejected.

\begin{theorem}\label{thm:orbit}
Let $0<q\le\frac13$ and $m\in(0,1]$. Then $m\in M_q$ if and only if no term of the orbit of $m$ is rejected. Consequently, for $q_0<q\le\frac13$,
\[
q\in E\iff\text{no term of the orbit of } m(q)=\frac{4q-2q^2-1}{q^2} \text{ under } \Phi_q \text{ is rejected.}
\]
\end{theorem}
\begin{proof}
By Lemma~\ref{lem:Mstruct}, $m\in M_q$ iff $\mu(m)\in M_q$; an accepted $m$ belongs to $M_q$, a rejected one does not, and otherwise $m\in M_q$ iff $\Phi_q(m)\in M_q$. This proves the theorem for orbits which end. Suppose that the orbit $(m_k)$ of $m$ is infinite and that $m\notin M_q$. The set $B(m)$ of bad points is a nonempty relatively open subset of $[0,m]$, so its Lebesgue measure $|B(m)|$ is positive. By Lemma~\ref{lem:Mstruct}, $|B(\mu(m))|\ge|B(m)|$ and $|B(\Phi_q(m))|\ge|B(\mu(m))|/(2q^2)$. Hence $|B(m_k)|\ge(2q^2)^{-k}|B(m)|\to\infty$, which is impossible because $B(m_k)\subset[0,1]$. The second statement follows from Lemma~\ref{lem:Mred}.
\end{proof}

For rational $q$ every step of the orbit is a rational computation, so Theorem~\ref{thm:orbit} is also a practical test. We compared it with the general decision procedure of Subsection~\ref{subsec:proc} for all $28\,307$ ratios $q\in(q_0,0.3212]$ with $10^{-6}\mid q$; the answers agree in every case. The first steps of the orbit reproduce Theorem~\ref{thm:windows}: writing the conditions ``$\mu\in[2q,1-q]$'' as polynomial inequalities one checks that
\begin{align*}
W_2&=\{q:\ 2q\le m(q)\le1-q\}, & W_1&=\{q:\ m(q)<2q,\ \ 2q\le\Phi_q(m(q))\le1-q\},\\
W_0&=\{q:\ 2q\le m(q)/q^2\le1-q\}, & W_3&=\{q:\ m(q)>1-q,\ \ 2q\le\Phi_q(m(q))\le1-q\}.
\end{align*}
For instance $m(q)\ge2q$ iff $2q^3+2q^2-4q+1\le0$, and $m(q)\le1-q$ iff $q^3-3q^2+4q-1\le0$. In general, to every finite sequence of levels $n(\cdot)$ and of branches of $\Phi_q$ which ends with acceptance there corresponds a closed interval of parameters with algebraic endpoints, and these intervals are connected components of $E$; this is proved in Theorem~\ref{thm:comp}.

\begin{corollary}\label{cor:alternate}
For $n\ge0$ let $a_n<b_n<c_n$ be the roots in $[q_0,\frac13]$ of the equations
\[
m(q)=2q^{2n+1},\qquad m(q)=q^{2n}(1-q),\qquad m(q)=q^{2n}(1-q+q^2),
\]
and for $n\ge1$ let $d_n$ be the root of $m(q)=q^{2n-1}(2-q)$. Then
\[
q_0<\dots<a_2<b_2<c_2<d_2<a_1<b_1<c_1<d_1<a_0<b_0<c_0<\tfrac13,\qquad \lim_{n\to\infty}a_n=q_0,
\]
and
\begin{enumerate}
\item[(a)] $[a_n,b_n]\subset E$ for all $n\ge0$, and each of these intervals is a connected component of $E$; here $[a_0,b_0]=W_2$ and $[a_1,b_1]=W_0$;
\item[(b)] $(c_n,d_n)\cap E=\emptyset$ for all $n\ge1$ and $(c_0,\frac13]\cap E=\emptyset$.
\end{enumerate}
In particular, intervals of parameters with $q-q^2\in\cen(\Cq)$ and intervals with $q-q^2\notin\cen(\Cq)$ alternate infinitely many times in every right neighbourhood of $q_0=\frac{2-\sqrt2}{2}$. Numerically,
\begin{align*}
[a_1,b_1]&=[0.2944603,\,0.2947784], & (c_1,d_1)&=(0.2950176,\,0.3111078),\\
[a_2,b_2]&=[0.2930244,\,0.2930515], & (c_2,d_2)&=(0.2930709,\,0.2942242),\\
[a_3,b_3]&=[0.2929044,\,0.2929068], & (c_3,d_3)&=(0.2929084,\,0.2930051),
\end{align*}
and $c_0=0.3221854$.
\end{corollary}
\begin{proof}
Each of the equations has the form $g(q)=0$ with $g(q)=4q-2q^2-1-q^{2n+2}h(q)$, where $h(q)\in\{2q,\ 1-q,\ 1-q+q^2,\ (2-q)/q\}$. On $[q_0,\frac13]$ we have $g'(q)\ge4-4q-1>0$, $g(q_0)<0$ and $g(\frac13)>0$, so the roots exist and are unique, and $m(q)\ge q^{2n}h(q)$ iff $q$ is not smaller than the corresponding root. The ordering of the roots follows from
\[
2q^{2n+1}<q^{2n}(1-q)<q^{2n}(1-q+q^2)<q^{2n-1}(2-q)<2q^{2n-1},
\]
and $a_n\to q_0$ because $m(a_n)=2a_n^{2n+1}\to0$. For $q\in[a_n,b_n]$ the number $m(q)$ is accepted at once. For $q\in(c_n,d_n)$ we have $q^{2n}(1-q+q^2)<m(q)<q^{2n-2}(2q-q^2)$, so either $n(m)=n$ and $\mu>1-q+q^2$, or $n(m)=n-1$ and $\mu<2q-q^2$; in both cases $m(q)$ is rejected. The same applies to $(c_0,\frac13]$. Finally, $[a_n,b_n]$ is a component of $E$: for $q$ slightly smaller than $a_n$ we have $\mu=2q-q^2w$ with $w>0$ small, and $w\notin M_q$ for all $w\in(q^{2k+2},q^{2k}(2q-q^2))$, $k\ge0$; these $w$ correspond to parameters arbitrarily close to $a_n$. The argument for $b_n$ is the same.
\end{proof}

\begin{corollary}\label{cor:qstar}
Let $q^*\approx0.3210368$ be the root of $2q^3-q^2-3q+1$ in $(0,\frac12)$. Then $q^*\in E$ and $E\cap(q^*,\frac12)=\emptyset$, i.e. $q^*=\max E$. Moreover $\{q^*\}$ is a connected component of $E$ and $q^*$ is the limit of an increasing sequence of nondegenerate components of $E$.
\end{corollary}
\begin{proof}
Let $w^*(q)=\frac1{1+q}$; this is the fixed point of the map $w\mapsto1-q+q^2w$, and $1-q<w^*(q)<1-q+q^2$. The equation $m(q)=w^*(q)$ is equivalent to $2q^3-q^2-3q+1=0$, and $m(q)>w^*(q)$ iff $q>q^*$, because $m$ is increasing and $w^*$ is decreasing.

For $q=q^*$ the orbit of $m(q^*)=w^*$ is constant, so it is never rejected and $q^*\in E$. Let $q^*<q\le\frac13$ and let $(m_k)$ be the orbit of $m_0=m(q)>w^*$. As long as $m_k\in(w^*,1-q+q^2]$ we have $n(m_k)=0$ and $m_{k+1}-w^*=(m_k-w^*)/q^2\ge9(m_k-w^*)$; hence some $m_k$ exceeds $1-q+q^2$ and is rejected. Thus $E\cap(q^*,\frac13]=\emptyset$, and $E\cap(\frac13,\frac12)=\emptyset$ by Theorem~\ref{thm:above13}.

For $k\ge1$ the parameters $q$ for which $m(q)$ stays in $(1-q,1-q+q^2]$ for $k$ steps and is then accepted form a closed interval $V_k=\{q:\ \varphi_q^k(2q)\le m(q)\le\varphi_q^k(1-q)\}$, where $\varphi_q(w)=1-q+q^2w$ (see Theorem~\ref{thm:comp}(a)); here $V_1=W_3$. Since $\varphi_q^k(w)=w^*+q^{2k}(w-w^*)$, the intervals $V_k$ are pairwise disjoint, increase to $q^*$, and between $V_k$ and $V_{k+1}$ there are parameters for which $\Phi_q^{k+1}(m(q))\in(q^2,2q-q^2)$ is rejected. Hence $q^*$ is a limit of components of $E$ and $\{q^*\}$ is itself a component.
\end{proof}

The half-open interval $(q^*,0.474]$ of ratios with trivial center, whose endpoint $q^*$ has a nontrivial center, does not contradict the continuity of the operator $\cen$ at sets with trivial center \cite[Theorem 3.7]{BFHLP}; on the contrary, it is forced by it. By Theorem~\ref{thm:cont}(b) below, the set of all $q\in(0.276,0.474)$ with trivial center is open, so its boundary point $q^*$ cannot have trivial center. In particular, $q^*\in E$ follows also from the fact that the intervals $V_k\subset E$ converge to $q^*$, without looking at the orbit of $m(q^*)$. The map $q\mapsto\cen(\Cq)$ itself is discontinuous at $q^*$; see Subsection~\ref{subsec:cont}.

Combining the results of this section with Theorem~\ref{thm:struct} we obtain the following.

\begin{theorem}\label{thm:B}
\begin{enumerate}
\item[(a)] $\cen(\Cq)=\{0\}$ for every $q\in(q^*,\,0.474]$, where $q^*\approx0.3210368$ is the root of $2q^3-q^2-3q+1$.
\item[(b)] $\cen(\Cq)=\{0\}$ for every $q\in(c_n,d_n)$, $n\ge1$; in particular for every $q\in(0.2950176,\,0.3111078)$.
\item[(c)] $\cen(\Cq)=\{0\}\cup\{q^{2k}(q-q^2):k\ge0\}$ for every $q\in[a_n,b_n]$, $n\ge0$, for $q=q^*$, and for all $q\in[0.276,q_0]$.
\item[(d)] $q_0=\frac{2-\sqrt2}{2}$ is the infimum of the set $\{q\in(0,\frac12):\ \cen(\Cq)=\{0\}\}$, and this set is not an interval.
\end{enumerate}
\end{theorem}
\begin{proof}
(a)--(c) follow from Theorem~\ref{thm:struct}, Corollaries~\ref{cor:alternate} and \ref{cor:qstar}, Theorem~\ref{thm:above13} and Theorem~\ref{thm:310}. (d) For $q\le q_0$ the center is nontrivial by Theorem~\ref{thm:310}, and $(c_n,d_n)\to q_0$; the set is not an interval because $(c_2,d_2)$ and $(c_1,d_1)$ are separated by $[a_1,b_1]$.
\end{proof}

\begin{corollary}\label{cor:endpoints}
$\cen(\Cq)=\{0\}$ for all $q$ in the closed intervals $[q_2,q_3]$ of Theorem~\ref{thm:39} and $[q_4,q_6]$ of Theorem~\ref{thm:35}, and for all $q$ in the neighbourhood $(q^*,0.474]$ of $\frac13$; the last statement extends Theorem~\ref{thm:third}, which concerns $q=\frac13$ only.
\end{corollary}
\begin{proof}
We have $c_1<q_2$ and $d_1=q_3$ (the equation $m(q)=2q-q^2$ is equivalent to $q^4-2q^3-2q^2+4q-1=0$, cf. Theorem~\ref{thm:39}); for $q=d_1$ we get $\Phi_q(m(q))=1$, which is rejected, so $q_3\notin E$. The remaining statements are contained in Theorem~\ref{thm:B}(a).
\end{proof}

\subsection{An exact decision procedure}\label{subsec:proc}

For a fixed rational $q$ and rational $\alpha$ the question whether $\alpha\in \cen(\Cq)$ can be attacked by a recursive procedure based on \eqref{eq:ss}. By symmetry, $\alpha\in \cen(\Cq)$ iff the \emph{obligation}
\[
\mathrm{OBL}(a,b;s_1,s_2):\qquad \forall x\in\Cq\cap[a,b]:\ x+s_1\in\Cq\ \text{ or }\ x+s_2\in\Cq
\]
holds for $(a,b;s_1,s_2)=(0,\frac12;\alpha,-\alpha)$. The interval $[a,b]$ is split at the points $q^2,\,q-q^2,\,q,\,1-q,\,1-q+q^2,\,1-q^2$ and at these points shifted by $-s_1$ and by $-s_2$, so that each resulting subinterval $[a',b']$ and its translates $[a',b']+s_i$ lie in one of the seven regions of the second iteration: a copy $q^2\Cq+\sigma$, the middle interval $[q,1-q]$, or a gap. If one of the translates lies in $[q,1-q]$, the subinterval is settled; if both lie in gaps (or outside $[0,1]$), any point of $\Cq\cap[a',b']$ is a witness and $\alpha\notin \cen(\Cq)$; if both lie in copies, rescaling by $q^{-2}$ produces an obligation of the same form; in the remaining cases one-sided obligations ($\forall x\in\Cq\cap[a',b']:\ x+s\in\Cq$) or inclusions $[a',b']\subset\Cq$ arise, which are reduced in the same manner. An obligation which has already been generated is not expanded again. The procedure stops with the answer ``$\alpha\notin\cen(\Cq)$'' as soon as a witness is found, and with the answer ``$\alpha\in\cen(\Cq)$'' when no obligation is left to be expanded.

Both answers are correct. For the first one this is clear, since a witness is exhibited. For the second one suppose that the procedure has stopped without finding a witness, but some generated obligation fails. Each obligation is a universal statement about the points $x\in\Cq\cap[a,b]$, and its failure at $x$ is certified by the gaps (of $\Cq$, or the external ones) containing the relevant translates of $x$; call the largest of the orders of these gaps the \emph{depth} of the failure, and choose a generated obligation and a point $x$ with a failure of the smallest possible depth. Consider the subinterval $[a',b']\ni x$ of the splitting. It is not settled, and since no witness was found, at least one of the relevant translates of $x$ lies in a copy $q^2\Cq+\sigma$, i.e. in a gap of order at least $4$. Hence the reduction of this subinterval is an obligation which fails at the rescaled point, with a certificate consisting of the rescaled gaps, so that its depth is smaller by $2$; this obligation was generated (possibly earlier), contrary to the choice of the depth. In other words, a point whose orbit under the rescalings never meets a gap belongs to the closed set $\Cq$.

We do not claim that the procedure always stops: the numbers $a,b,s_i$ are rescaled by $q^{-2}$ at each step, and for a general rational $q$ we have no bound for the number of different obligations. In our implementation, which uses exact rational arithmetic, the number of obligations is limited and a third answer (``undecided'') is possible; it did not occur in the cases reported in this paper. For every $q\in[0.29,0.40]$ with $10^{-6}\mid q$ and $\alpha=q-q^2$ the procedure stops within a millisecond. Its answers agree with Theorems~\ref{thm:310}, \ref{thm:windows}, \ref{thm:above13} and \ref{thm:orbit}, and, on a grid, with the independent test ``the set $\{x\in C_N:\ x\pm\alpha\notin C_N\}$ contains a point of $\Cq$'' performed on the $N$-th iteration $C_N$ of the construction for $N\le14$. The procedure was used to find the results of this paper; the proofs do not depend on it, with the exception of Remark~\ref{rem:range}, where the statement $q-q^3\in\cen(\Cq)$ for $q=0.275$ and $q=0.27$ is an answer of the procedure.

\subsection{The components of $E$}

Let $q\in(q_0,\frac13]$. The \emph{itinerary} of $q$ is the sequence $(n_1,s_1),(n_2,s_2),\dots$ of the levels $n_i=n(\Phi_q^{i-1}(m(q)))$ and of the branches $s_i\in\{-,+\}$ of $\Phi_q$ ($-$ for $\mu<2q$, $+$ for $\mu>1-q$) along the orbit of $m(q)$. It is either infinite, or it ends with acceptance or with rejection at some level $n_{k+1}$; in the case of acceptance we write it as $n_1s_1\,n_2s_2\cdots n_ks_k\,n_{k+1}\mathrm A$. By Theorem~\ref{thm:orbit}, $q\in E$ iff the itinerary of $q$ does not end with rejection.

For $n\ge0$ and $w\in[0,1]$ put
\[
g_{n,-}(w)=q^{2n}(2q-q^2w),\qquad g_{n,+}(w)=q^{2n}(1-q+q^2w).
\]
These are the inverse branches of $\Phi_q$: the map $g_{n,s}$ is a bijection of $(0,1]$ onto the set of those $m$ which have level $n$ and branch $s$, and $\Phi_q(g_{n,s}(w))=w$. For a finite word $c=(n_1,s_1)\dots(n_k,s_k)$ let $\psi_c=g_{n_1,s_1}\circ\dots\circ g_{n_k,s_k}$ ($\psi_c$ is the identity for the empty word). Then $\psi_c$ is an affine map with $|\psi_c'|\le q^{2k}\le9^{-k}$, $\psi_c([0,1])\subset(0,1)$ for $k\ge1$, and
\begin{equation}\label{eq:cyl}
\text{the itinerary of $q$ begins with $c$}\iff m(q)\in\psi_c((0,1]),\qquad\text{and then }\ \Phi_q^k(m(q))=\psi_c^{-1}(m(q)).
\end{equation}

\begin{theorem}\label{thm:comp}
\begin{enumerate}
\item[(a)] For every finite word $c$ and every $n\ge0$ the set $W(c,n)$ of all $q\in(q_0,\frac13]$ with the itinerary $c\,n\mathrm A$ is a nondegenerate closed interval. Its endpoints are the unique solutions in $(q_0,\frac13)$ of the equations $m(q)=\psi_c(2q^{2n+1})$ and $m(q)=\psi_c(q^{2n}(1-q))$; in particular they are algebraic. The interval $W(c,n)$ is a connected component of $E$.
\item[(b)] For every infinite word there is exactly one $q\in(q_0,\frac13]$ with this itinerary. This $q$ belongs to $E$, and $\{q\}$ is a connected component of $E$.
\item[(c)] Every connected component of $E\cap(q_0,\frac13]$ is of the form {\rm(a)} or {\rm(b)}. Consequently $E\cap(q_0,\frac13]$ has countably many nondegenerate components, which are closed intervals with algebraic endpoints, and continuum many degenerate components.
\end{enumerate}
\end{theorem}
\begin{proof}
\emph{Step 1.} Let $c$ be a finite word and let $t\colon[q_0,\frac13]\to[0,1]$ be a $C^1$ function with $|t'|\le2$. Then the function $q\mapsto\psi_c(t(q))$ (recall that $\psi_c$ depends on $q$) has derivative of absolute value less than $3$. Indeed, for $w\in[0,1]$ we have $|\frac{\partial}{\partial w}g_{n,s}(w)|=q^{2n+2}\le\frac19$ and
\begin{align*}
\frac{\partial}{\partial q}g_{n,-}(w)&=2(2n+1)q^{2n}-(2n+2)q^{2n+1}w,\\
\frac{\partial}{\partial q}g_{n,+}(w)&=2nq^{2n-1}-(2n+1)q^{2n}+(2n+2)q^{2n+1}w,
\end{align*}
which are of absolute value at most $2$ for all $n\ge0$ and $q\le\frac13$. Hence, by induction on the length of $c$, the derivative is bounded by $2+\frac19\cdot3<3$. Since $m'\ge18$, the function
\[
F_{c,t}(q)=m(q)-\psi_c(t(q))
\]
is increasing on $[q_0,\frac13]$ with $F_{c,t}'\ge15$. If moreover $0<\psi_c(t(q))<1$ for $q=q_0$ and $q=\frac13$, then $F_{c,t}(q_0)<0<F_{c,t}(\frac13)$, so $F_{c,t}$ has exactly one zero $\rho(c,t)\in(q_0,\frac13)$, and $m(q)<\psi_c(t(q))$ iff $q<\rho(c,t)$. Finally, for two such functions $t,\tilde t$ we have $|F_{c,t}-F_{c,\tilde t}|\le9^{-k}\sup|t-\tilde t|$, hence
\begin{equation}\label{eq:roots}
|\rho(c,t)-\rho(c,\tilde t)|\le\tfrac1{15}\,9^{-k}\sup|t-\tilde t| .
\end{equation}

\emph{Step 2.} Let $c$ be a finite word of length $k$ and let $t_1,t_2$ be two functions as in Step~1 (with zeros $\rho(c,t_1)$, $\rho(c,t_2)$) such that $t_1<t_2$ on $(q_0,\frac13)$. Then
\[
\bigl\{q\in[q_0,\tfrac13]:\ m(q)\in\psi_c([t_1(q),t_2(q)])\bigr\}
\]
is the closed interval with the endpoints $\rho(c,t_1)\ne\rho(c,t_2)$, and the same holds for open and half-open intervals. Indeed, $m(q)$ lies between $\psi_c(t_1(q))$ and $\psi_c(t_2(q))$ iff $F_{c,t_1}(q)$ and $F_{c,t_2}(q)$ are not of the same strict sign, and both functions are increasing; the zeros are different because $\psi_c(t_1)\ne\psi_c(t_2)$ on $(q_0,\frac13)$. By \eqref{eq:cyl}, for $q$ in this set the itinerary begins with $c$ and $\Phi_q^k(m(q))\in[t_1(q),t_2(q)]$, provided $t_1>0$. Moreover, for $k\ge1$ the function $q\mapsto\psi_c^{-1}(m(q))$ is monotone on the interval $\{q:\ m(q)\in\psi_c([0,1])\}$, because for every constant $t\in(0,1)$ the set of those $q$ for which $\psi_c^{-1}(m(q))<t$ is one of the two parts into which $\rho(c,t)$ divides this interval.

\emph{Proof of {\rm(a)}.} The itinerary of $q$ is $c\,n\mathrm A$ iff $m(q)\in\psi_c(q^{2n}[2q,1-q])$. The functions $t_1=2q^{2n+1}$ and $t_2=q^{2n}(1-q)$ satisfy the assumptions of Steps~1 and 2, so $W(c,n)$ is the closed interval with the endpoints $\rho(c,t_1)\neq\rho(c,t_2)$, which are roots of polynomials with integer coefficients. Since $t_1=g_{n,-}(0)$, the endpoint $\rho=\rho(c,t_1)$ is the solution of $m(q)=\psi_{c'}(0)$ for $c'=c\,(n,-)$. For $j\ge1$ let $R_j$ be the set of all $q$ whose itinerary is $c'$ followed by the rejection at the level $j$ with $\mu<2q-q^2$, i.e. $R_j=\{q:\ m(q)\in\psi_{c'}((q^{2j+2},\,q^{2j}(2q-q^2)))\}$. By Step~2 this is a nonempty open interval, by Theorem~\ref{thm:orbit} it is disjoint from $E$, and by \eqref{eq:roots} its endpoints tend to $\rho$ as $j\to\infty$. The sets $R_j$ are disjoint from $W(c,n)$, so $\rho$ is a limit of parameters which lie outside $W(c,n)$ and do not belong to $E$. For the other endpoint we use $t_2=g_{n,+}(0)$ and $c'=c\,(n,+)$ in the same way. Hence $W(c,n)$ is a component of $E$.

\emph{Proof of {\rm(b)}.} Let $c_k$ be the initial word of length $k$ of an infinite word, and let $J_k=\{q:\ m(q)\in\psi_{c_k}([0,1])\}$. By Step~2 (with $t_1=0$, $t_2=1$) and \eqref{eq:roots}, $J_k$ is a closed interval of length at most $9^{-k}/15$, and $J_{k+1}\subset J_k$. Let $\{q_\infty\}=\bigcap_kJ_k$. Since $\psi_{c_{k+1}}([0,1])=\psi_{c_k}(g_{n_{k+1},s_{k+1}}([0,1]))\subset\psi_{c_k}((0,1))$, we have $m(q_\infty)\in\psi_{c_k}((0,1])$ for every $k$, so by \eqref{eq:cyl} the itinerary of $q_\infty$ is the given infinite word; conversely, every $q$ with this itinerary lies in all $J_k$. By Theorem~\ref{thm:orbit}, $q_\infty\in E$. Let $K$ be the component of $E$ containing $q_\infty$; it is an interval. Suppose that $K\not\subset J_k$ for some $k$. Then $K$ contains the segment joining $q_\infty$ with an endpoint $\rho$ of $J_k$, where $m(\rho)=\psi_{c_k}(1)$ or $m(\rho)=\psi_{c_k}(0)$. In the first case $\Phi_\rho^k(m(\rho))=1$ is rejected, so $\rho\notin E$, a contradiction. In the second case consider the nonempty sets $R_j\subset J_k$ of parameters with the itinerary $c_k$ followed by the rejection at the level $j$ with $\mu<2q-q^2$. For $q\in R_j$ we have $\psi_{c_k}^{-1}(m(q))\le9^{-j}$, which for large $j$ is smaller than $\psi_{c_k}^{-1}(m(q_\infty))$; by the monotonicity proved in Step~2, $R_j$ lies between $\rho$ and $q_\infty$, so $K$ contains points which are not in $E$, a contradiction. Thus $K\subset\bigcap_kJ_k=\{q_\infty\}$.

\emph{Proof of {\rm(c)}.} If $q\in E\cap(q_0,\frac13]$, then the itinerary of $q$ does not end with rejection, so it is either infinite or of the form $c\,n\mathrm A$, and the component of $q$ is given by (b) or (a). There are countably many finite words and continuum many infinite ones, and different itineraries belong to different parameters.
\end{proof}

\begin{figure}[H]
\centering
\begin{tikzpicture}[x=1cm,y=1cm,font=\footnotesize]
\fill (0.0000,0.350) rectangle (0.5691,1.450);
\fill (0.6247,0.350) rectangle (0.6597,1.450);
\fill (1.2729,0.350) rectangle (1.3079,1.450);
\fill (1.3665,0.350) rectangle (1.5309,1.450);
\fill (1.5895,0.350) rectangle (1.6245,1.450);
\fill (8.9790,0.350) rectangle (9.0140,1.450);
\fill (8.9942,0.350) rectangle (9.0292,1.450);
\fill (9.0909,0.350) rectangle (9.2674,1.450);
\fill (9.3077,0.350) rectangle (9.3427,1.450);
\fill (9.3229,0.350) rectangle (9.3579,1.450);
\fill (10.0077,0.350) rectangle (10.0427,1.450);
\fill (10.1074,0.350) rectangle (12.0430,1.450);
\fill (12.1047,0.350) rectangle (12.1397,1.450);
\fill (12.8047,0.350) rectangle (12.8397,1.450);
\fill (12.8747,0.350) rectangle (12.9097,1.450);
\fill (12.9013,0.350) rectangle (13.0657,1.450);
\fill (13.0573,0.350) rectangle (13.0923,1.450);
\fill (13.1273,0.350) rectangle (13.1623,1.450);
\draw (0,0.000) rectangle (14.00,2.000);
\draw (1.2174,0.000) -- ++(0,-0.08) node[below] {$0.2930$};
\draw (4.2609,0.000) -- ++(0,-0.08) node[below] {$0.2935$};
\draw (7.3043,0.000) -- ++(0,-0.08) node[below] {$0.2940$};
\draw (10.3478,0.000) -- ++(0,-0.08) node[below] {$0.2945$};
\draw (13.3913,0.000) -- ++(0,-0.08) node[below] {$0.2950$};
\draw[dashed,gray] (0.5674,0.000) -- (0.5674,2.000);
\node[anchor=west] at (0.6174,1.750) {$(2-\sqrt2)/2$};
\node at (11.0783,1.700) {$W_0$};
\fill (0.1293,-2.350) rectangle (0.1643,-1.250);
\fill (0.1864,-2.350) rectangle (0.2260,-1.250);
\fill (0.2488,-2.350) rectangle (0.2838,-1.250);
\fill (0.2549,-2.350) rectangle (0.2899,-1.250);
\fill (0.5608,-2.350) rectangle (0.5958,-1.250);
\fill (0.5668,-2.350) rectangle (0.6018,-1.250);
\fill (0.5973,-2.350) rectangle (0.6323,-1.250);
\fill (0.6186,-2.350) rectangle (1.0218,-1.250);
\fill (1.0082,-2.350) rectangle (1.0432,-1.250);
\fill (1.0447,-2.350) rectangle (1.0797,-1.250);
\fill (1.3536,-2.350) rectangle (1.3886,-1.250);
\fill (1.3597,-2.350) rectangle (1.3947,-1.250);
\fill (1.4175,-2.350) rectangle (1.4571,-1.250);
\fill (1.4434,-2.350) rectangle (1.4784,-1.250);
\fill (1.4807,-2.350) rectangle (1.5157,-1.250);
\fill (4.7090,-2.350) rectangle (4.7440,-1.250);
\fill (4.7714,-2.350) rectangle (4.8095,-1.250);
\fill (4.8308,-2.350) rectangle (4.8658,-1.250);
\fill (4.8368,-2.350) rectangle (4.8718,-1.250);
\fill (5.1846,-2.350) rectangle (5.2196,-1.250);
\fill (5.1914,-2.350) rectangle (5.2264,-1.250);
\fill (5.2477,-2.350) rectangle (8.6321,-1.250);
\fill (8.6184,-2.350) rectangle (8.6534,-1.250);
\fill (8.6572,-2.350) rectangle (8.6922,-1.250);
\fill (8.9874,-2.350) rectangle (9.0224,-1.250);
\fill (8.9927,-2.350) rectangle (9.0277,-1.250);
\fill (9.0467,-2.350) rectangle (9.0817,-1.250);
\fill (9.1061,-2.350) rectangle (9.1411,-1.250);
\fill (12.3755,-2.350) rectangle (12.4105,-1.250);
\fill (12.3824,-2.350) rectangle (12.4174,-1.250);
\fill (12.4440,-2.350) rectangle (12.4790,-1.250);
\fill (12.5003,-2.350) rectangle (12.5353,-1.250);
\fill (12.5072,-2.350) rectangle (12.5422,-1.250);
\fill (12.8693,-2.350) rectangle (12.9043,-1.250);
\fill (12.8762,-2.350) rectangle (12.9112,-1.250);
\fill (12.9371,-2.350) rectangle (13.2049,-1.250);
\fill (13.2292,-2.350) rectangle (13.2642,-1.250);
\fill (13.2361,-2.350) rectangle (13.2711,-1.250);
\fill (13.6013,-2.350) rectangle (13.6363,-1.250);
\fill (13.6637,-2.350) rectangle (13.6987,-1.250);
\fill (13.7268,-2.350) rectangle (13.7618,-1.250);
\draw (0,-2.700) rectangle (14.00,-0.700);
\draw (0.0000,-2.700) -- ++(0,-0.08) node[below] {$0.312$};
\draw (3.0435,-2.700) -- ++(0,-0.08) node[below] {$0.314$};
\draw (6.0870,-2.700) -- ++(0,-0.08) node[below] {$0.316$};
\draw (9.1304,-2.700) -- ++(0,-0.08) node[below] {$0.318$};
\draw (12.1739,-2.700) -- ++(0,-0.08) node[below] {$0.320$};
\node at (0.8522,-1.000) {$W_1$};
\node at (6.9391,-1.000) {$W_2$};
\node at (13.0870,-1.000) {$W_3$};
\node at (7.00,-3.450) {$q$};
\end{tikzpicture}
\caption{The components of $E=\{q:\ q-q^2\in\cen(\Cq)\}$ in $[0.2928,0.2951]$ (top) and in $[0.312,0.3212]$ (bottom), computed on a grid of mesh $10^{-6}$ (very short components are widened to visible thickness). In $(0.2950176,0.3111078)$ and in $(q^*,\frac12)$, $q^*=0.3210368$, the set $E$ is empty by Corollaries~\ref{cor:alternate} and \ref{cor:qstar} and Theorem~\ref{thm:above13}.}\label{fig:E}
\end{figure}
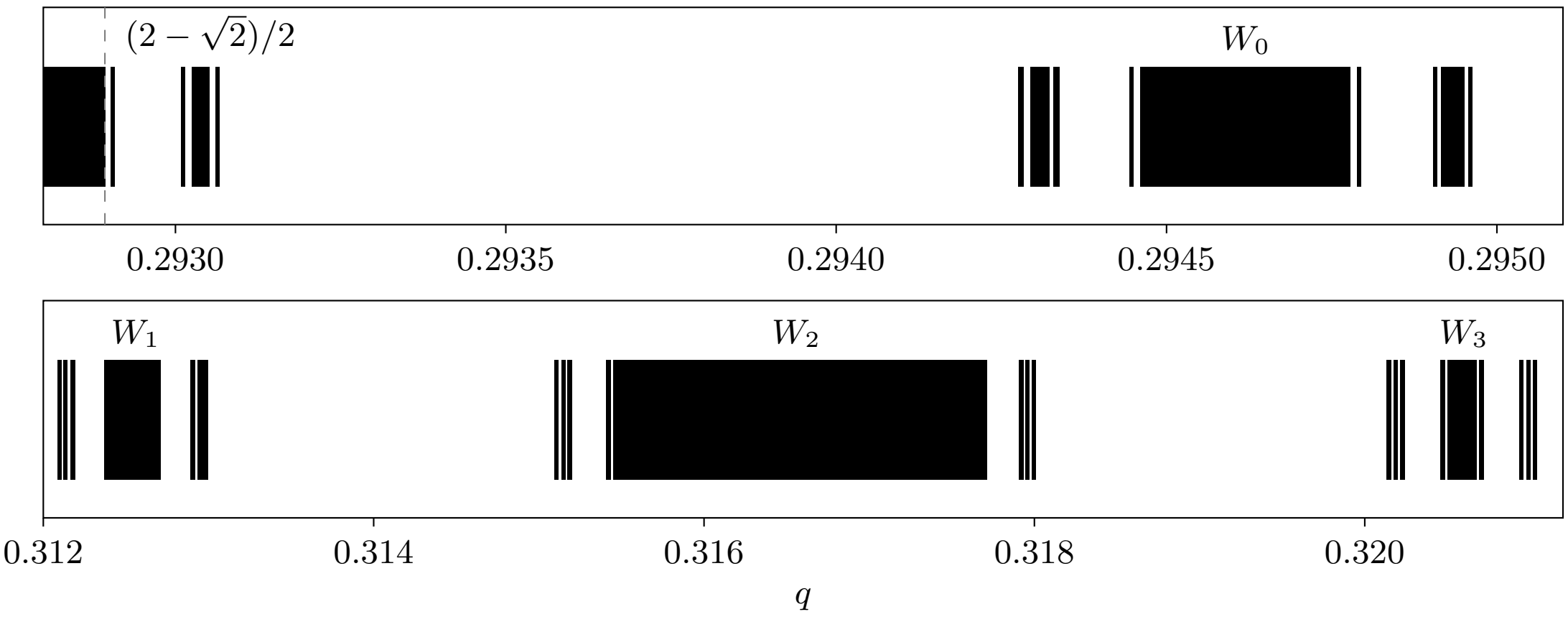

By Corollary~\ref{cor:qstar} all these components lie in $(q_0,q^*]$; the component $\{q^*\}$ corresponds to the infinite word $(0,+)(0,+)\cdots$, and $[a_n,b_n]=W(\emptyset,n)$. Figure~\ref{fig:E} shows the components on a grid of mesh $10^{-6}$: there are $59$ of them in $[0.2928,0.3212]$.

\noindent The longest components and their itineraries are
\begin{center}
\begin{tabular}{llll}
$W_2=[0.3154488,0.3176722]$ & $0\mathrm A$ & $[0.2930244,0.2930515]$ & $2\mathrm A$\\
$W_0=[0.2944603,0.2947784]$ & $1\mathrm A$ & $[0.3121228,0.3121489]$ & $0{-}\,0{+}\,0\mathrm A$\\
$W_1=[0.3124067,0.3126714]$ & $0{-}\,0\mathrm A$ & $[0.3129318,0.3129574]$ & $0{-}\,0{-}\,0\mathrm A$\\
$W_3=[0.3205010,0.3206772]$ & $0{+}\,0\mathrm A$ & $[0.3151357,0.3151605]$ & $0{-}\,1\mathrm A$\\
$[0.2949192,0.2949468]$ & $1{+}\,0\mathrm A$ & $[0.3179463,0.3179664]$ & $0{+}\,1\mathrm A$\\
$[0.2942935,0.2943211]$ & $1{-}\,0\mathrm A$ & $[0.3201799,0.3201984]$ & $0{+}\,0{-}\,0\mathrm A$
\end{tabular}
\end{center}
Enumerating the itineraries we found $364$ components longer than $10^{-8}$; the sum of their lengths is $0.003281$, and the sums of the lengths of the components longer than $10^{-5}$, $10^{-6}$ and $10^{-7}$ are $0.003197$, $0.003258$ and $0.003276$. This suggests that the total length of the nondegenerate components of $E\cap(q_0,q^*]$ is $\approx0.00328$, but we have no rigorous estimate of the remainder. Each endpoint of each nondegenerate component is a limit of other nondegenerate components (in the proof of Theorem~\ref{thm:comp}(a) replace the rejected sets $R_j$ by the sets $W(c',j)$); in particular $E\cap(q_0,q^*]$ has infinitely many accumulation points of components, and immediately to the right of $q_0$ it looks like a ``dust'': for instance $0.29289331\in E$ while $0.29289330,\,0.29289335\notin E$.

\subsection{Continuity of the map $q\mapsto\cen(\Cq)$}\label{subsec:cont}

For nonempty compact sets $A,B\subset\R$ let $d_H(A,B)$ denote the Hausdorff distance, and let $A_n\xrightarrow{H}A$ mean $d_H(A_n,A)\to0$. In this subsection we answer the question whether
\[
q_n\to q\quad\Longrightarrow\quad\C_{q_n}\xrightarrow{H}\Cq\quad\Longrightarrow\quad\cen(\C_{q_n})\xrightarrow{H}\cen(\Cq).
\]
The first implication is always true, the second one is not. We shall use the following well known description of the Hausdorff convergence: if $K_n,K$ are nonempty compact subsets of a fixed bounded interval, then $K_n\xrightarrow{H}K$ if and only if
\begin{itemize}
\item[(U)] the limit of every convergent sequence $\alpha_{n_k}\in K_{n_k}$ $(n_1<n_2<\dots)$ belongs to $K$, and
\item[(L)] every point of $K$ is the limit of a sequence $\alpha_n\in K_n$.
\end{itemize}

\begin{proposition}\label{prop:lip}
For all $q,q'\in(0,\frac12)$ we have $d_H(\Cq,\C_{q'})\le2|q-q'|$. In particular, $q_n\to q$ implies $\C_{q_n}\xrightarrow{H}\Cq$. The same holds for the Cantor sets $C_q$ and for the dual Cantorvals $\CCq$.
\end{proposition}
\begin{proof}
Every point of $C_q=A((1-q)q^{n-1})$ is of the form $e_\varepsilon(q)=(1-q)\sum_{i\ge1}\varepsilon_iq^{i-1}$ with $\varepsilon=(\varepsilon_i)\in\{0,1\}^\N$; we call $\varepsilon$ the address of this point. A segment of order $k-1$ of the construction of $C_q$ consists of the points whose addresses begin with a fixed word $\varepsilon_1\dots\varepsilon_{k-1}$, and the gap of order $k$ removed from this segment has the endpoints with the addresses
\[
\varepsilon_1\dots\varepsilon_{k-1}0111\dots\qquad\text{and}\qquad\varepsilon_1\dots\varepsilon_{k-1}1000\dots,
\]
which do not depend on $q$. Let $\Lambda$ be the set of all pairs $(\varepsilon,\varepsilon')$ of addresses such that either $\varepsilon=\varepsilon'$, or $\varepsilon,\varepsilon'$ are the addresses of the endpoints of a gap of odd order. Since $\Cq$ is the union of $C_q$ and of the closures of the gaps of odd order,
\begin{equation}\label{eq:union}
\Cq=\bigcup_{(\varepsilon,\varepsilon')\in\Lambda}\bigl[e_\varepsilon(q),\,e_{\varepsilon'}(q)\bigr],
\end{equation}
and the index set $\Lambda$ is the same for all $q$.

Let $S(q)=\sum_{i\ge1}\varepsilon_iq^{i-1}$, so that $e_\varepsilon=(1-q)S$. For $q\in(0,\frac12)$ we have $0\le S(q)\le\frac1{1-q}$ and $0\le S'(q)\le\sum_{i\ge2}(i-1)q^{i-2}=\frac1{(1-q)^2}$, hence $e_\varepsilon'(q)=-S(q)+(1-q)S'(q)\in[-\frac1{1-q},\frac1{1-q}]\subset[-2,2]$ and
\begin{equation}\label{eq:addr}
|e_\varepsilon(q)-e_\varepsilon(q')|\le2|q-q'|\qquad\text{for all }q,q'\in(0,\tfrac12).
\end{equation}
Now let $x\in\Cq$. By \eqref{eq:union} there are $(\varepsilon,\varepsilon')\in\Lambda$ and $t\in[0,1]$ with $x=(1-t)e_\varepsilon(q)+te_{\varepsilon'}(q)$. The point $y=(1-t)e_\varepsilon(q')+te_{\varepsilon'}(q')$ belongs to $[e_\varepsilon(q'),e_{\varepsilon'}(q')]\subset\C_{q'}$, and $|x-y|\le2|q-q'|$ by \eqref{eq:addr}. Hence $\operatorname{dist}(x,\C_{q'})\le2|q-q'|$ for every $x\in\Cq$, and by symmetry $\operatorname{dist}(y,\Cq)\le2|q-q'|$ for every $y\in\C_{q'}$. For $C_q$ we use only the pairs with $\varepsilon=\varepsilon'$, and for $\CCq$ the gaps of even order.
\end{proof}

The next proposition is known (\cite[Proposition 3.5 and Theorem 4.2]{BFHLP}); we include the short proof for the convenience of the reader.

\begin{proposition}\label{prop:usc}
Let $A_n,A\subset\R$ be nonempty compact sets with $A_n\xrightarrow{H}A$.
\begin{enumerate}
\item[(i)] If $\alpha_{n_k}\in\cen(A_{n_k})$ for some $n_1<n_2<\dots$ and $\alpha_{n_k}\to\alpha$, then $\alpha\in\cen(A)$. Consequently, $\cen(A_n)\xrightarrow{H}\cen(A)$ if and only if every $\alpha\in\cen(A)$ is the limit of some sequence $\alpha_n\in\cen(A_n)$.
\item[(ii)] If $\cen(A)=\{0\}$, then $\cen(A_n)\xrightarrow{H}\{0\}$, i.e. $\max\cen(A_n)\to0$.
\end{enumerate}
\end{proposition}
\begin{proof}
(i) Let $x\in A$. Choose $x_k\in A_{n_k}$ with $|x_k-x|\le d_H(A_{n_k},A)$. Since $\alpha_{n_k}\in\cen(A_{n_k})$, there is $y_k\in A_{n_k}$ with $|x_k-y_k|=\alpha_{n_k}$, and there is $z_k\in A$ with $|y_k-z_k|\le d_H(A_{n_k},A)$. Passing to a subsequence we may assume that $z_k\to y\in A$. Then $y_k\to y$ and $x_k\to x$, hence $|x-y|=\lim|x_k-y_k|=\alpha$. Taking $A_n=A$ we see that $\cen(A)$ is compact. The sets $\cen(A_n)$ lie in a fixed bounded interval, because $\operatorname{diam}A_n\to\operatorname{diam}A$; thus $K_n=\cen(A_n)$ and $K=\cen(A)$ always satisfy the condition (U), and the second statement of (i) follows.

(ii) The condition (L) is satisfied, because $0\in\cen(A_n)$ for all $n$.
\end{proof}

By \cite[Theorem 3.7]{BFHLP}, at a compact set $A$ with nontrivial center the operator $\cen$ is not continuous, i.e. the condition (L) fails for \emph{some} sequence $A_n\xrightarrow{H}A$ of compact sets. This does not say whether such a sequence can be found inside a given family, for instance among the sets $\C_{q_n}$. For the geometric Cantorvals the answer is as follows. For $q\in[0.276,0.474]$ let $K(q)=\{0\}\cup\{q^{2k}(q-q^2):k\ge0\}$; by Theorem~\ref{thm:struct}, $\cen(\Cq)=K(q)$ for $q\in E$ and $\cen(\Cq)=\{0\}$ for $q\notin E$.

\begin{theorem}\label{thm:cont}
Let $q,q_n\in(0,\frac12)$ and $q_n\to q$.
\begin{enumerate}
\item[(a)] $\C_{q_n}\xrightarrow{H}\Cq$, and the limit of every convergent sequence $\alpha_{n_k}\in\cen(\C_{q_{n_k}})$ belongs to $\cen(\Cq)$.
\item[(b)] If $\cen(\Cq)=\{0\}$, then $\cen(\C_{q_n})\xrightarrow{H}\cen(\Cq)$. If moreover $q\in(0.276,0.474)$, then $\cen(\C_{q_n})=\{0\}$ for all sufficiently large $n$.
\item[(c)] If $q\in(0.276,0.474)$ is an interior point of $E$, then $\cen(\C_{q_n})\xrightarrow{H}\cen(\Cq)$.
\item[(d)] If $q\in(0.276,0.474)$ belongs to $E$ but is not an interior point of $E$, then there is a sequence $p_n\to q$ with $\cen(\C_{p_n})=\{0\}$ for all $n$, so that
\[
d_H\bigl(\cen(\C_{p_n}),\cen(\Cq)\bigr)=q-q^2>0.19\qquad\text{for all }n .
\]
This is the case for $q=q_0$, for $q=q^*$, for every endpoint of every nondegenerate component of $E\cap(q_0,q^*]$, and for every parameter with an infinite itinerary.
\end{enumerate}
Consequently, the map $(0.276,0.474)\ni q\mapsto\cen(\Cq)$ is continuous at $q$ if and only if $q\notin\partial E=E\setminus\operatorname{int}E$.
\end{theorem}
\begin{proof}
(a) follows from Propositions~\ref{prop:lip} and \ref{prop:usc}(i).

(b) The first statement follows from (a) and Proposition~\ref{prop:usc}(ii). If $q\in(0.276,0.474)$, then $q_n\in(0.276,0.474)$ for large $n$, and a nontrivial center $\cen(\C_{q_n})=K(q_n)$ would contain $q_n-q_n^2>0.19$, which contradicts $\max\cen(\C_{q_n})\to0$.

(c) For large $n$ we have $q_n\in E\cap(0.276,0.474)$, hence $\cen(\C_{q_n})=K(q_n)$ and $\cen(\Cq)=K(q)$. Now
\[
d_H\bigl(K(q_n),K(q)\bigr)\le\sup_{k\ge0}\bigl|q_n^{2k}(q_n-q_n^2)-q^{2k}(q-q^2)\bigr|\longrightarrow0,
\]
because each term tends to $0$ and the terms with $k>N$ are smaller than $4^{-N}$.

(d) Since $q$ is not an interior point of $E$, there are $p_n\notin E$ with $p_n\to q$ and $p_n\in(0.276,0.474)$. Then $\cen(\C_{p_n})=\{0\}$ and $\cen(\Cq)=K(q)$ by Theorem~\ref{thm:struct}, and $d_H(\{0\},K(q))=\max K(q)=q-q^2$. It remains to recall which points of $E$ are not interior. By Theorem~\ref{thm:310} and Corollary~\ref{cor:qstar}, $E\cap(0.276,0.474)=(0.276,q_0]\cup\bigl(E\cap(q_0,q^*]\bigr)$. The point $q_0$ is the limit of the intervals $(c_n,d_n)$ of Corollary~\ref{cor:alternate}, which are disjoint from $E$, and $q^*$ is the limit of points $q>q^*$, which do not belong to $E$. An endpoint of a nondegenerate component of $E$ is not an interior point of $E$, and the same is true for the only point of a degenerate component; by Theorem~\ref{thm:comp} the latter are exactly the parameters with infinite itineraries. Conversely, by Theorem~\ref{thm:comp}(c) every point of $E\cap(q_0,q^*]$ which is not of one of these kinds lies in the interior of a nondegenerate component.

The last statement follows from (b), (c) and (d).
\end{proof}

By Theorem~\ref{thm:comp} the set $\partial E\cap(0.276,0.474)$ consists of $q_0$, of the endpoints of the countably many nondegenerate components of $E\cap(q_0,q^*]$, and of the continuum many parameters with infinite itineraries. It is a closed set with empty interior. Thus $q\mapsto\cen(\Cq)$ is continuous on an open dense subset of $(0.276,0.474)$ and discontinuous on an uncountable closed nowhere dense set contained in $[q_0,q^*]$. For instance, at $q^*$ the centers are equal to $\{0\}$ on the right, while on the left the centers of $\Cq$ for $q$ in the windows $V_k$ of Corollary~\ref{cor:qstar} are $K(q)\to K(q^*)$, and between the windows there are again ratios with trivial centers. The statements (a) and the first part of (b) hold for all $q\in(0,\frac12)$; for $q<0.276$, where the center is nontrivial but not known completely, we do not know at which $q$ the map $q\mapsto\cen(\Cq)$ is continuous.

\section{Dual Cantorvals}\label{sec:dual}

\begin{figure}[H]
\centering
\begin{tikzpicture}[x=1cm,y=1cm]
\draw[line width=1.2pt] (0.0000,0) -- (0.1134,0);
\draw[line width=1.2pt] (0.2646,0) -- (0.3780,0);
\draw[line width=1.2pt] (0.8820,0) -- (0.9954,0);
\draw[line width=1.2pt] (1.1466,0) -- (1.2600,0);
\draw[line width=1.2pt] (2.9400,0) -- (3.0534,0);
\draw[line width=1.2pt] (3.2046,0) -- (3.3180,0);
\draw[line width=1.2pt] (3.8220,0) -- (3.9354,0);
\draw[line width=1.2pt] (4.0866,0) -- (4.2000,0);
\draw[line width=3.2pt] (1.2600,0) -- (2.9400,0);
\draw[line width=3.2pt] (0.1134,0) -- (0.2646,0);
\draw[line width=3.2pt] (0.9954,0) -- (1.1466,0);
\draw[line width=3.2pt] (3.0534,0) -- (3.2046,0);
\draw[line width=3.2pt] (3.9354,0) -- (4.0866,0);
\draw[line width=1.2pt] (9.8000,0) -- (9.9134,0);
\draw[line width=1.2pt] (10.0646,0) -- (10.1780,0);
\draw[line width=1.2pt] (10.6820,0) -- (10.7954,0);
\draw[line width=1.2pt] (10.9466,0) -- (11.0600,0);
\draw[line width=1.2pt] (12.7400,0) -- (12.8534,0);
\draw[line width=1.2pt] (13.0046,0) -- (13.1180,0);
\draw[line width=1.2pt] (13.6220,0) -- (13.7354,0);
\draw[line width=1.2pt] (13.8866,0) -- (14.0000,0);
\draw[line width=3.2pt] (11.0600,0) -- (12.7400,0);
\draw[line width=3.2pt] (9.9134,0) -- (10.0646,0);
\draw[line width=3.2pt] (10.7954,0) -- (10.9466,0);
\draw[line width=3.2pt] (12.8534,0) -- (13.0046,0);
\draw[line width=3.2pt] (13.7354,0) -- (13.8866,0);
\node at (4.2000,0) {\footnotesize(};
\node at (9.8000,0) {\footnotesize)};
\node[anchor=north east,rotate=60,font=\scriptsize,inner sep=1pt] at (0.0000,-0.1) {$0$};
\node[anchor=north east,rotate=60,font=\scriptsize,inner sep=1pt] at (0.3780,-0.1) {$q^3$};
\node[anchor=north east,rotate=60,font=\scriptsize,inner sep=1pt] at (0.8820,-0.1) {$q^2-q^3$};
\node[anchor=north east,rotate=60,font=\scriptsize,inner sep=1pt] at (1.2600,-0.1) {$q^2$};
\node[anchor=north east,rotate=60,font=\scriptsize,inner sep=1pt] at (4.2000,-0.1) {$q$};
\node[anchor=north east,rotate=60,font=\scriptsize,inner sep=1pt] at (9.8000,-0.1) {$1-q$};
\node[anchor=north east,rotate=60,font=\scriptsize,inner sep=1pt] at (11.0600,-0.1) {$1-q+q^2$};
\node[anchor=north east,rotate=60,font=\scriptsize,inner sep=1pt] at (13.6220,-0.1) {$1-q^3$};
\node[anchor=north east,rotate=60,font=\scriptsize,inner sep=1pt] at (14.0000,-0.1) {$1$};
\end{tikzpicture}
\caption{The dual Cantorval $\CCq$: two copies $q\Cq$ and $1-q+q\Cq$ separated by the gap $(q,1-q)$.}\label{fig:dual}
\end{figure}
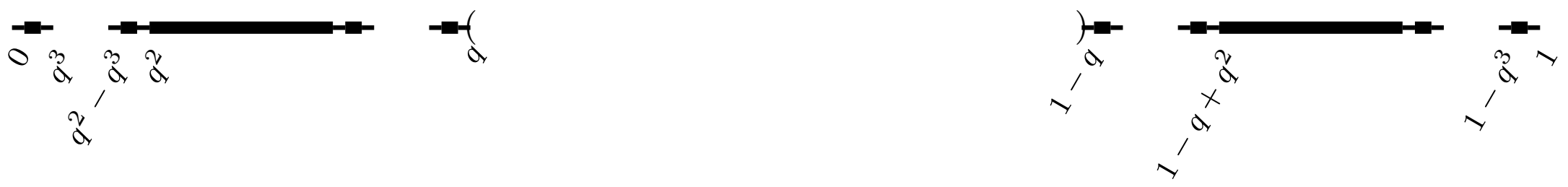

For $q\in(0,\frac12)$ the \emph{dual geometric Cantorval} is $\CCq=[0,1]\setminus\interior\Cq=C_q\cup\bigcup_{n\in\N}G_{2n}$: its gaps are the gaps of $C_q$ of odd order and its nontrivial components are the closures of the gaps of even order. Clearly
\begin{equation}\label{eq:dual}
\CCq=q\Cq\ \sqcup\ \bigl(1-q+q\Cq\bigr)=\{0,1-q\}+q\Cq,
\end{equation}
see Figure~\ref{fig:dual}.

\begin{theorem}\label{thm:41}
$\cen(\CCq)\supset q\,\cen(\Cq)\cup\{1-q\}$.
\end{theorem}
\begin{proof}
By \eqref{eq:dual}, Fact~\ref{fact:union}, Fact~\ref{fact:trans} and Fact~\ref{fact:scal},
\[
\cen(\CCq)\supset \cen(q\Cq)\cap \cen(1-q+q\Cq)=\cen(q\Cq)=q\,\cen(\Cq),
\]
and by \eqref{eq:dual} and Fact~\ref{fact:sum}, $\cen(\CCq)\supset \cen(\{0,1-q\})=\{0,1-q\}$.
\end{proof}

\begin{theorem}\label{thm:42}
For every $q\in(0,\frac12)$ we have $\cen(\CCq)=q\,\cen(\Cq)\cup\{1-q\}$.
\end{theorem}
\begin{proof}
By Theorem~\ref{thm:41} it is enough to prove the inclusion ``$\subset$''. Let $\alpha\in \cen(\CCq)$, $\alpha>0$. Since $0\in\CCq\subset[0,\infty)$, Fact~\ref{fact:sub} gives $\alpha\in\CCq\subset[0,q]\cup[1-q,1]$. The point $1-q\in\CCq$ has a partner at distance $\alpha$, which is either $1-q+\alpha\le1$ or $1-q-\alpha\ge0$; in both cases $\alpha\le1-q$. Hence $\alpha=1-q$ or $\alpha\le q$. Assume $\alpha\le q$ and put
\[
\beta=\frac\alpha q\in(0,1],\qquad g=\frac{1-2q}{q},\qquad \delta=1+g-\beta .
\]
By \eqref{eq:dual}, $\frac1q\CCq=\Cq\cup(\Cq+1+g)$. Let $y\in\Cq$. The point $qy\in\CCq$ has a partner in $\CCq$ at distance $\alpha$, which means that
\begin{equation}\label{eq:dualpartner}
y-\beta\in\Cq\qquad\text{or}\qquad y+\beta\in\Cq\qquad\text{or}\qquad y-\delta\in\Cq
\end{equation}
(the last case occurs when the partner lies in $1-q+q\Cq$; note that $y+\beta-(1+g)=y-\delta$, and that $y-\beta\notin\Cq+1+g$).

\emph{Case $\delta>\frac12$.} For $y\in\Cq\cap[0,\frac12]$ we have $y-\delta<0$, so by \eqref{eq:dualpartner} $y-\beta\in\Cq$ or $y+\beta\in\Cq$. By the symmetry of $\Cq$ the same holds for $y\in\Cq\cap[\frac12,1]$. Thus $\beta\in\cen(\Cq)$ and $\alpha\in q\,\cen(\Cq)$.

\emph{Case $\delta\le\frac12$.} Then $\beta=1+g-\delta\ge\frac12+g$. Let $y\in\Cq\cap(1-\beta,\delta)$. Then $y+\beta>1$, $y-\delta<0$ and $y-\beta<\delta-\beta\le0$, which contradicts \eqref{eq:dualpartner}. Hence $\Cq\cap(1-\beta,\delta)=\emptyset$. Since $\alpha\in\CCq\cap[0,q]=q\Cq$, we have $\beta\in\Cq$ and $1-\beta\in\Cq$. Thus $(1-\beta,\delta)=(1-\beta,1-\beta+g)\subset[0,\frac12]$ is contained in a gap of $\Cq$, and this gap has length at least $g$. But the longest gaps of $\Cq$ have length $q(1-2q)<\frac{1-2q}{q}=g$; a contradiction.
\end{proof}

For $q=\frac13$ Theorem~\ref{thm:42} recovers the second part of Theorem~\ref{thm:third}. By Example~\ref{ex:04}, Example~\ref{ex:03} and Theorem~\ref{thm:42} we obtain:
\begin{corollary}\label{cor:43}
$\cen(\CC_{0.4})=\{0,0.6\}$ and $\cen(\CC_{0.3})=\{0,0.7\}$.
\end{corollary}
More generally, Theorems~\ref{thm:struct}, \ref{thm:B} and \ref{thm:42} give the complete description of the center of the dual Cantorvals in the range $[0.276,0.474]$:
\begin{corollary}\label{cor:dualE}
For every $q\in[0.276,\,0.474]$
\[
\cen(\CCq)=\begin{cases}\{0,1-q\}\cup\{q^{2n+1}(q-q^2):\ n\ge0\}, & \text{if } q\in E,\\[3pt]\{0,1-q\}, & \text{if } q\notin E.\end{cases}
\]
In particular $\cen(\CCq)=\{0,1-q\}$ for every $q\in(q^*,0.474]$, and $\cen(\CC_{5/16})=\{0,\frac{11}{16}\}\cup\{\frac{275}{4096}\cdot(\frac{25}{256})^n:\ n\ge0\}$.
\end{corollary}

\section{Open problems}\label{sec:problems}

A natural conjecture, suggested by Theorems~\ref{thm:35}, \ref{thm:39} and \ref{thm:310}, was that $\cen(\Cq)=\{0\}$ for all $q\in(\frac{2-\sqrt2}2,\frac12)$. By Theorem~\ref{thm:windows} this is false, and by Theorem~\ref{thm:B} the set of those $q$ for which the center is trivial is not an interval, although its infimum is $\frac{2-\sqrt2}2$. The following questions remain open.

\begin{problem}\label{prob:struct}
Is $\cen(\Cq)=\{0\}$ for all $q\in(0.474,\frac12)$? By Theorem~\ref{thm:above13} we have $q-q^2\notin\cen(\Cq)$ there, and by the proof of Theorem~\ref{thm:R} it suffices to cover $(\frac{q^2}2,q^2]$ and $(q-q^2,\frac12]$ by the intervals \eqref{eq:LU} of finitely many triples. For $q$ close to $\frac12$ the filled intervals become short and the number of triples needed grows: with gaps of order at most $8$ the minimal numbers are $5$ and $18$ for $q=0.474$, and $12$ and $37$ for $q=0.486$. Three longer chains (of $24$, $42$ and $9$ triples), which we do not reproduce here, give $\cen(\Cq)=\{0\}$ for all $q\in(0.474,0.485]$, but a proof for all $q<\frac12$ seems to require an infinite family of triples. No nontrivial element of $\cen(\Cq)$ has been found for $q>q^*$.
\end{problem}

\begin{problem}
Describe $\cen(\Cq)$ for $q\in(q_3,0.276)$, $q_3\approx0.25865$. By Remark~\ref{rem:range} the structure theorem fails there: for some $q$ in this range $q-q^3\in\cen(\Cq)$. Is the set $\{q:\ q-q^n\in\cen(\Cq)\}$, $n\ge3$, governed by a map similar to that of Theorem~\ref{thm:orbit}?
\end{problem}

\begin{problem}
By Theorem~\ref{thm:comp}, $E\cap(\frac{2-\sqrt2}{2},q^*]$ consists of countably many closed intervals with algebraic endpoints (of total length $\approx0.0033$) and of the set $N$ of the parameters with infinite itineraries, which has the cardinality of the continuum and consists of degenerate components of $E$. Is the Lebesgue measure of $N$ equal to zero? What is the Hausdorff dimension of $N$?
\end{problem}

\begin{problem}
By Theorem~\ref{thm:cont} the map $q\mapsto \cen(\Cq)$ is continuous at a point $q\in(0.276,0.474)$ if and only if $q$ is not a boundary point of $E$. Describe its points of continuity in the remaining part of $(0,\frac12)$, in particular for $q<0.276$, where $\cen(\Cq)$ is nontrivial and may contain intervals. (For $q>0.474$ the map is continuous at every $q$ with $\cen(\Cq)=\{0\}$, so this part of the question is contained in Problem~\ref{prob:struct}.)
\end{problem}

\section{Related areas and possible applications}\label{sec:appl}

The questions studied in this paper are of a theoretical nature. Nevertheless, achievement sets, sets of $P$-sums and Cantorvals appear in several areas in which a set is given and one asks by what simple mechanism it can be produced. We indicate where the center of distances, and results of the kind obtained here, may be useful.

\emph{Ranges of purely atomic measures.} The achievement set $A(x_n)$ is exactly the range $\{\mu(B):B\subset\N\}$ of the finite purely atomic measure $\mu$ whose atoms have the masses $x_n$ \cite{F}. Thus the achievable sets are the possible ranges of such measures, and the inclusion $\{x_n\}\subset\cen(A(x_n))$ makes the center of distances the basic tool in the inverse problem of recovering the masses of the atoms from the range \cite{BGM}: all masses have to be found in the center. For a set of the type considered here Theorem~\ref{thm:struct} reduces the list of candidates to the empty set or to one geometric sequence, and Example~\ref{ex:516} shows how the question is then settled.

\emph{Random series and self-similar measures.} If $\varepsilon_n$ are independent random variables with values $0$ and $1$, then $A(x_n)$ is the support of the distribution of the random series $\sum\varepsilon_nx_n$; for $x_n=q^n$ these are, up to an affine change of the variable, the Bernoulli convolutions \cite{PSS}. More generally, $S_P(q^n)$ is the support of the self-similar measure obtained when the digits are drawn from a finite set $P$. The question whether a given compact set is the support of such a distribution is the question of achievability, and of representability as a set of $P$-sums. The geometric Cantorvals are never supports of random series of the first kind \cite{BFGPS}, for $q\le\frac13$ they are supports of self-similar measures, and by Fact~\ref{fact:P} for the ratios with $\cen(\Cq)=\{0\}$ every admissible digit set $P$ (normalized as in Section~\ref{sec:prelim}) must itself have trivial center of distances.

\emph{Number systems with general digit sets.} The set $S_P(q^n)$ consists of the numbers which have an expansion in the base $q^{-1}$ with digits from $P$; for digit sets with gaps these are the expansions with deleted digits \cite{PS}. By Theorem~\ref{thm:ifs}, for $q\le\frac13$ the set $\Cq=S_\Sigma(q^{2n-2})$ is of this form, with overlapping pieces, so that many numbers have several expansions. Redundant expansions of this kind are used in practice: in analog-to-digital conversion the $\beta$-encoders exploit the overlaps in order to make the conversion robust against the imperfections of the quantizer \cite{DDGV}. The freedom in the choice of the set $\Sigma$ in Examples~\ref{ex:ifs13} and \ref{ex:03} is a simple model of this redundancy, and the center of distances gives necessary conditions which a digit set must satisfy if a prescribed set is to be the set of representable numbers.

\emph{Sums of Cantor sets.} Cantorvals are one of the possible forms of the arithmetic sum of two Cantor sets \cite{MO}. Such sums play a central role in the study of homoclinic bifurcations of dynamical systems \cite{PT}, and they occur as spectra of two-dimensional models of quasicrystals: the spectrum of the square Fibonacci Hamiltonian is the sum of two copies of a Cantor set \cite{DGS}. The sum of two achievement sets is an achievement set, so non-achievability is an obstruction to decompositions of this kind (cf. \cite{GM}).

\emph{Stability with respect to the parameter.} In applications a set is usually known only approximately, or it depends on a parameter which is known with a finite accuracy. Theorem~\ref{thm:cont} describes exactly when the center of distances of a geometric Cantorval can be trusted in such a situation: although the map $q\mapsto\Cq$ is Lipschitz, the center may change abruptly; it is stable precisely outside the boundary of the exceptional set $E$, and a trivial center is always stable. The same phenomenon should be expected for other families of self-similar sets with overlaps.

Finally, the methods of this paper --- explicit witnesses, chains of triples whose verification reduces to polynomial inequalities, the description of the exceptional parameters by the itineraries of an expanding map, and the exact decision procedure of Subsection~\ref{subsec:proc} --- use only the self-similar structure of $\Cq$. They can be applied to other one-parameter families of self-similar sets with overlaps.

\section{An interactive application}\label{sec:demo}

The paper is accompanied by an interactive web application. For every theorem, lemma, example and open problem of the paper it contains a page with the statement, the proof and a computation carried out in exact arithmetic for the parameters chosen by the reader. For instance, one can choose a ratio $q$ and a distance $\alpha$ and see the witness which excludes $\alpha$ from $\cen(\Cq)$, follow the chains of Theorem~\ref{thm:R} for a given $q$, or compute the component of the exceptional set which corresponds to a given itinerary. The numerical values quoted in the paper can be recomputed there.

The application is available at \url{https://cantorvals.piojas.pl/}. The password is the current date, according to Central European Time, written in the format DDMMYYYY; for instance, on 4 December 2026 the password is \texttt{04122026}.

\section*{Acknowledgements}

The second author would like to thank Professor Artur Bartoszewicz for fruitful discussions and for posing some of the open questions contained in this paper. The discussions took place during the Workshops on Real Analysis held at the University of Szczecin in 2022 and 2023.

\appendix
\section{The chains D and E}\label{app:cert}

The following two tables contain the chains D and E used in Step~3 of the proof of Theorem~\ref{thm:R}; the notation is that of Tables~\ref{tab:chainA}--\ref{tab:chainL}.

{\scriptsize\setlength{\tabcolsep}{2.5pt}
\begin{longtable}{@{}r>{\raggedright\arraybackslash}p{2.3cm}>{\raggedright\arraybackslash}p{2.7cm}>{\raggedright\arraybackslash}p{3.2cm}>{\raggedright\arraybackslash}p{4.8cm}>{\raggedright\arraybackslash}p{1.8cm}@{}}
\caption{The chain D: $q\in[0.43,\,0.46]$, target $(q-q^2,\frac12]$.}\label{tab:chainD}\\
\toprule
$i$ & $I$ & $G_1$ & $G_2$ & $(L_i,\ U_i)$ & $U_i>L_{i+1}$\\ \midrule \endfirsthead
\toprule $i$ & $I$ & $G_1$ & $G_2$ & $(L_i,\ U_i)$ & $U_i>L_{i+1}$\\ \midrule \endhead
\bottomrule \endfoot
1 & $[q,\allowbreak\ 1\allowbreak -q]$ & $(q^{2},\allowbreak\ q\allowbreak -q^{2})$ & $(1\allowbreak -q\allowbreak +q^{2}\allowbreak -q^{4}\allowbreak +q^{5}\allowbreak -q^{7}\allowbreak +q^{8},\allowbreak\ 1\allowbreak -q\allowbreak +q^{2}\allowbreak -q^{4}\allowbreak +q^{5}\allowbreak -q^{8})$ & $\bigl(\tfrac1{2}(1\allowbreak -2q\allowbreak +2q^{2}\allowbreak -q^{4}\allowbreak +q^{5}\allowbreak -q^{7}\allowbreak +q^{8}),$ \newline $\tfrac1{2}(1\allowbreak -q\allowbreak -q^{4}\allowbreak +q^{5}\allowbreak -q^{8})\bigr)$ & $q<0.46996$\\[2pt]
2 & $[q,\allowbreak\ 1\allowbreak -q]$ & $(q^{2},\allowbreak\ q\allowbreak -q^{2})$ & $(1\allowbreak -q\allowbreak +q^{2},\allowbreak\ 1\allowbreak -q^{2})$ & $\bigl(\tfrac1{2}(1\allowbreak -2q\allowbreak +2q^{2}),$ \newline $\tfrac1{2}(1\allowbreak -2q^{2})\bigr)$ & $q<0.46277$\\[2pt]
3 & $[q,\allowbreak\ 1\allowbreak -q]$ & $(q^{2},\allowbreak\ q\allowbreak -q^{2})$ & $(1\allowbreak -q^{2}\allowbreak +q^{4}\allowbreak -q^{5}\allowbreak +q^{6},\allowbreak\ 1\allowbreak -q^{2}\allowbreak +q^{4}\allowbreak -q^{6})$ & $\bigl(\tfrac1{2}(1\allowbreak -q\allowbreak +q^{4}\allowbreak -q^{5}\allowbreak +q^{6}),$ \newline $\tfrac1{2}(1\allowbreak -2q^{2}\allowbreak +q^{4}\allowbreak -q^{6})\bigr)$ & $q<0.46269$\\[2pt]
4 & $[q^{3},\allowbreak\ q^{2}\allowbreak -q^{3}]$ & $(-\infty,0)$ & $(q\allowbreak -q^{4}\allowbreak +q^{8},\allowbreak\ q\allowbreak -q^{4}\allowbreak +q^{7}\allowbreak -q^{8})$ & $\bigl(q\allowbreak -q^{2}\allowbreak +q^{3}\allowbreak -q^{4}\allowbreak +q^{8},$ \newline $q\allowbreak -q^{3}\allowbreak -q^{4}\allowbreak +q^{7}\allowbreak -q^{8}\bigr)$ & $q<0.47278$\\[2pt]
5 & $[q^{3},\allowbreak\ q^{2}\allowbreak -q^{3}]$ & $(-\infty,0)$ & $(q\allowbreak -q^{4}\allowbreak +q^{5}\allowbreak -q^{6}\allowbreak +q^{8},\allowbreak\ q\allowbreak -q^{4}\allowbreak +q^{5}\allowbreak -q^{6}\allowbreak +q^{7}\allowbreak -q^{8})$ & $\bigl(q\allowbreak -q^{2}\allowbreak +q^{3}\allowbreak -q^{4}\allowbreak +q^{5}\allowbreak -q^{6}\allowbreak +q^{8},$ \newline $q\allowbreak -q^{3}\allowbreak -q^{4}\allowbreak +q^{5}\allowbreak -q^{6}\allowbreak +q^{7}\allowbreak -q^{8}\bigr)$ & $q<0.46967$\\[2pt]
6 & $[q^{3},\allowbreak\ q^{2}\allowbreak -q^{3}]$ & $(-\infty,0)$ & $(q\allowbreak -q^{5}\allowbreak +q^{8},\allowbreak\ q\allowbreak -q^{5}\allowbreak +q^{7}\allowbreak -q^{8})$ & $\bigl(q\allowbreak -q^{2}\allowbreak +q^{3}\allowbreak -q^{5}\allowbreak +q^{8},$ \newline $q\allowbreak -q^{3}\allowbreak -q^{5}\allowbreak +q^{7}\allowbreak -q^{8}\bigr)$ & $q<0.47278$\\[2pt]
7 & $[q^{3},\allowbreak\ q^{2}\allowbreak -q^{3}]$ & $(-\infty,0)$ & $(q\allowbreak -q^{6}\allowbreak +q^{8},\allowbreak\ q\allowbreak -q^{6}\allowbreak +q^{7}\allowbreak -q^{8})$ & $\bigl(q\allowbreak -q^{2}\allowbreak +q^{3}\allowbreak -q^{6}\allowbreak +q^{8},$ \newline $q\allowbreak -q^{3}\allowbreak -q^{6}\allowbreak +q^{7}\allowbreak -q^{8}\bigr)$ & $q<0.46277$\\[2pt]
8 & $\{q^{3}\allowbreak -q^{4}\}$ & $(-\infty,0)$ & $(q\allowbreak -q^{3}\allowbreak +q^{4},\allowbreak\ q\allowbreak -q^{4})$ & $\bigl(q\allowbreak -2q^{3}\allowbreak +2q^{4},$ \newline $q\allowbreak -q^{3}\bigr)$ & $q>0.42878$\\[2pt]
9 & $[q,\allowbreak\ 1\allowbreak -q]$ & $(q^{2}\allowbreak -q^{3}\allowbreak +q^{4},\allowbreak\ q^{2}\allowbreak -q^{4})$ & $(1\allowbreak -q^{2}\allowbreak +q^{4},\allowbreak\ 1\allowbreak -q^{2}\allowbreak +q^{3}\allowbreak -q^{4})$ & $\bigl(\tfrac1{2}(1\allowbreak -2q^{2}\allowbreak +2q^{4}),$ \newline $\tfrac1{2}(1\allowbreak -2q^{2}\allowbreak +2q^{3}\allowbreak -2q^{4})\bigr)$ & $q<0.46277$\\[2pt]
10 & $[q,\allowbreak\ 1\allowbreak -q]$ & $(q^{2}\allowbreak -q^{3}\allowbreak +q^{4},\allowbreak\ q^{2}\allowbreak -q^{4})$ & $(1\allowbreak -q^{2}\allowbreak +q^{3}\allowbreak -q^{4}\allowbreak +q^{6}\allowbreak -q^{7}\allowbreak +q^{8},\allowbreak\ 1\allowbreak -q^{2}\allowbreak +q^{3}\allowbreak -q^{4}\allowbreak +q^{6}\allowbreak -q^{8})$ & $\bigl(\tfrac1{2}(1\allowbreak -2q^{2}\allowbreak +q^{3}\allowbreak +q^{6}\allowbreak -q^{7}\allowbreak +q^{8}),$ \newline $\tfrac1{2}(1\allowbreak -2q^{2}\allowbreak +2q^{3}\allowbreak -2q^{4}\allowbreak +q^{6}\allowbreak -q^{8})\bigr)$ & $q<0.47042$\\[2pt]
11 & $[q,\allowbreak\ 1\allowbreak -q]$ & $(q^{2}\allowbreak -q^{3}\allowbreak +q^{4},\allowbreak\ q^{2}\allowbreak -q^{4})$ & $(1\allowbreak -q^{2}\allowbreak +q^{3}\allowbreak -q^{4}\allowbreak +q^{5}\allowbreak -q^{6}\allowbreak +q^{8},\allowbreak\ 1\allowbreak -q^{2}\allowbreak +q^{3}\allowbreak -q^{4}\allowbreak +q^{5}\allowbreak -q^{6}\allowbreak +q^{7}\allowbreak -q^{8})$ & $\bigl(\tfrac1{2}(1\allowbreak -2q^{2}\allowbreak +q^{3}\allowbreak +q^{5}\allowbreak -q^{6}\allowbreak +q^{8}),$ \newline $\tfrac1{2}(1\allowbreak -2q^{2}\allowbreak +2q^{3}\allowbreak -2q^{4}\allowbreak +q^{5}\allowbreak -q^{6}\allowbreak +q^{7}\allowbreak -q^{8})\bigr)$ & $q<0.47340$\\[2pt]
12 & $[q,\allowbreak\ 1\allowbreak -q]$ & $(q^{2}\allowbreak -q^{3}\allowbreak +q^{4},\allowbreak\ q^{2}\allowbreak -q^{4})$ & $(1\allowbreak -q^{2}\allowbreak +q^{3}\allowbreak -q^{4}\allowbreak +q^{5}\allowbreak -q^{7}\allowbreak +q^{8},\allowbreak\ 1\allowbreak -q^{2}\allowbreak +q^{3}\allowbreak -q^{4}\allowbreak +q^{5}\allowbreak -q^{8})$ & $\bigl(\tfrac1{2}(1\allowbreak -2q^{2}\allowbreak +q^{3}\allowbreak +q^{5}\allowbreak -q^{7}\allowbreak +q^{8}),$ \newline $\tfrac1{2}(1\allowbreak -2q^{2}\allowbreak +2q^{3}\allowbreak -2q^{4}\allowbreak +q^{5}\allowbreak -q^{8})\bigr)$ & $0.40329<q<0.46472$\\[2pt]
13 & $[q\allowbreak -q^{2}\allowbreak +q^{3},\allowbreak\ q\allowbreak -q^{3}]$ & $(-\infty,0)$ & $(1\allowbreak -q\allowbreak +q^{2}\allowbreak -q^{3}\allowbreak +q^{4}\allowbreak -q^{7}\allowbreak +q^{8},\allowbreak\ 1\allowbreak -q\allowbreak +q^{2}\allowbreak -q^{3}\allowbreak +q^{4}\allowbreak -q^{8})$ & $\bigl(\max\{\tfrac1{2}(1\allowbreak -q\allowbreak +q^{2}\allowbreak -q^{3}\allowbreak +q^{4}\allowbreak -q^{7}\allowbreak +q^{8}),\ 1\allowbreak -2q\allowbreak +q^{2}\allowbreak +q^{4}\allowbreak -q^{7}\allowbreak +q^{8}\},$ \newline $1\allowbreak -2q\allowbreak +2q^{2}\allowbreak -2q^{3}\allowbreak +q^{4}\allowbreak -q^{8}\bigr)$ & $q<0.46873$\\[2pt]
14 & $[q\allowbreak -q^{2}\allowbreak +q^{7},\allowbreak\ q\allowbreak -q^{2}\allowbreak +q^{6}\allowbreak -q^{7}]$ & $(-\infty,0)$ & $(1\allowbreak -q\allowbreak +q^{3}\allowbreak -q^{4}\allowbreak +q^{6},\allowbreak\ 1\allowbreak -q\allowbreak +q^{3}\allowbreak -q^{4}\allowbreak +q^{5}\allowbreak -q^{6})$ & $\bigl(1\allowbreak -2q\allowbreak +q^{2}\allowbreak +q^{3}\allowbreak -q^{4}\allowbreak +q^{7},$ \newline $1\allowbreak -2q\allowbreak +q^{2}\allowbreak +q^{3}\allowbreak -q^{4}\allowbreak +q^{5}\allowbreak -q^{6}\allowbreak -q^{7}\bigr)$ & $q<0.46259$\\[2pt]
15 & $[q,\allowbreak\ 1\allowbreak -q]$ & $(q^{2}\allowbreak -q^{3}\allowbreak +q^{4},\allowbreak\ q^{2}\allowbreak -q^{4})$ & $(1\allowbreak -q^{2}\allowbreak +q^{3}\allowbreak -q^{5}\allowbreak +q^{8},\allowbreak\ 1\allowbreak -q^{2}\allowbreak +q^{3}\allowbreak -q^{5}\allowbreak +q^{7}\allowbreak -q^{8})$ & $\bigl(\tfrac1{2}(1\allowbreak -2q^{2}\allowbreak +q^{3}\allowbreak +q^{4}\allowbreak -q^{5}\allowbreak +q^{8}),$ \newline $\tfrac1{2}(1\allowbreak -2q^{2}\allowbreak +2q^{3}\allowbreak -q^{4}\allowbreak -q^{5}\allowbreak +q^{7}\allowbreak -q^{8})\bigr)$ & $0.39782<q<0.47106$\\[2pt]
16 & $[q\allowbreak -q^{2}\allowbreak +q^{3},\allowbreak\ q\allowbreak -q^{3}]$ & $(-\infty,0)$ & $(1\allowbreak -q\allowbreak +q^{2}\allowbreak -q^{3}\allowbreak +q^{4},\allowbreak\ 1\allowbreak -q\allowbreak +q^{2}\allowbreak -q^{4})$ & $\bigl(\max\{\tfrac1{2}(1\allowbreak -q\allowbreak +q^{2}\allowbreak -q^{3}\allowbreak +q^{4}),\ 1\allowbreak -2q\allowbreak +q^{2}\allowbreak +q^{4}\},$ \newline $1\allowbreak -2q\allowbreak +2q^{2}\allowbreak -q^{3}\allowbreak -q^{4}\bigr)$ & $q<0.46290$\\[2pt]
17 & $[q\allowbreak -q^{2}\allowbreak +q^{3},\allowbreak\ q\allowbreak -q^{3}]$ & $(-\infty,0)$ & $(1\allowbreak -q\allowbreak +q^{2}\allowbreak -q^{4}\allowbreak +q^{6},\allowbreak\ 1\allowbreak -q\allowbreak +q^{2}\allowbreak -q^{4}\allowbreak +q^{5}\allowbreak -q^{6})$ & $\bigl(\max\{\tfrac1{2}(1\allowbreak -q\allowbreak +q^{2}\allowbreak -q^{4}\allowbreak +q^{6}),\ 1\allowbreak -2q\allowbreak +q^{2}\allowbreak +q^{3}\allowbreak -q^{4}\allowbreak +q^{6}\},$ \newline $1\allowbreak -2q\allowbreak +2q^{2}\allowbreak -q^{3}\allowbreak -q^{4}\allowbreak +q^{5}\allowbreak -q^{6}\bigr)$ & $q<0.46408$\\[2pt]
18 & $[q\allowbreak -q^{2}\allowbreak +q^{3},\allowbreak\ q\allowbreak -q^{3}]$ & $(-\infty,0)$ & $(1\allowbreak -q\allowbreak +q^{2}\allowbreak -q^{5}\allowbreak +q^{8},\allowbreak\ 1\allowbreak -q\allowbreak +q^{2}\allowbreak -q^{5}\allowbreak +q^{7}\allowbreak -q^{8})$ & $\bigl(1\allowbreak -2q\allowbreak +q^{2}\allowbreak +q^{3}\allowbreak -q^{5}\allowbreak +q^{8},$ \newline $1\allowbreak -2q\allowbreak +2q^{2}\allowbreak -q^{3}\allowbreak -q^{5}\allowbreak +q^{7}\allowbreak -q^{8}\bigr)$ & $q<0.46756$\\[2pt]
19 & $[q\allowbreak -q^{3}\allowbreak +q^{7},\allowbreak\ q\allowbreak -q^{3}\allowbreak +q^{6}\allowbreak -q^{7}]$ & $(-\infty,0)$ & $(1\allowbreak -q\allowbreak +q^{2},\allowbreak\ 1\allowbreak -q^{2})$ & $\bigl(1\allowbreak -2q\allowbreak +q^{2}\allowbreak +q^{3}\allowbreak -q^{6}\allowbreak +q^{7},$ \newline $1\allowbreak -q\allowbreak -q^{2}\allowbreak +q^{3}\allowbreak -q^{7}\bigr)$ & $q<0.46662$\\[2pt]
20 & $\{q\allowbreak -q^{2}\allowbreak +q^{3}\allowbreak -q^{5}\allowbreak +q^{6}\}$ & $(-\infty,0)$ & $(1\allowbreak -q\allowbreak +q^{2},\allowbreak\ 1\allowbreak -q^{2})$ & $\bigl(1\allowbreak -2q\allowbreak +2q^{2}\allowbreak -q^{3}\allowbreak +q^{5}\allowbreak -q^{6},$ \newline $1\allowbreak -q\allowbreak -q^{3}\allowbreak +q^{5}\allowbreak -q^{6}\bigr)$ & $q<0.46277$\\[2pt]
21 & $\{q\allowbreak -q^{2}\allowbreak +q^{3}\allowbreak -q^{4}\}$ & $(-\infty,0)$ & $(1\allowbreak -q\allowbreak +q^{2},\allowbreak\ 1\allowbreak -q^{2})$ & $\bigl(1\allowbreak -2q\allowbreak +2q^{2}\allowbreak -q^{3}\allowbreak +q^{4},$ \newline $1\allowbreak -q\allowbreak -q^{3}\allowbreak +q^{4}\bigr)$ & $q<0.46899$\\[2pt]
22 & $[q\allowbreak -q^{2}\allowbreak +q^{5},\allowbreak\ q\allowbreak -q^{2}\allowbreak +q^{4}\allowbreak -q^{5}]$ & $(-\infty,0)$ & $(1\allowbreak -q\allowbreak +q^{2},\allowbreak\ 1\allowbreak -q^{2})$ & $\bigl(1\allowbreak -2q\allowbreak +2q^{2}\allowbreak -q^{4}\allowbreak +q^{5},$ \newline $1\allowbreak -q\allowbreak -q^{5}\bigr)$ & $q<0.47565$\\[2pt]
\end{longtable}
}
{\scriptsize\setlength{\tabcolsep}{2.5pt}
\begin{longtable}{@{}r>{\raggedright\arraybackslash}p{2.3cm}>{\raggedright\arraybackslash}p{2.7cm}>{\raggedright\arraybackslash}p{3.2cm}>{\raggedright\arraybackslash}p{4.8cm}>{\raggedright\arraybackslash}p{1.8cm}@{}}
\caption{The chain E: $q\in[0.46,\,0.474]$, target $(q-q^2,\frac12]$.}\label{tab:chainE}\\
\toprule
$i$ & $I$ & $G_1$ & $G_2$ & $(L_i,\ U_i)$ & $U_i>L_{i+1}$\\ \midrule \endfirsthead
\toprule $i$ & $I$ & $G_1$ & $G_2$ & $(L_i,\ U_i)$ & $U_i>L_{i+1}$\\ \midrule \endhead
\bottomrule \endfoot
1 & $[q,\allowbreak\ 1\allowbreak -q]$ & $(q^{2},\allowbreak\ q\allowbreak -q^{2})$ & $(1\allowbreak -q\allowbreak +q^{2}\allowbreak -q^{6}\allowbreak +q^{8},\allowbreak\ 1\allowbreak -q\allowbreak +q^{2}\allowbreak -q^{6}\allowbreak +q^{7}\allowbreak -q^{8})$ & $\bigl(\tfrac1{2}(1\allowbreak -2q\allowbreak +2q^{2}\allowbreak -q^{6}\allowbreak +q^{8}),$ \newline $\tfrac1{2}(1\allowbreak -q\allowbreak -q^{6}\allowbreak +q^{7}\allowbreak -q^{8})\bigr)$ & $q<0.48946$\\[2pt]
2 & $[q,\allowbreak\ 1\allowbreak -q]$ & $(q^{2},\allowbreak\ q\allowbreak -q^{2})$ & $(1\allowbreak -q\allowbreak +q^{2},\allowbreak\ 1\allowbreak -q^{2})$ & $\bigl(\tfrac1{2}(1\allowbreak -2q\allowbreak +2q^{2}),$ \newline $\tfrac1{2}(1\allowbreak -2q^{2})\bigr)$ & $q<0.48288$\\[2pt]
3 & $[q,\allowbreak\ 1\allowbreak -q]$ & $(q^{2},\allowbreak\ q\allowbreak -q^{2})$ & $(1\allowbreak -q^{2}\allowbreak +q^{5}\allowbreak -q^{6}\allowbreak +q^{8},\allowbreak\ 1\allowbreak -q^{2}\allowbreak +q^{5}\allowbreak -q^{6}\allowbreak +q^{7}\allowbreak -q^{8})$ & $\bigl(\tfrac1{2}(1\allowbreak -q\allowbreak +q^{5}\allowbreak -q^{6}\allowbreak +q^{8}),$ \newline $\tfrac1{2}(1\allowbreak -2q^{2}\allowbreak +q^{5}\allowbreak -q^{6}\allowbreak +q^{7}\allowbreak -q^{8})\bigr)$ & $q<0.47802$\\[2pt]
4 & $[q^{3},\allowbreak\ q^{2}\allowbreak -q^{3}]$ & $(-\infty,0)$ & $(q\allowbreak -q^{3}\allowbreak +q^{4}\allowbreak -q^{5}\allowbreak +q^{8},\allowbreak\ q\allowbreak -q^{3}\allowbreak +q^{4}\allowbreak -q^{5}\allowbreak +q^{7}\allowbreak -q^{8})$ & $\bigl(q\allowbreak -q^{2}\allowbreak +q^{4}\allowbreak -q^{5}\allowbreak +q^{8},$ \newline $q\allowbreak -2q^{3}\allowbreak +q^{4}\allowbreak -q^{5}\allowbreak +q^{7}\allowbreak -q^{8}\bigr)$ & $q<0.48007$\\[2pt]
5 & $[q^{3},\allowbreak\ q^{2}\allowbreak -q^{3}]$ & $(-\infty,0)$ & $(q\allowbreak -q^{3}\allowbreak +q^{4}\allowbreak -q^{5}\allowbreak +q^{6},\allowbreak\ q\allowbreak -q^{3}\allowbreak +q^{4}\allowbreak -q^{6})$ & $\bigl(q\allowbreak -q^{2}\allowbreak +q^{4}\allowbreak -q^{5}\allowbreak +q^{6},$ \newline $q\allowbreak -2q^{3}\allowbreak +q^{4}\allowbreak -q^{6}\bigr)$ & $q<0.48007$\\[2pt]
6 & $[q^{3},\allowbreak\ q^{2}\allowbreak -q^{3}]$ & $(-\infty,0)$ & $(q\allowbreak -q^{3}\allowbreak +q^{4}\allowbreak -q^{7}\allowbreak +q^{8},\allowbreak\ q\allowbreak -q^{3}\allowbreak +q^{4}\allowbreak -q^{8})$ & $\bigl(q\allowbreak -q^{2}\allowbreak +q^{4}\allowbreak -q^{7}\allowbreak +q^{8},$ \newline $q\allowbreak -2q^{3}\allowbreak +q^{4}\allowbreak -q^{8}\bigr)$ & $q<0.49284$\\[2pt]
7 & $[q^{3},\allowbreak\ q^{2}\allowbreak -q^{3}]$ & $(-\infty,0)$ & $(q\allowbreak -q^{3}\allowbreak +q^{4},\allowbreak\ q\allowbreak -q^{4})$ & $\bigl(q\allowbreak -q^{2}\allowbreak +q^{4},$ \newline $q\allowbreak -q^{3}\allowbreak -q^{4}\bigr)$ & $q<0.48007$\\[2pt]
8 & $[q^{3},\allowbreak\ q^{2}\allowbreak -q^{3}]$ & $(-\infty,0)$ & $(q\allowbreak -q^{4}\allowbreak +q^{6}\allowbreak -q^{7}\allowbreak +q^{8},\allowbreak\ q\allowbreak -q^{4}\allowbreak +q^{6}\allowbreak -q^{8})$ & $\bigl(q\allowbreak -q^{2}\allowbreak +q^{3}\allowbreak -q^{4}\allowbreak +q^{6}\allowbreak -q^{7}\allowbreak +q^{8},$ \newline $q\allowbreak -q^{3}\allowbreak -q^{4}\allowbreak +q^{6}\allowbreak -q^{8}\bigr)$ & $q<0.48526$\\[2pt]
9 & $[q^{3},\allowbreak\ q^{2}\allowbreak -q^{3}]$ & $(-\infty,0)$ & $(q\allowbreak -q^{4}\allowbreak +q^{5}\allowbreak -q^{6}\allowbreak +q^{8},\allowbreak\ q\allowbreak -q^{4}\allowbreak +q^{5}\allowbreak -q^{6}\allowbreak +q^{7}\allowbreak -q^{8})$ & $\bigl(q\allowbreak -q^{2}\allowbreak +q^{3}\allowbreak -q^{4}\allowbreak +q^{5}\allowbreak -q^{6}\allowbreak +q^{8},$ \newline $q\allowbreak -q^{3}\allowbreak -q^{4}\allowbreak +q^{5}\allowbreak -q^{6}\allowbreak +q^{7}\allowbreak -q^{8}\bigr)$ & $q<0.48604$\\[2pt]
10 & $[q^{3},\allowbreak\ q^{2}\allowbreak -q^{3}]$ & $(-\infty,0)$ & $(q\allowbreak -q^{4}\allowbreak +q^{5}\allowbreak -q^{7}\allowbreak +q^{8},\allowbreak\ q\allowbreak -q^{4}\allowbreak +q^{5}\allowbreak -q^{8})$ & $\bigl(q\allowbreak -q^{2}\allowbreak +q^{3}\allowbreak -q^{4}\allowbreak +q^{5}\allowbreak -q^{7}\allowbreak +q^{8},$ \newline $q\allowbreak -q^{3}\allowbreak -q^{4}\allowbreak +q^{5}\allowbreak -q^{8}\bigr)$ & $q<0.48336$\\[2pt]
11 & $[q^{3},\allowbreak\ q^{2}\allowbreak -q^{3}]$ & $(-\infty,0)$ & $(q\allowbreak -q^{5}\allowbreak +q^{8},\allowbreak\ q\allowbreak -q^{5}\allowbreak +q^{7}\allowbreak -q^{8})$ & $\bigl(q\allowbreak -q^{2}\allowbreak +q^{3}\allowbreak -q^{5}\allowbreak +q^{8},$ \newline $q\allowbreak -q^{3}\allowbreak -q^{5}\allowbreak +q^{7}\allowbreak -q^{8}\bigr)$ & $q<0.48007$\\[2pt]
12 & $[q^{3},\allowbreak\ q^{2}\allowbreak -q^{3}]$ & $(-\infty,0)$ & $(q\allowbreak -q^{5}\allowbreak +q^{6},\allowbreak\ q\allowbreak -q^{6})$ & $\bigl(q\allowbreak -q^{2}\allowbreak +q^{3}\allowbreak -q^{5}\allowbreak +q^{6},$ \newline $q\allowbreak -q^{3}\allowbreak -q^{6}\bigr)$ & $q<0.48007$\\[2pt]
13 & $[q^{3},\allowbreak\ q^{2}\allowbreak -q^{3}]$ & $(-\infty,0)$ & $(q\allowbreak -q^{7}\allowbreak +q^{8},\allowbreak\ q\allowbreak -q^{8})$ & $\bigl(q\allowbreak -q^{2}\allowbreak +q^{3}\allowbreak -q^{7}\allowbreak +q^{8},$ \newline $q\allowbreak -q^{3}\allowbreak -q^{8}\bigr)$ & $q<0.48639$\\[2pt]
14 & $\{q^{3}\allowbreak -q^{4}\}$ & $(-\infty,0)$ & $(q\allowbreak -q^{3}\allowbreak +q^{4},\allowbreak\ q\allowbreak -q^{4})$ & $\bigl(q\allowbreak -2q^{3}\allowbreak +2q^{4},$ \newline $q\allowbreak -q^{3}\bigr)$ & $q>0.45974$\\[2pt]
15 & $[q\allowbreak -q^{2}\allowbreak +q^{3},\allowbreak\ q\allowbreak -q^{3}]$ & $(-\infty,0)$ & $(1\allowbreak -q\allowbreak +q^{2}\allowbreak -q^{4}\allowbreak +q^{5}\allowbreak -q^{7}\allowbreak +q^{8},\allowbreak\ 1\allowbreak -q\allowbreak +q^{2}\allowbreak -q^{4}\allowbreak +q^{5}\allowbreak -q^{8})$ & $\bigl(\tfrac1{2}(1\allowbreak -q\allowbreak +q^{2}\allowbreak -q^{4}\allowbreak +q^{5}\allowbreak -q^{7}\allowbreak +q^{8}),$ \newline $1\allowbreak -2q\allowbreak +2q^{2}\allowbreak -q^{3}\allowbreak -q^{4}\allowbreak +q^{5}\allowbreak -q^{8}\bigr)$ & $q<0.48639$\\[2pt]
16 & $[q\allowbreak -q^{2}\allowbreak +q^{3}\allowbreak -q^{4}\allowbreak +q^{5},\allowbreak\ q\allowbreak -q^{2}\allowbreak +q^{3}\allowbreak -q^{5}]$ & $(-\infty,0)$ & $(1\allowbreak -q\allowbreak +q^{2}\allowbreak -q^{3}\allowbreak +q^{4},\allowbreak\ 1\allowbreak -q\allowbreak +q^{2}\allowbreak -q^{4})$ & $\bigl(1\allowbreak -2q\allowbreak +2q^{2}\allowbreak -2q^{3}\allowbreak +q^{4}\allowbreak +q^{5},$ \newline $1\allowbreak -2q\allowbreak +2q^{2}\allowbreak -q^{3}\allowbreak -q^{5}\bigr)$ & $q<0.48007$\\[2pt]
17 & $[q\allowbreak -q^{2}\allowbreak +q^{3},\allowbreak\ q\allowbreak -q^{3}]$ & $(-\infty,0)$ & $(1\allowbreak -q\allowbreak +q^{2}\allowbreak -q^{5}\allowbreak +q^{6}\allowbreak -q^{7}\allowbreak +q^{8},\allowbreak\ 1\allowbreak -q\allowbreak +q^{2}\allowbreak -q^{5}\allowbreak +q^{6}\allowbreak -q^{8})$ & $\bigl(1\allowbreak -2q\allowbreak +q^{2}\allowbreak +q^{3}\allowbreak -q^{5}\allowbreak +q^{6}\allowbreak -q^{7}\allowbreak +q^{8},$ \newline $1\allowbreak -2q\allowbreak +2q^{2}\allowbreak -q^{3}\allowbreak -q^{5}\allowbreak +q^{6}\allowbreak -q^{8}\bigr)$ & $q<0.47904$\\[2pt]
18 & $[q\allowbreak -q^{3}\allowbreak +q^{7},\allowbreak\ q\allowbreak -q^{3}\allowbreak +q^{6}\allowbreak -q^{7}]$ & $(-\infty,0)$ & $(1\allowbreak -q\allowbreak +q^{2},\allowbreak\ 1\allowbreak -q^{2})$ & $\bigl(1\allowbreak -2q\allowbreak +q^{2}\allowbreak +q^{3}\allowbreak -q^{6}\allowbreak +q^{7},$ \newline $1\allowbreak -q\allowbreak -q^{2}\allowbreak +q^{3}\allowbreak -q^{7}\bigr)$ & $q<0.49284$\\[2pt]
19 & $[q\allowbreak -q^{2}\allowbreak +q^{3},\allowbreak\ q\allowbreak -q^{3}]$ & $(-\infty,0)$ & $(1\allowbreak -q\allowbreak +q^{2},\allowbreak\ 1\allowbreak -q^{2})$ & $\bigl(1\allowbreak -2q\allowbreak +q^{2}\allowbreak +q^{3},$ \newline $1\allowbreak -q\allowbreak -q^{3}\bigr)$ & $q<0.48007$\\[2pt]
20 & $[q\allowbreak -q^{2}\allowbreak +q^{3}\allowbreak -q^{5}\allowbreak +q^{7},\allowbreak\ q\allowbreak -q^{2}\allowbreak +q^{3}\allowbreak -q^{5}\allowbreak +q^{6}\allowbreak -q^{7}]$ & $(-\infty,0)$ & $(1\allowbreak -q\allowbreak +q^{2},\allowbreak\ 1\allowbreak -q^{2})$ & $\bigl(1\allowbreak -2q\allowbreak +2q^{2}\allowbreak -q^{3}\allowbreak +q^{5}\allowbreak -q^{6}\allowbreak +q^{7},$ \newline $1\allowbreak -q\allowbreak -q^{3}\allowbreak +q^{5}\allowbreak -q^{7}\bigr)$ & $q<0.47801$\\[2pt]
21 & $\{q\allowbreak -q^{2}\allowbreak +q^{3}\allowbreak -q^{4}\allowbreak +q^{6}\}$ & $(-\infty,0)$ & $(1\allowbreak -q\allowbreak +q^{2},\allowbreak\ 1\allowbreak -q^{2})$ & $\bigl(1\allowbreak -2q\allowbreak +2q^{2}\allowbreak -q^{3}\allowbreak +q^{4}\allowbreak -q^{6},$ \newline $1\allowbreak -q\allowbreak -q^{3}\allowbreak +q^{4}\allowbreak -q^{6}\bigr)$ & $q<0.48288$\\[2pt]
22 & $\{q\allowbreak -q^{2}\allowbreak +q^{4}\}$ & $(-\infty,0)$ & $(1\allowbreak -q\allowbreak +q^{2},\allowbreak\ 1\allowbreak -q^{2})$ & $\bigl(1\allowbreak -2q\allowbreak +2q^{2}\allowbreak -q^{4},$ \newline $1\allowbreak -q\allowbreak -q^{4}\bigr)$ & $q<0.48007$\\[2pt]
23 & $[q\allowbreak -q^{2}\allowbreak +q^{4}\allowbreak -q^{5}\allowbreak +q^{7},\allowbreak\ q\allowbreak -q^{2}\allowbreak +q^{4}\allowbreak -q^{5}\allowbreak +q^{6}\allowbreak -q^{7}]$ & $(-\infty,0)$ & $(1\allowbreak -q\allowbreak +q^{2},\allowbreak\ 1\allowbreak -q^{2})$ & $\bigl(1\allowbreak -2q\allowbreak +2q^{2}\allowbreak -q^{4}\allowbreak +q^{5}\allowbreak -q^{6}\allowbreak +q^{7},$ \newline $1\allowbreak -q\allowbreak -q^{4}\allowbreak +q^{5}\allowbreak -q^{7}\bigr)$ & $q<0.47801$\\[2pt]
24 & $\{q\allowbreak -q^{2}\allowbreak +q^{6}\}$ & $(-\infty,0)$ & $(1\allowbreak -q\allowbreak +q^{2},\allowbreak\ 1\allowbreak -q^{2})$ & $\bigl(1\allowbreak -2q\allowbreak +2q^{2}\allowbreak -q^{6},$ \newline $1\allowbreak -q\allowbreak -q^{6}\bigr)$ & $q<0.48671$\\[2pt]
\end{longtable}
}

\end{document}